\documentclass[a4paper,11pt]{article}
\usepackage{hyperref}
\usepackage{xcolor}
\usepackage{amssymb,amsthm,amsmath} 
\usepackage[a4paper]{geometry}
\usepackage{datetime2}
\usepackage[utf8]{inputenc}
\usepackage[italian,english]{babel}
\usepackage{mathrsfs}
\usepackage{bbm}
\usepackage{enumitem}

\numberwithin{equation}{section}

\newcommand{\R}{\mathbb{R}}
\newcommand{\Z}{\mathbb{Z}}

\newcommand{\M}{\mathcal{M}}
\newcommand{\D}{\mathcal{D}}
\newcommand{\T}{\mathbb{T}}
\newcommand{\U}{\mathcal{U}}

\newcommand{\N}{\mathbb{N}}
\newcommand{\ep}{\varepsilon}
\newcommand{\supp}{\operatorname{supp}}

\newcommand{\weakto}{\rightharpoonup}

\renewcommand{\div}{\operatorname{div}}

\newcommand{\TV}{\operatorname{TV}}
\newcommand{\diam}{\operatorname{diam}}
\newcommand{\dist}{\operatorname{dist}}
\newcommand{\loc}{\mathrm{loc}}

\DeclareMathOperator{\osc}{osc}

\newcommand{\mres}{\mathbin{\vrule height 1.6ex depth 0pt width
0.13ex\vrule height 0.13ex depth 0pt width 1.3ex}}

\usepackage{tocloft}
\newtheorem{thm}{Theorem}[section]
\newtheorem{thmbibl}{Theorem}

\newtheorem{rmk}[thm]{Remark}
\newtheorem{prop}[thm]{Proposition}
\newtheorem{defn}[thm]{Definition}
\newtheorem{cor}[thm]{Corollary}

\newtheorem{conj}[thmbibl]{Conjecture}
\newtheorem{lemma}[thm]{Lemma}

\title{
On De Giorgi's conjecture about the fourth order regularization of the Perona-Malik equation
}

\author{Michele Caselli, Mattia Freguglia and Nicola Picenni}

\usepackage{url}
\usepackage{authblk}

\makeatletter
\newcommand{\addressa}[1]{\gdef\@addressa{#1}}
\newcommand{\emaila}[1]{\gdef\@emaila{\url{#1}}}

\newcommand{\addressb}[1]{\gdef\@addressb{#1}}
\newcommand{\emailb}[1]{\gdef\@emailb{\url{#1}}}

\newcommand{\addressc}[1]{\gdef\@addressc{#1}}
\newcommand{\emailc}[1]{\gdef\@emailc{\url{#1}}}

\newcommand{\@endstuff}{\par\vspace{\baselineskip}\noindent
\begin{tabular}{@{}l}\scshape\@addressa\\\textit{E-mail address:} \@emaila\end{tabular} 

\vspace{12pt} \noindent
\begin{tabular}{@{}l}\scshape\@addressb\\ \textit{E-mail address:} \@emailb\end{tabular}

\vspace{12pt} \noindent
\begin{tabular}{@{}l}\scshape\@addressc\\ \textit{E-mail address:} \@emailc\end{tabular}
}

\AtEndDocument{\@endstuff}

\makeatother

\usepackage{titlesec}

\addressa{Michele Caselli \\ 
University of Sydney -- Quadrangle A14, Camperdown, NSW 2006, Australia \\ Princeton University -- 304 Washington Rd, Princeton NJ 08540, US}
\emaila{mc3147@princeton.edu}

\addressb{Mattia Freguglia \\ Bocconi University --  Via Roentgen 1, 20136 Milan, Italy}
\emailb{mattia.freguglia@unibocconi.it}

\addressc{Nicola Picenni \\ University of Rome Tor Vergata  -- Via della Ricerca Scientifica, 1, 00133 Rome, Italy}
\emailc{picenni@mat.uniroma2.it}

\date{}

\AddToHook{cmd/thebibliography/after}{\setlength{\itemsep}{-1pt}}

\begin{document}

\maketitle

\begin{abstract}

We establish a subsequential version of De Giorgi’s conjecture (Duke Math. J. 81:255-268, 1996) on the fourth order regularization of the Perona-Malik equation in one dimension, which also applies to a wider class of nonlinearities. For initial data converging in $L^2$ with uniformly bounded energies, we prove that the regularized solutions admit subsequences that converge almost everywhere in space-time. We also prove that any limit evolution satisfies the maximum principle and monotonicity of the total variation, although these properties are not satisfied by the regularized flow.

Finally, we prove that limit evolutions are very sensitive to the initial data, since arbitrarily close data in $C^\infty$ may produce completely different limits: one which evolves like a parabolic flow, quickly reducing the $L^2$ norm, and another one which dissipates almost all the energy in a very short time, so that the flow is almost static. In particular, the limit cannot depend continuously on the initial data, even under smooth convergence.

\end{abstract}

\vspace{1ex}

\noindent{\bf Mathematics Subject Classification (MSC2020):} 35B25, 35K25, 47J06, 49J45.

\vspace{1ex}


\vspace{1ex}


\tableofcontents

\section{Introduction}

In this paper we study the fourth order regularization of a wide class of generally ill-posed second order evolution equations in one space dimension, which arise as gradient flows of integral functionals. Precisely, we deal with partial differential equations of the form
\begin{equation}\label{eq:PM_ep}
\begin{cases}
u_t(t,x)= -\ep u_{xxxx}(t,x) + (\phi'(u_x(t,x)))_x & \forall (t,x)\in (0,+\infty)\times \T,\\
u(0,x)=f_\ep(x) &\forall x \in \T,
\end{cases}
\end{equation}
that represent the gradient flow for the energy functional
\begin{equation}\label{defn:E_ep}
E_\ep(u):=\int_\T \biggl[\frac{\ep}{2} u''(x)^2 + \phi(u'(x))\biggr]\,dx,
\end{equation}
where $\ep>0$ and we are interested in the limit $\ep\to 0$.

Here $\{f_\ep\}\subset H^2(\T)$ is a given sequence of initial data and, for convenience, we work on the one-dimensional torus $\T:=\R/\Z$, even though all the results could be easily adapted to the case of functions defined on $\R$ or on a bounded interval with suitable boundary conditions.

As for the function $\phi:\R\to \R$, we only assume that it is of class $C^\infty$ (even though this could be weakened) and that its derivative satisfies the following sign condition
\begin{equation}\label{hp:sign_phi'}
p\phi'(p)\geq 0 \qquad \forall p\in\R.
\end{equation}

In particular, $\phi$ attains its minimum at $0$ so, up to adding a constant, which is not seen by \eqref{eq:PM_ep}, we can assume that $\phi\geq 0$ and $\phi(0)=0$. We point out that we do not assume that $\phi$ is convex (and not even that its second derivative is bounded below) and we do not make any growth assumption on $\phi$ and any of its derivatives, so the equation \eqref{eq:PM_ep} and the energy \eqref{defn:E_ep} might be very pathological for $\ep=0$. This motivates the approximation \eqref{eq:PM_ep}, since the higher order term has a regularizing effect which makes the equation well-posed for every $\ep>0$ (see Section~\ref{sec:well_pos}).

This generality allows us to include the case of the Perona-Malik equation, that corresponds to the choice
\begin{equation}\label{defn:phi_PM}
\phi(p)=\frac{1}{2} \log(1+p^2),
\end{equation}
which is the case considered by E.~De Giorgi in \cite[Problem~1]{1996-Duke-DeGiorgi}, where he posed the following conjecture.

\begin{conj}[Conjecture~1 in \cite{1996-Duke-DeGiorgi}]\label{DGconj}
Let $\phi$ be as in \eqref{defn:phi_PM} and fix $f\in C_c^\infty(\R)$.
For every $\ep>0$, let $u_\ep:[0,+\infty)\times \R\to \R$ be a bounded solution of \eqref{eq:PM_ep} with initial datum $f_\ep = f$.

Then, the limit $\lim_{\ep\to 0}u_\ep(t,x)$ exists for a.e. $(t,x)\in [0,+\infty)\times \R$.
\end{conj}

After stating the conjecture, De Giorgi also discussed several possible variants, both in the direction of a stronger or weaker statement. In particular, he proposed to strengthen the notion of convergence and to investigate uniformity of the limit with respect to $f$, namely continuous dependence on the initial data, or, if the conjecture were false, to consider more restrictive assumptions on the initial data, or to look for limits along subsequences $\ep_n\to 0$. He also mentioned the possibility to consider the equation on bounded domains, with suitable boundary conditions, or in the periodic setting (namely on $\T$), and of course the extension to higher space dimension, which however seems far out of reach at present.

\subsection{Main results}

The results of this paper answer some of these questions. The first result provides the compactness of solutions of \eqref{eq:PM_ep} as $\ep \to 0$, proving that Conjecture~\ref{DGconj} holds up to a subsequence.

\begin{thm}\label{thm:main}
Let $\phi\in C^\infty (\R)$ be a function satisfying \eqref{hp:sign_phi'} and let $f\in L^2(\T)$. For every $\ep>0$, let $f_\ep\in C^\infty (\T)$ be functions such that $f_\ep\to f$ in $L^2 (\T)$, with
\begin{equation}\label{hp:energy_bound}
    \limsup_{\ep\to 0 }E_\ep(f_\ep) <+\infty,
\end{equation}
and let $u_\ep\in C^\infty([0,+\infty)\times \T)$ be the classical solution of \eqref{eq:PM_ep}.

Then there exist a sequence $\ep_n\to 0$ and a function $u\in C^0([0,+\infty);L^2(\T))$ such that
\begin{equation}\label{strong_conv_un}
u_{\ep_n}\to u \qquad \text{in }C^0([0,T];L^2(\T))
\end{equation}
for every $T>0$, and $u_{\ep_n}(t,x)\to u(t,x)$ for almost every $(t,x)\in [0,+\infty)\times \T$.
\end{thm}

Our next result provides two examples of a pathological behavior in the Perona-Malik case, namely we show that evolutions starting with initial data that are arbitrarily close in $C^\infty(\T)$ may be distant in $L^2(\T)$ at time $t=1$.

\begin{thm}\label{thm:counterex}
Let $\phi$ be as in \eqref{defn:phi_PM}. Then there exists an initial datum $f\in C^\infty(\mathbb T)$ and $c>0$ such that:
\begin{enumerate}[label=(\roman*)]
    \item There exist $\ep_n\to 0 $ and initial data
    $f_{\ep_n}^\pm\to f$ in $C^\infty(\T)$ such that the corresponding
    solutions $u_{\ep_n}^\pm$ of \eqref{eq:PM_ep} satisfy
    \[
        u_{\ep_n}^\pm \to u^\pm
        \quad\text{in } C^0([0,1];L^2(\T)) \, \mbox{ as } n\to \infty,
        \qquad
        \|u^+(1, \cdot)-u^-(1, \cdot)\|_{L^2(\T)}^2\ge c.
    \]

    \item There exists $\ep_n\to 0 $ such that, for every $\sigma >0$,
    there are fixed initial data $f_\sigma ^\pm\in C^\infty(\T)$, independent of $n$,
    with\footnote{Here we use $d_{C^\infty}(f_1,f_2):=\sum_{k\geq 0} \min\{\|f_1-f_2\|_{C^k(\T)},2^{-k}\}$} $d_{C^\infty}(f_\sigma^{\pm},f)<\sigma$ and whose
    corresponding solutions $u_{\ep_n,\sigma}^\pm$ of
    \eqref{eq:PM_ep} satisfy
    \[
        u_{\ep_n,\sigma}^\pm\to u_\sigma^\pm
        \quad\text{in } C^0([0,1];L^2(\T)) \, \mbox{ as } n\to \infty,
        \qquad
        \|u_\sigma^+(1, \cdot)-u_\sigma^-(1, \cdot)\|_{L^2(\T)}^2\ge c.
    \]
\end{enumerate}
\end{thm}

The first statement in Theorem~\ref{thm:counterex} shows that, in the Perona-Malik case, any possible proof of the uniqueness of the limit, as conjectured by De Giorgi, must exploit in a crucial way that the initial data coincide with a fixed function for every $\ep>0$, since even perturbations small in a strong norm may give rise to different limits. Moreover, the second statement shows that no form of continuous dependence on initial data can hold in full generality, even if uniqueness of the limit for fixed initial data turns out to be true.

The proof of Theorem~\ref{thm:counterex} also provides a version of the rapid energy-loss conjecture by Bellettini, Fusco, and Guglielmi \cite[Conjecture~4.1, p.~794]{2006-DCDS-BelFusGug} for the Perona-Malik energy. Indeed, the fixed initial data $f_\sigma^+$ in statement~$(ii)$ lose a positive amount of energy in vanishing time, without any macroscopic change in their profile; see Remark~\ref{rem: BFG conjecture} for more details.

\subsection{Background and related works}

The main motivation for this work is the conjecture posed by E.~De Giorgi in
\cite{1996-Duke-DeGiorgi} concerning the fourth order regularization of the
one-dimensional Perona-Malik equation. We first recall the analytical
difficulties that motivate this regularization, and then explain how our
results contribute to the study of its limit. For a more comprehensive
discussion of the literature, we refer to \cite{PicNic:PhD,surveyPM}. We point out that, although formally similar, the fourth order regularization of the Perona-Malik equation does not fit into the convergence theory for Cahn-Hilliard equations in \cite{CH1,CH2}, because of the lack of growth of the function $\phi$ in~\eqref{defn:phi_PM}.

\medskip
\noindent\textbf{The Perona-Malik equation and its analytical difficulties.} In an open set $\Omega \subset \R^N$, with $N\geq 1$, the Perona-Malik equation is the following PDE
\begin{equation}\label{eq:pm_div}
u_t = \div\left(\frac{\nabla u}{1+|\nabla u|^2}\right),
\end{equation}
or, equivalently,
\begin{equation}\label{eq:pm_hessian}
u_t= \frac{1}{1+|\nabla u|^2} \left({\rm Id}_{N \times N} -\frac{2\nabla u \otimes\nabla u}{1+|\nabla u| ^2}\right)\cdot \nabla^2 u
\end{equation}
usually coupled with an initial datum $u(0,x)=f(x)$ and Neumann boundary conditions.

It was introduced in \cite{PeronaMalik} in the context of image processing, as a tool to remove noise from an image while preserving the boundaries of figures. The idea is the following. Suppose that $\Omega\subset \R^2$ is a rectangle and that $f:\Omega\to \R$ represents the gray scale of some image that has been perturbed by some noise. It is well-known that running the heat flow for a short time (or equivalently convolving $f$ with a gaussian kernel) is very effective to remove the noise, but it has the unpleasant drawback that it blurs the contours of the figures. Then the idea was to truncate the diffusion near these contours, which should correspond to the regions where the gradient is large. Actually, in the region where $|\nabla u|>1$ the diffusion is not only truncated, but it is also reversed in the direction of $\nabla u$, in order to enhance boundaries. This is evident in the expression \eqref{eq:pm_hessian}, in which the matrix between brackets has a negative eigenvalue, relative to the eigenvector $\nabla u$, where $|\nabla u|>1$.

The problem is that backward diffusion is notoriously ill-posed, so one might expect that this strategy cannot really work. On the contrary, it turns out that the numerical schemes developed to implement this approach on real images are stable and effective in reducing the noise while enhancing boundaries (see the simulations in \cite{PeronaMalik,GKL-simulations} and the monograph \cite{book_anis-diff}). However, from the analytical point of view, the Perona-Malik equation is indeed ill-posed and very pathological, a phenomenon known as \emph{Perona-Malik paradox} after \cite{Kichenassamy}.

In order to provide some examples of these pathologies, let us briefly recall a few known results (we refer to the quoted papers for precise statements). Here we say that a function $f:\Omega\to\R$ is subcritical if $\|\nabla f\|_\infty<1$, and we say that it is transcritical if $\|\nabla f\|_\infty>1$.
\begin{itemize}
    \item If the initial datum is subcritical, then there exists a unique globally defined smooth solution, which stays subcritical for all positive times, see \cite{1998-MathAnn-KK}.

    \item In dimension $N=1$, if the initial datum is transcritical, then there are no global (in time) classical solutions, and not even global weak solutions of class $C^1$, see \cite{1998-MathAnn-KK,2007-CPDE-Gobbino}.

    \item In dimension $N=1$, the set of initial data for which there exists a local (in time) classical solution is dense in $C^1(\Omega)$, see \cite{2009-TAMS-GG}.

    \item In dimension $N\geq 2$ there exists a transcritical radial initial datum for which there exists a global classical solution that becomes (and hence remains) subcritical after a finite positive time, see \cite{2011-CPDE-GG}, but there are also radial initial data for which no global classical solution exists, see \cite{2011-IntFreeB-GG}.

    \item For every nonconstant initial datum, there exist infinitely many Lipschitz global weak solutions, constructed via convex integration, see~\cite{2015-SIAM-KimYan,2015-JDE-KimYan,2018-Nonlinearity-KimYan,2018-Poincare-KimYan,2006-CalcVar-Zhang}.

    \item In dimension $N=1$, the maximum and the total variation (in space) of any smooth solution are nonincreasing in time. In dimension $N\geq 2$, the same holds for the maximum, but monotonicity of the total variation may fail (even on convex domains), see \cite{GG:grad-est}.
\end{itemize}

\medskip
\noindent\textbf{Regularization and De Giorgi’s conjecture.} The complexity and pathological behavior of both classical and weak solutions led many researchers to pursue another path to try to understand the paradox, which is also naturally linked to the intrinsic nature of numerical schemes: approximate the equation with more regular models and try to pass to the limit, hoping to recover some notion of weak solution, defined as the limit of the regularized ones, with good enough properties, like existence, uniqueness, and continuous dependence on initial data, as observed in numerical simulations.

Many such regularizations have been proposed including, just to mention a few contributions, regularization via convolution \cite{1992-SIAM-ALM,1992-SIAM-Lions}, time delay \cite{2007-Amann}, nonlocal operators \cite{2009-JDE-Guidotti,2009-JMImVis-GuiLam}, addition of a pseudoparabolic term \cite{2013-APDE-BST,2020-JDE-BerSmaTes,2012-ARMA-SmaTes,2013-MathAnn-SmaTes}, space discretization \cite{2011-M3AS-BNP,2008-JDE-BNPT,2011-SIAM-SlowSD,2001-CPAM-Esedoglu,GG:grad-est,PM-TV}, and higher order regularization \cite{2008-TAMS-BF,2006-DCDS-BelFusGug,2019-SIAM-BerGiaTes,BraFon,1996-Duke-DeGiorgi,FastPM-CdV,FastPM-CdV2}.

However, most of these approaches share one limitation: despite the good properties of the regularized models, proving compactness of solutions as the regularization parameter vanishes is a very difficult task. Indeed, uniform energy bounds, which are usually used to get compactness for gradient flows, are completely useless in this case because the limit Perona-Malik energy is not coercive, so one needs to find alternative ways to get compactness. As far as we know, this has been done only in dimension one and only in two cases: the pseudoparabolic approximation \cite{2013-MathAnn-SmaTes}, but only in the monotone case (in fact \cite{2013-MathAnn-SmaTes} deals with the equation satisfied by $u_x$ and positive measure-valued solutions are considered), and the semi-discrete case \cite{2008-JDE-BNPT,GG:grad-est}, in which the same computation that leads to the monotonicity of the total variation for smooth solutions can be adapted to the discrete setting, and this a priori bound yields compactness by standard gradient-flow estimates and Arzelà-Ascoli theorem. However, in the semi-discrete case, the limit evolution is very sensitive to the way in which the initial datum is discretized, as illustrated in \cite{2008-JDE-BNPT}, see also \cite{GG:grad-est,PM-TV}.

Keeping this framework in mind, we observe that Conjecture~\ref{DGconj} asks not only for compactness for the fourth order regularization, although in a rather weak sense, but also for uniqueness of the limit. As a consequence, if De Giorgi's conjecture were true, then one could use the unique limit to define a natural and well-posed notion of solution for the Perona-Malik equation with initial datum equal to $f$ which does not depend on arbitrary choices, like on how the initial datum is discretized.

\subsection{Contribution of this work}

We believe that the results of this paper represent a consistent advancement on this program, but they also show that there are very challenging aspects to be solved in order to prove (or disprove) the full conjecture.

On the positive side, Theorem~\ref{thm:main} proves compactness of the regularized solutions in a nice topology and in wider generality, since we allow the initial data to vary (without assuming a $BV$ bound) and we consider a very general class of functions $\phi$.

On the other hand, Theorem~\ref{thm:counterex} excludes the continuous dependence of the limit on initial data, and shows that uniqueness of the limit, if true, is an extremely delicate issue.

Moreover, even if we cannot uniquely characterize the limit, we establish some qualitative properties that every possible limit evolution necessarily satisfies, and that are particularly relevant in view of the underlying program for the Perona-Malik equation.

First, we show that any limit satisfies the maximum principle and its total variation is nonincreasing in time. These two properties, shared with classical solutions, are also desirable for applications as one would expect a denoising procedure to preserve intensity bounds and avoid increasing total variation, cf. \cite{TV-appl}. Their recovery in the limit is noteworthy because, for every fixed $\ep>0$, the fourth order regularized flow can violate both properties. Here $\TV(f)$ denotes the total variation of a function $f:\T\to\R$.

\begin{thm}\label{thm:monotonicity}
Let $\phi$, $f$ and $\{f_\ep\}$ be as in Theorem~\ref{thm:main} and let $u \in C^0([0,+\infty);L^2(\T))$ be any limit of solutions as in~\eqref{strong_conv_un}. If
$$\limsup_{\ep\to 0} \|f_\ep\|_{L^\infty(\T)} <+\infty ,$$
then
$t \mapsto \sup u (t,\cdot)$ is nonincreasing and
$t \mapsto \inf u(t,\cdot)$ is nondecreasing on $[0,+\infty)$. 

Moreover, if
$$\limsup_{\ep\to 0} \TV(f_\ep) <+\infty,$$
then also $t\mapsto \TV(u(t,\cdot))$ is nonincreasing on $[0,+\infty)$.
\end{thm}

Actually, we will prove a much more general statement, which applies to a very general class of evolution equations, not necessarily with a variational structure (see Theorem~\ref{thm:uv-monotonicity}).

\medskip

Our final result is tailored to the Perona-Malik equation. As already mentioned, for smooth nonconstant initial data, convex
integration yields infinitely many weak solutions, including global
ones, that are locally Lipschitz in space and time but fail to be
$C^1$. None of these examples can arise as a limit of the regularized
solutions. Indeed, for a fixed smooth subcritical initial datum, the
fourth order regularization selects the unique global smooth solution
of the Perona-Malik equation with that datum (see Proposition~\ref{prop: subcritical stability}).

For transcritical initial data, the limit is harder to characterize,
but the following theorem shows that the regularization still restricts
the flexibility of Lipschitz weak solutions.

\begin{thm}\label{thm:key-1-4}
Let $\phi$ be as in \eqref{defn:phi_PM} and let $f$ and $\{f_\ep\}$
be as in Theorem~\ref{thm:main}. Assume in addition that
$f\in C^1(\T)$ and $\|f'\|_{L^\infty(\T)}>1$. Then no locally Lipschitz distributional solution of~\eqref{eq:pm_div} on $(0,+\infty)\times\T$ with initial
datum $f$ can arise as a limit of solutions as in~\eqref{strong_conv_un}.
\end{thm}

These results suggest that the fourth order regularization
may single out a canonical evolution for the Perona-Malik equation,
although this remains an open problem at present.

\medskip
\noindent\textbf{The case of the real line.} Finally, we remark that all our results could be adapted to the $\R$ setting, but we decided to present them in the periodic case since this reduces the amount of technicalities in the proofs, thus enlightening more essential ideas. We include a sketch of the proof of Theorem~\ref{thm:main} on the real line in Remark~\ref{rmk:R}, to provide a glimpse of the kind of work that is required for this adaptation. The extensions of the other results are similar, in the sense that they still require adding cut-off functions and taking into account some additional remainder terms, and to estimate additional norms because we lack the Poincaré inequality, but in those cases the full proofs become significantly longer, so we omit them.

We also point out that all our results extend directly to the case of functions defined in an interval with Neumann boundary conditions just by even reflection.

\subsection{Proof ideas and organization of the paper}

Let us summarize the main ideas in the proofs of our main results. 

\medskip
\noindent\textbf{Theorem \ref{thm:main} and Theorem~\ref{thm:monotonicity}.} As for the compactness theorem, the first step consists in writing the equation as $u^\ep_t =v^\ep _x$, where $v^\ep=-\ep u_{xxx} ^\ep+\phi'(u_x ^\ep)$. By standard gradient flow estimates we know that both sides of the equation are bounded in $L^2((0,T)\times \T)$ so we can extract a subsequence (that we do not relabel here) such that $u^\ep \weakto u$ and $v^\ep \weakto v$ in suitable weak senses, and $u_t=v_x$. Then the goal becomes to improve the weak convergence of $u^\ep$ to strong convergence. Since the initial data converge strongly in $L^2$, using the equation we see that it is enough to prove that
$$0\geq \lim_{\ep\to 0} \frac{d}{dt}\int_\T (u^\ep(t,x)-u(t,x))^2\,dx=\lim_{\ep\to 0} 2\int_\T (u^\ep(t,x)-u(t,x))(v^\ep _x(t,x) - v_x(t,x))\,dx.$$

Weak convergence is enough to show that the integral of $(u^\ep-u)v_x$ tends to zero so we are left to prove that
$$\limsup_{\ep \to 0}\int_\T (u^\ep (t,x) -u(t,x)) v^\ep _x(t,x) \,dx \leq 0.$$

This is the content of Lemma~\ref{lemma:sign}, whose proof consists of two steps. First, in Lemma~\ref{lemma:conv_nonzero} we get the strong convergence $u^\ep\to u$ where $v\neq 0$, exploiting that positivity (or negativity) of $v^\ep$ implies some form of convexity of $u^\ep _x$. Then we compute the remaining part of $(u^\ep - u)v^\ep _x$ which may concentrate where $v=0$, and we show that it is indeed nonpositive.

The proof of Theorem~\ref{thm:monotonicity} is again based on writing the limit equation as $u_t=v_x$. We cannot infer that $v=\phi'(u_x)$, but we can still show that $vu_x\geq 0$ in the sense of distributions. This is exactly the setting used in \cite{PM-TV} to prove the maximum principle and monotonicity of the total variation for one-dimensional evolution equations. Unfortunately, $u$ and $v$ are not regular enough to apply directly the result of \cite{PM-TV}, but we can still adapt the proof to this low regularity setting.

\medskip

\noindent\textbf{Theorem~\ref{thm:key-1-4}.}
The main step is a refinement of the argument used in
Lemma~\ref{lemma:conv_nonzero} in the proof of the compactness theorem.
Using the specific form of $\phi$ given by~\eqref{defn:phi_PM}, we show
that every limit $u$ of the regularized solutions satisfies
$u(t,\cdot)\in C^1(\{v(t,\cdot)\ne0\})$ for almost every $t>0$.

If $u$ is also a global, locally Lipschitz distributional solution
of~\eqref{eq:pm_div}, the uniqueness statement in
Proposition~\ref{prop:uniqueness-vv} gives
$v=\phi'(u_x)=u_x/(1+u_x^2)$. Since $u_x$ is locally bounded, this
identity allows us to extend the spatial derivative continuously by
zero across $\{v(t,\cdot)=0\}$. The local bound on $v_x=u_t$ and a
compactness argument then give $u\in C^0([0,+\infty);C^1(\T))$.
With this regularity, a minor adaptation of Gobbino's argument excluding
global $C^1$ solutions~\cite[Theorem~5.1]{2007-CPDE-Gobbino}
gives the desired contradiction.

\medskip

\noindent\textbf{Theorem \ref{thm:counterex}.} Finally, the proof of Theorem~\ref{thm:counterex} is based on the following idea. We take a (smoothed) triangular wave with slopes equal to $\pm 1$, which is exactly the critical threshold for the Perona-Malik equation, and we approximate it with (smoothed) triangular waves whose slopes are either slightly subcritical or slightly supercritical.

In the supercritical case the solution dissipates almost all the energy in a very short time, after which the evolution remains almost static, and very close to the initial data. Such a phenomenon is reminiscent of anomalous dissipation in fluid dynamics; see, for instance,
\cite{DEIJ2022,BrueDeLellis2023,ColomboCrippaSorella2023,Cheskidov2023, BCCDS2024, albritton2025vanishing}. Establishing this rapid energy
loss is involved and is the main difficulty of the proof, which is done in Proposition~\ref{prop: anomalous dissipation}.

On the other hand, with the subcritical approximation, simple parabolic estimates yield a substantial dissipation of the $L^2$ norm at positive times and hence the evolution must drift away from the initial datum.

\paragraph{AI usage statement} The authors used OpenAI’s GPT-6 Astra to assist in developing ideas, proofs, and revising the manuscript. The authors have fully rewritten the presentation of all ideas developed with AI assistance, applying the same standards of mathematical rigor and clearness of the exposition that they have always used in their work.

\section{Preliminaries}

In this section we collect some classical results that we need in the sequel, including standard gradient flow estimates and well-posedness for higher order parabolic equations. Here and in the rest of the paper, we use the notation $u(t)$ to denote the function $x\mapsto u(t,x)$.

\subsection{Gradient-flow estimates}

We derive the energy and $L^2$ dissipation identities for~\eqref{eq:PM_ep}.
The energy identity also yields a $1/2$-Hölder estimate for
$t\mapsto u(t)$ in $L^2(\T)$.

\begin{prop}
    \label{prop:dissipation-1}
    Let $\ep > 0$ and $f_{\ep}\in H^2(\T)$. Let $T > 0$ and
    \[
		u \in C^0([0,T);H^2(\T)) \cap C^0((0,T);H^4(\T)) \cap C^1((0,T);L^2(\T)) 
	\]
    be a solution of the problem~\eqref{eq:PM_ep} on $[0,T) \times \T$.
    
    Then, for every $0 \le s < t <T$, it holds that
    \begin{gather}
        E_{\ep}(u(t)) - E_{\ep}(u(s))
        = - \int_s^t\|u_t(\tau)\|_{L^2(\T)}^2 \,d\tau= - \int_s^t\|-\ep u_{xxxx}(\tau) + (\phi'(u_x(\tau)))_x \|_{L^2(\T)}^2 \,d\tau, \label{eq: energy diss} \\[1ex]
        \|u(t)\|_{L^2(\T)}^2-\|u(s)\|_{L^2(\T)}^2
        = -2 \ep \int_s^t
        \|u_{xx}(\tau)\|_{L^2(\T)}^2 \, d\tau
        -2 \int_{[s,t] \times \T}
         u_x(\tau,x) \phi'(u_x(\tau,x)) \, dx d\tau. \label{eq: L^2 diss}
    \end{gather}
    In particular, $t \mapsto E_{\ep}(u(t))$ and $t \mapsto  \|u(t)\|_{L^2(\T)}$ are both nonincreasing. Moreover,
    \begin{equation}
        \label{eq:holder-time}
        \|u(t)-u(s)\|_{L^2(\T)} \le \sqrt{E_{\ep}(f_{\ep})} \sqrt{t-s}.
    \end{equation}
\end{prop}

\begin{proof}
Formal differentiation under the integral and
integration by parts give
\begin{equation}\label{eq:deriv_E}
    \frac{d}{dt}E_\ep(u(t))
    =\int_{\T}
    \bigl(\ep u_{xxxx}-(\phi'(u_x))_x\bigr)u_t\,dx
    =-\|u_t(t)\|_{L^2(\T)}^2.
\end{equation}

Under our regularity assumptions, the same identity can be proved by
integrating the first variation of $E_\ep$ along the segment $v^{h,s}(t):=(1-s)u(t)+su(t+h)$ and integrating by parts in space, which yields
$$\frac{E_\ep(u(t+h))-E_\ep(u(t))}{h} =\int_0 ^1 ds \int_\T \bigl(\ep v^{h,s}_{xxxx}(t) - (\phi'(v^{h,s}_x(t)))_x\bigr) \frac{u(t+h)-u(t)}{h}\,dx.$$

Letting $h\to 0$ and using that $v^{h,s}(t) \to u(t)$ in $H^4(\T)$ uniformly in $s$, we get~\eqref{eq:deriv_E}. Similarly, integrating by parts yields
\[
    \frac{d}{dt}\|u(t)\|_{L^2(\T)}^2
    =2\int_{\T} u_t u \,dx
    =-2\ep\|u_{xx}(t)\|_{L^2(\T)}^2
    -2\int_{\T} u_x \phi'(u_x)\,dx.
\]
Integrating over $[s,t]$ gives the desired identities for
$0<s<t<T$. Letting $s \to 0$, continuity in $H^2(\T)$ gives the identities also for $s=0$. Since $p\phi'(p) \ge 0$, it follows that the $L^2$-norm of $u(t)$ is nonincreasing. Finally, combining Cauchy-Schwarz and~\eqref{eq: energy diss}, we get
    \begin{align*}
        \|u(t)-u(s)\|_{L^2(\T)} & \le \sqrt{t-s} \bigg( \int_s^t \|u_t(\tau)\|_{L^2(\T)}^2 \, d\tau\bigg)^{1/2} \\[1ex]
        & \le 
        \sqrt{t-s} \Big( E_{\ep}(u(s)) - E_{\ep}(u(t)) \Big)^{1/2} \le \sqrt{E_\ep(f_\ep)} \sqrt{t-s}.
    \end{align*}
The proof is complete.
\end{proof}

\subsection{Global existence and uniqueness for $\ep>0$}\label{sec:well_pos}

For fixed $\ep>0$, we use semilinear parabolic theory to obtain a
unique local solution for initial data in $H^2(\T)$. The estimates
from the previous subsection allow us to extend this solution globally.

\begin{prop}
    Let $\ep >0$ and $f_\ep\in H^2(\T)$. The problem~\eqref{eq:PM_ep} admits a unique global solution $u \in C^{\infty}((0,+\infty) \times \T) \cap C^0([0,+\infty);H^2(\T))$. If $f_{\ep} \in C^{\infty}(\T)$, $u$ is smooth up to $t=0$.
\end{prop}

\begin{proof}
    We write the equation as
	\[
		u_t = Au + F(u), \qquad Au = -\varepsilon u_{xxxx},\qquad F(u)=(\phi'(u_x))_x.
	\]
To prove the claim, it suffices to show that the previous equation fits into the framework developed in~\cite[Section~6.3]{LLMP04}, with a suitable choice of function spaces. Specifically, we set $X=L^2(\T)$, $D(A)=H^4(\T)$, $\alpha=1/2$, and $X_{1/2}=H^2(\T)$.

Since $ \|v_{xx}\|_{L^2(\T)}^2
=\langle v_{xxxx},v\rangle_{L^2(\T)}
\le \|v_{xxxx}\|_{L^2(\T)}\,\|v\|_{L^2(\T)}$, it follows that $H^2(\T)$ is a space of class $J_{1/2}$ (see~\cite[Definition~3.2.1]{LLMP04}) between $L^2(\T)$ and $H^4(\T)$. 

The operator $A$ is nonpositive, since $\langle Av,v\rangle_{L^2(\T)} =-\ep\|v_{xx}\|_{L^2(\T)}^2$. Since $A$ is also self-adjoint, it follows from~\cite[Proposition~2.2.1]{LLMP04} that $A$ is sectorial in the sense of~\cite[Definition~1.3.1]{LLMP04}.

Moreover, the linear evolution generated by $A$ is bounded on $H^2(\T)$, because it is contractive on $L^2(\T)$ and commutes with spatial derivatives. In particular, condition~(6.28) in~\cite{LLMP04} is satisfied.

Fix $R > 0$, and let $v, w \in H^2(\T)$ satisfy $\|v\|_{H^2(\T)} \le R$ and $\|w\|_{H^2(\T)} \le R$. Using $F(v)=\phi''(v_x)v_{xx}$, we deduce that
    \[
        \|F(v)-F(w)\|_{L^2(\T)}
            \le \|\phi''\|_{L^{\infty}(-R,R)} \|(v-w)_{xx}\|_{L^2(\T)}
            + R \|\phi'''\|_{L^{\infty}(-R,R)}
             \|(v-w)_{xx}\|_{L^2(\T)},
    \]
where we used the inequality $\|g\|_{L^{\infty}(\T)} \le \|g_x\|_{L^2(\T)}$ for functions with zero mean. This implies that $F : H^2(\T) \to L^2(\T)$ is Lipschitz on bounded sets. Since $H^4(\T)$ is dense in $H^2(\T)$, we can apply~\cite[Theorem~6.3.2]{LLMP04} to obtain a unique maximal solution $u$ of~\eqref{eq:PM_ep}, with $u \in C^0([0,T_{f_\ep});H^2(\T))$ for some $T_{f_\ep} \in (0,+\infty]$. In addition, since $F$ does not depend on $t$, from~\cite[Proposition~6.3.3]{LLMP04} we deduce that $u$ belongs to $C^0((0,T_{f_\ep});H^4(\T)) \cap C^1((0,T_{f_\ep});L^2(\T))$.

Since $\phi \ge 0$, estimate~\eqref{eq: energy diss} implies that
    \[
        \|u_{xx}(t)\|_{L^2(\T)}^2
        \le\frac{2E_\ep(f_{\ep})}{\ep}, \qquad \forall t \in [0,T_{f_\ep}).
    \]
Combining this bound with
    \[
        \|u_x(t)\|_{L^2(\T)}^2
        \le\|u(t)\|_{L^2(\T)}\|u_{xx}(t)\|_{L^2(\T)},
    \]
and with \eqref{eq: L^2 diss} yields
    \[
        \sup_{0\le t<T_{f_\ep}}\|u(t)\|_{H^2(\T)}^2
        \le 3\biggl(\frac{\|f_{\ep}\|_{L^2(\T)}^2}{2}+\frac{E_\ep(f_{\ep})}{\ep}\biggr)
        <+\infty.
    \]
The continuation criterion in~\cite[Proposition~6.3.4]{LLMP04} implies $T_{f_\ep}=+\infty$.

Starting from the $H^4$ regularity just obtained, we apply~\cite[Proposition~6.3.3]{LLMP04} iteratively to the same solution on compact subintervals of $(0,+\infty)$, with $X=H^m(\T)$, $D(A)=H^{m+4}(\T)$, and $X_{1/2}=H^{m+2}(\T)$. As before, $F : H^{m+2}(\T) \to H^m(\T)$ is Lipschitz on bounded
sets. This yields arbitrarily high spatial regularity for positive times. Finally, repeated differentiation of the equation gives the corresponding time regularity.

If $f_{\ep}\in C^\infty(\T)$, the local existence theory can also
be applied at time zero in $H^m(\T)$ for every $m$.
By uniqueness and the time regularity for positive times, $u\in C^0([0,+\infty);H^m(\T))$ for every $m$.
The equation then yields time derivatives of all orders, continuous
up to $t=0$.
\end{proof}

\section{Compactness: proof of Theorem \ref{thm:main}}

The proof of Theorem~\ref{thm:main} relies on two lemmas, that we can prove for fixed times. The first one improves the convergence outside a suitable exceptional set. Here we say that a sequence $u_n\weakto u$ in $BV_\loc(\Omega)$ if $u_n\to u$ in $L^1(A)$ and the total variation of $u_n$ in $A$ is bounded for every open set $A$ whose closure is contained in $\Omega$.

\begin{lemma}\label{lemma:conv_nonzero}
Let $\{\ep_n\}\subset(0,+\infty)$ satisfy $\ep_n\to0$, and let
$\{u_n\}\subset H^4(\T)$. Let us set
\begin{equation}\label{defn:v_n}
v_n:=-\ep_n u_n ''' +\phi'(u_n '),
\end{equation}
and let us assume that there exist two functions $u\in L^2(\T)$ and $v\in C^0(\T)$ such that
$$u_n\weakto u \quad \text{weakly in }L^2(\T) \qquad\text{and}\qquad v_n \to v \quad \text{uniformly}.$$
Then $u_n \weakto u$ weakly in $BV_{\mathrm{loc}}(\{v \neq 0\})$. In particular, $u_n \to u$ strongly in $L^2 _\loc (\{v\neq 0\})$. 
\end{lemma}

\begin{proof}
Let $I:=(a,b)$ be an interval whose closure is contained into $\{v\neq 0\}$. Then $v$ has constant sign on $I$ and hence also $v_n$ has the same sign if $n$ is large enough. Let us assume that $v<0$ on $I$, so also $v_n<0$ if $n$ is large enough.

Then from \eqref{defn:v_n} we deduce that
$$\ep_n u_n '''(x) = \phi'(u_n'(x)) - v_n(x) \geq 0 \qquad \forall x \in I\cap \{u_n' \geq 0\},$$
and this implies that the function $(u_n')_+:=\max\{u_n',0\}$ is convex on $I$. 

We claim that this, together with the $L^2$ bound on $u_n$ coming from weak convergence, implies that $u_n'$ is bounded above in $I_\delta:=(a+\delta,b-\delta)$ for every $\delta\in (0,(b-a)/2)$, and in turn this implies that $\{u_n\}$ is bounded in $BV _\loc (I)$.

In order to prove this, let us assume that $(u_n')_+$ is not identically null in $I_\delta$, otherwise the claim is trivial, let us fix $x_n\in (a+\delta,b-\delta)$ such that $u_n'(x_n)>0$ and let us set $M:=\sup_{n\in \N} \|u_n\|_{L^2(I)}^2$.

Then, by convexity, we deduce that $u_n '(x)\geq u_n'(x_n)$ for every $x\in J_{n,\delta}$ where $J_{n,\delta}$ is either $(x_n-\delta,x_n)$ or $(x_n,x_n+\delta)$.

In both cases, we deduce that
\begin{multline}
M\geq \int_{J_{n,\delta}} u_n (x)^2\,dx \geq \int_{J_{n,\delta}} \left(u_n(x)-\frac{1}{\delta}\int_{J_{n,\delta}} u_n(y)\,dy\right)^2dx\\[1ex] \label{eq:above-u-prime}
=\frac{1}{2\delta}\iint_{J_{n,\delta}^2} (u_n(x)-u_n(y))^2\,dxdy \geq \frac{1}{2\delta}\iint_{J_{n,\delta}^2} u_n'(x_n)^2(y-x)^2\,dxdy = \frac{\delta^3}{12}\cdot u_n'(x_n)^2,
\end{multline}
which proves that $u_n'$ is bounded above by $\sqrt{12M\delta^{-3}}$ in $I_\delta$.

This means that $w_{n,\delta}(x):=u_n(x)-\sqrt{12M\delta^{-3}}x$ is a sequence of nonincreasing functions on $I_\delta$, with bounded $L^2$ norm. Then, if $\delta<(b-a)/4$, we deduce that  $|w_{n,\delta}|\geq \|w_{n,\delta}\|_{L^\infty (a+2\delta,b-2\delta)}$ on one of the two intervals $(a+\delta,a+2\delta)$ and $(b-2\delta,b-\delta)$, and hence it holds that
$$\int_{a+\delta} ^{b-\delta} w_{n,\delta}(x)^2\,dx \geq \delta\|w_{n,\delta}\|_{L^\infty (a+2\delta,b-2\delta)} ^2 \geq \delta\left(\frac{1}{2}\int_{a+2\delta} ^{b-2\delta} |w_{n,\delta}'(x)| \,dx\right)^2.$$

This means that $\{w_{n,\delta}\}$ is bounded in $BV((a+2\delta,b-2\delta))$, so the same is true also for $\{u_n\}$, and this is enough to deduce that $u_n\weakto u$ weakly in $BV _\loc(I)$.

The case in which $v>0$ on $I$ can be treated similarly, exploiting the concavity of the function $-(u_n')_-:=\min\{u_n',0\}$.

Finally, since $u_n\weakto u$ in $BV$ on every interval whose closure is contained into $\{v\neq 0\}$, it also converges weakly in $BV _\loc(\{v\neq 0\})$, and hence also strongly in $L^2 _\loc(\{v\neq 0\})$. 
\end{proof}

The second lemma shows that the possible defect in the convergence $v_n'u_n\to v'u$ is nonpositive.

\begin{lemma}\label{lemma:sign}
Let $\{\ep_n\}\subset(0,+\infty)$ satisfy $\ep_n\to0$, and let
$\{u_n\}\subset H^4(\T)$. Let $v_n$ be defined as in~\eqref{defn:v_n}, and assume that $\{v_n '\}$ is bounded in $L^2(\T)$ and 
$u_n\weakto u$ in $L^2(\T)$, for some
$u\in L^2(\T)$. 

Then
\begin{equation}\label{th:lemma_sign}
\limsup_{n\to +\infty} \int_{\T} v_n '(x) (u_n(x)-u(x))\,dx \leq 0.
\end{equation}
\end{lemma}

\begin{proof}
Let us set $\mu_n:=\phi'(u_n')u_n' + \ep_n (u_n'')^2$, which is a nonnegative function. We observe that
\begin{equation}\label{est:mu_n}
\int_\T \phi'(u_n')u_n'\leq \int_\T \mu_n = -\int_\T v_n' u_n \leq \|v_n'\|_{L^2(\T)}\|u_n\|_{L^2(\T)},
\end{equation}
and
\begin{equation}\label{est:phi'}
|\phi'(u_n')|\leq \|\phi'\|_{L^\infty(-1,1)} +\phi'(u_n')u_n'.
\end{equation}

As a consequence, we find that
\begin{equation}\label{est:v_n-mean}
\left|\int_\T v_n\right|=\left|\int_\T \phi'(u_n')\right|\leq \|\phi'\|_{L^\infty(-1,1)} + \|v_n'\|_{L^2(\T)}\|u_n\|_{L^2(\T)},
\end{equation}
and hence, since $\{v_n'\}$ is bounded in $L^2(\T)$, we deduce that $\{v_n\}$ is bounded in $H^1(\T)$. 

Moreover, up to restricting to a subsequence (not relabeled) we can assume that the limsup in \eqref{th:lemma_sign} is a limit, so it is enough to prove \eqref{th:lemma_sign} on a further subsequence.

In particular, we can assume that there exists a function $v\in H^1(\T)$ such that
$$v_n\to v \quad\text{uniformly}\qquad \text{and} \qquad v_n' \weakto v' \quad\text{weakly in }L^2(\T),$$
and, thanks to \eqref{est:mu_n}, also that there exist finite measures $\mu,\nu\in \M(\T)$, with $\mu\geq 0$, such that
\begin{equation}\label{eq:conv_meas}
\mu_n\,dx\stackrel{*}{\weakto} \mu \qquad\text{and}\qquad v_n'u_n \stackrel{*}{\weakto} \nu \qquad \text{weakly* in }C^0 (\T)'.
\end{equation}

Moreover, Lemma~\ref{lemma:conv_nonzero} implies that
\begin{equation}\label{strong_nonzero}
u_n\to u \qquad\text{strongly in }L^2_\loc(\{v\neq 0\}).
\end{equation}

In particular, using that $v_n ' u_n\stackrel{*}{\weakto} \nu$ and that $v_n'\weakto v'$ we get
\begin{equation*}
\lim_{n\to +\infty} \int_\T v_n' (u_n-u)\,dx= \nu(\T) -\int_\T v'u\,dx,
\end{equation*}
so \eqref{th:lemma_sign} is equivalent to proving that
\begin{equation}\label{th:lemma_sign_equiv}
\nu(\T)\leq \int_\T v'u\,dx.
\end{equation}

In fact, we claim that
\begin{equation}\label{eq:nu_v'u}
\nu(\T)=-\mu(\T) \qquad \text{and}\qquad \int_\T v'u\,dx = -\mu(\{v\neq 0\}),
\end{equation}
so that
\begin{equation*}
\int_\T v'u\,dx-\nu(\T)=\mu(\{v=0\})\geq 0,
\end{equation*}
which clearly implies \eqref{th:lemma_sign_equiv}, and hence \eqref{th:lemma_sign}.

The first identity in \eqref{eq:nu_v'u} follows directly from the equality in \eqref{est:mu_n}.

In order to prove the second claim in \eqref{eq:nu_v'u}, we need to exploit \eqref{strong_nonzero}, which implies in particular that $v_n'u_n\weakto v'u$ locally on $\{v\neq 0\}$. Thus, let us introduce a cut-off function $\chi\in C^\infty(\R;[0,1])$ such that $\chi(x)=0$ for every $x\in [-1,1]$ and $\chi(x)=1$ for every $x\in \R\setminus [-2,2]$, and let us set $\chi_\delta(x):=\chi(x/\delta)$, so that $\chi_\delta$ is supported away from $[-\delta,\delta]$.

Let also $\{\tilde{v}_j\}\subset C^\infty(\T)$ be a sequence of smooth functions such that $\tilde{v}_j\to v$ in $H^1(\T)$, and hence also uniformly. Then with some integration by parts we obtain that
\begin{align}
\int_\T \chi_\delta(\tilde{v}_j) v_n' u_n &= -\int_\T \chi_\delta'(\tilde{v}_j)\tilde{v}_j' v_n u_n + \chi_\delta(\tilde{v}_j) v_n u_n'\nonumber\\
&= -\int_\T \chi_\delta'(\tilde{v}_j) \tilde{v}_j' v_n u_n + \chi_\delta(\tilde{v}_j) \phi'(u_n') u_n' - \chi_\delta(\tilde{v}_j)  \ep_n u_n''' u_n'\nonumber\\
&= -\int_\T \chi_\delta'(\tilde{v}_j)\tilde{v}_j'v_n u_n +\chi_\delta(\tilde{v}_j) \mu_n + \chi_\delta'(\tilde{v}_j)\tilde{v}_j' \ep_n u_n'' u_n'.
\label{eq:int_by_parts1}
\end{align}

The last term vanishes in the limit $n\to+\infty$, because
    \begin{align}
        \int_\T \ep_n |u_n'' u_n'| & \leq \ep_n^{1/2}\|\ep_n ^{1/2} u_n''\|_{L^2(\T)}\|u_n'\|_{L^2(\T)} \nonumber\\[1ex]
        & \leq \ep_n^{1/4} \|\ep_n ^{1/2} u_n''\|_{L^2(\T)}^{3/2} \|u_n\|_{L^2(\T)}^{1/2} \nonumber\\[1ex]
        & \leq \ep_n^{1/4} \|\mu_n\|_{L^1(\T)}^{3/4} \|u_n\|_{L^2(\T)}^{1/2}, \label{est:u''u'}
    \end{align}
and the norms in the right-hand side are bounded by \eqref{est:mu_n} and the assumptions on $v_n'$ and $u_n$.

We also observe that $\chi_\delta\circ \tilde{v}_j$ is supported away from $\{v=0\}$, at least if $j$ is large enough that $\|\tilde{v}_j - v\|_{L^\infty(\T)}<\delta$, hence we can pass to the limit $n\to +\infty$ in \eqref{eq:int_by_parts1} using \eqref{strong_nonzero} in the left-hand side, so we obtain that
$$\int_\T \chi_\delta(\tilde{v}_j)v'u\,dx = -\int_\T \chi_\delta'(\tilde{v}_j)\tilde{v}_j' vu\,dx - \int_\T \chi_\delta(\tilde{v}_j)\,d\mu.$$

Letting also $j\to +\infty$, since $\chi_\delta\circ\tilde{v}_j\to \chi_\delta\circ v$ in $H^1(\T)$, we get
\begin{equation}
\int_\T \chi_\delta(v)v'u\,dx = -\int_\T \chi_\delta '(v)v' vu\,dx - \int_\T \chi_\delta(v)\,d\mu.\label{eq:limit_psi_chi}
\end{equation}

The last step consists in letting $\delta\to 0^+$. To this end we observe that
\begin{equation*}
\int_\T |\chi_\delta '(v)v' vu|\,dx = \int_{\{\delta<|v|<2\delta\}} |\chi'(v/\delta)|\cdot \frac{|v|}{\delta}\cdot |v' u|\,dx
\leq 2\|\chi'\|_{L^\infty(\R)} \int_{\{\delta<|v|<2\delta\}} |v' u|\,dx,
\end{equation*}
and hence, by dominated convergence, we get
$$\lim_{\delta \to 0^+} \int_\T |\chi_\delta '(v)v' vu|\,dx =0,$$

For the other terms in \eqref{eq:limit_psi_chi}, since $\chi_\delta(v(x))\to \mathbbm{1}_{\{v\neq 0\}}(x)$ for every $x\in \T$, we can just use dominated convergence theorem and the fact that $v'=0$ almost everywhere on $\{v=0\}$, so we deduce that
$$\int_\T v'u\,dx=\int_{\{v\neq 0\}} v'u\,dx = - \mu(\{v\neq 0\}),$$
which is exactly the second claim in \eqref{eq:nu_v'u}.
\end{proof}

At this point, the proof of Theorem~\ref{thm:main} is just a matter of technicalities to ensure that the few exceptional times for which we cannot apply the previous results do not actually matter.

\begin{proof}[Proof of Theorem~\ref{thm:main}]
Let us fix $T>0$. From \eqref{eq: energy diss} \eqref{eq: L^2 diss}, the initial energy bound \eqref{hp:energy_bound} and $L^2$-convergence of initial data, we deduce that there exists a subsequence $\ep_n\to 0^+$ and a function $u\in H^1(0,T;L^2(\T))$ such that
\begin{equation}\label{weak_conv_un}
u^n:=u_{\ep_n}\weakto u \qquad \text{weakly in }H^1(0,T;L^2(\T)),
\end{equation}
which implies in particular that $u_n(t_n)\weakto u(t)$ whenever $t_n\to t$. Our goal is to improve this weak convergence to strong convergence.

To this end, let us set
$$v^n := -\ep_n u^n _{xxx} + \phi'(u^n_x)  \qquad I^n(t):=\int_\T v^n _x(t,x)(u^n(t,x)-u(t,x))\,dx.$$ 

For every $M>0$, let us define
\begin{equation} \label{eq:TM}
    \mathcal{T}_M ^n:= \left\{t\in [0,T]: \int_{\T} v^n_x(t,x)^2\,dx \leq M \right\}.
\end{equation}

Then we claim that
\begin{equation}\label{est:I_in_T}
\limsup_{n\to +\infty} \sup_{t\in \mathcal{T}_M ^n} I^n(t)\leq 0.
\end{equation}

Indeed, if this were false, then we could find a sequence $t_n \in \mathcal{T}^n _M$ such that
$$\liminf_{n\to+\infty} I^n(t_n)>0,$$
but this contradicts Lemma~\ref{lemma:sign} applied with $u_n(x)=u^n(t_n,x)$ and $v_n(x)=v^n(t_n,x)$.

On the other hand, from \eqref{eq: L^2 diss} and \eqref{eq: energy diss} we deduce that
\begin{equation}\label{est:I_out_T}
\int_{[0,T]\setminus \mathcal{T}_M ^n} |I^n(t)|\,dt \leq 2\|f\|_{L^2(\T)} \int_{[0,T]\setminus \mathcal{T}_M ^n} \|v^n _x(t) \|_{L^2(\T)}\,dt \leq 2\|f\|_{L^2(\T)} \frac{E_{\ep_n}(f_{\ep_n})}{\sqrt{M}}.
\end{equation}

Combining \eqref{est:I_in_T} and \eqref{est:I_out_T}, we deduce that for every $t\in [0,T]$ it holds that
$$\limsup_{n\to +\infty}\int_0 ^t I^n(s)\,ds\leq  \frac{2\|f\|_{L^2(\T)}}{\sqrt{M}} \limsup_{\ep\to 0^+} E_\ep(f_\ep),$$
and hence, since $M$ can be chosen arbitrarily large, we have that
\begin{equation}\label{est:I}
\limsup_{n\to +\infty}\int_0 ^t I^n(s)\,ds\leq 0 \qquad \forall t\in [0,T]. 
\end{equation}

Now we compute
\begin{align*}
\frac{d}{dt} \int_\T (u^n(t,x)-u(t,x))^2\,dx &=2\int_{\T}(u^n(t,x)-u(t,x))(u^n _t(t,x)-u_t(t,x))\,dx\\
&=2\int_{\T}(u^n(t,x)-u(t,x))(v^n _x(t,x)-u_t(t,x))\,dx\\
&=2I^n(t)-2\int_{\T}(u^n(t,x)-u(t,x))u_t(t,x)\,dx,
\end{align*}
and therefore, since the function $t\mapsto \|u_n(t)-u(t)\|_{L^2(\T)} ^2$ is absolutely continuous, for every $t\in [0,T]$ it holds that
\begin{multline*}
\int_\T (u^n(t,x)-u(t,x))^2\,dx - \int_\T (f_{\ep_n}(x)-f(x))^2\,dx\\
=\int_0 ^t 2I^n(s) \,ds -2\int_0 ^t ds \int_{\T} (u^n(s,x)-u(s,x))u_t(s,x)\,dx.
\end{multline*}

We can now pass to the limit $n\to +\infty$ using \eqref{weak_conv_un}, \eqref{est:I} and the assumption $f_\ep \to f$ in $L^2(\T)$, so we obtain that
$$\limsup_{n\to +\infty}\int_\T (u^n(t,x)-u(t,x))^2\,dx \leq 0 \qquad\forall t\in [0,T],$$
and this means that $u_n(t)\to u(t)$ strongly in $L^2 (\T)$ for every $t\in [0,T]$. Recalling \eqref{eq:holder-time}, we can apply Arzelà-Ascoli theorem which yields
$$u_n\to u \qquad \text{in }C^0([0,T];L^2 (\T)).$$

Extracting a further subsequence, we also get convergence in $C^0([0,T];L^2 (\T))$ for every $T>0$ and almost everywhere in $(0,+\infty)\times \T$.
\end{proof}

\begin{rmk}[Compactness on the real line]\label{rmk:R}
\begin{em}
With a small additional effort, the same proof can be adapted to the case in which $\T$ is replaced with the whole real line $\R$. Indeed, Lemma~\ref{lemma:conv_nonzero} is a local statement and works without modifications. As for Lemma~\ref{lemma:sign}, there are two points that require more care.

The first one is how to obtain compactness for $\{v_n\}$ from the $L^2$ bound on $\{v_n'\}$. Indeed in this case we cannot get boundedness of $\{v_n\}$ in $H^1(\R)$, but we can obtain a local version by showing that $\{v_n\}$ is bounded in $L^\infty(\R)$.

To this end we fix a nonnegative function $\rho\in C^\infty _c (\R , [0,+\infty])$  with$\int_\R \rho=1$. Then it holds that
\begin{equation*}
|v_n(0)|\leq \left|\int_{\R} \rho v_n\right| + \int_{\R} \rho(y) |v_n(y)-v_n(0)|\,dy \leq \left|\int_{\R} \rho v_n\right| +  \|v_n'\|_{L^2} \int_{\R} \rho(y) |y|^{1/2}\,dy,
\end{equation*}
so \eqref{est:mu_n} and \eqref{est:phi'} yield
\begin{align*}
\left|\int_{\R} \rho v_n\right| &= \left|\int_\R \rho \phi'(u_n') + \ep_n u_n\rho'''\right|\\[1ex]
&\leq \int_\R \rho \|\phi'\|_{L^\infty(-1,1)} +\rho \phi'(u_n')u_n' + \ep_n |u_n\rho'''|\\[1ex]
&\leq \|\phi'\|_{L^\infty(-1,1)} + \|\rho\|_{L^\infty(\R)} \|v_n'\|_{L^2(\R)}\|u_n\|_{L^2(\R)} + \ep_n\|u_n\|_{L^2(\R)}\|\rho'''\|_{L^2(\R)},
\end{align*}

This means that $|v_n(0)|$ is bounded and, by translation, we deduce that $\|v_n\|_{L^\infty(\R)}$ is also bounded by the same constant. Hence we find a subsequence of $\{v_n\}$ converging weakly to some $v\in H^1 _\loc (\R)\cap L^\infty(\R)$, with $v' \in L^2(\R)$.

The second issue is that we have to test \eqref{eq:conv_meas} with compactly supported functions, so we need to add a cut-off $\psi\in C^\infty _c(\R)$ in all the computations.

However, using integration by parts as in \eqref{eq:int_by_parts1} and passing to the limit, one gets
$$\int_{\R} \psi\,d\nu= -\int_\R \psi' vu\,dx - \int_\R \psi\,d\mu,$$
and, adding the cut-off $\chi_\delta(\tilde{v}_j)$, also
$$\int_{\R} \psi v'u\,dx= -\int_\R \psi' vu\,dx - \int_{\{v\neq 0\}} \psi\,d\mu.$$

These identities yield $\nu(\R)=-\mu(\R)$ and $v'u\,dx-d\nu=\mu\mres\{v=0\}$, from which we deduce that
$$\lim_{n\to +\infty} \int_\R v_n' (u_n-u)=\lim_{n\to +\infty} \int_\R -\mu_n -v_n' u \leq -\mu(\R) -\int_\R v'u\,dx=-\mu(\{v=0\})\leq 0,$$
namely \eqref{th:lemma_sign} holds also in this setting.

At this point, the compactness theorem follows as in the periodic case.
\end{em}
\end{rmk}

\section{Qualitative properties of limit evolutions}

This section is devoted to the proof of Theorem~\ref{thm:monotonicity}. To this end, we follow the strategy developed in \cite{PM-TV}, namely we show that any limit of solutions of the regularized problems belongs to a general class of evolutions for which we can prove that maximum principle holds and that the total variation does not increase during the flow. Unfortunately, the regularity provided by the compactness theorem is not enough to apply directly the result of \cite{PM-TV}. Nonetheless, the general strategy still works and only requires two main technical adjustments.

\subsection{Maximum principle and total variation: proof of Theorem \ref{thm:monotonicity}} \label{sez:max-BV}

Let us start with the definition of weak $uv$-evolution, which extends \cite[Definition~2.8]{PM-TV} to our low regularity setting.

\begin{defn}[Weak $uv$-evolution] \label{defn_uv-evol}
\begin{em}

A \emph{weak $uv$-evolution} is a pair of measurable functions
\begin{equation}
u:[0,+\infty)\times\T\to\R
\qquad\text{and}\qquad
v:[0,+\infty)\times\T\to\R
\nonumber
\end{equation}
with the following properties. 
\begin{itemize}

\item (Regularity). The functions $u$ and $v$ satisfy
\begin{gather}
u\in H^1(0,T; L^2(\T)) \qquad \forall T>0,
\label{hp:reg-u}
\\[0.5ex]
v\in L^2(0,T;H^1(\T)) \qquad \forall T>0.
\label{hp:reg-v}
\end{gather}

\item (Evolution equation). It holds that
\begin{equation}
u_{t}(t,x)=v_{x}(t,x)
\qquad
\text{almost everywhere in }(0,+\infty)\times\T.
\label{hp:eqn-uv}
\end{equation}

\item (Sign condition). For almost every $t>0$
\begin{equation}
v(t,x) u_x(t,x) \geq 0
\qquad
\text{in the sense of $\D'(\T)$,}
\label{hp:sign-uv}
\end{equation}
namely
$$-\int_\T u(t,x)\bigl[v(t,x)\psi'(x)+v_x(t,x)\psi(x)\bigr]\,dx\geq 0\qquad \forall \psi\in C^\infty (\T;[0,+\infty)).$$

\end{itemize}

\end{em}\end{defn}

This definition is motivated by the following result, where we show that any possible limit of solutions to the regularized equation is indeed a weak $uv$-evolution.

\begin{prop} \label{prop:uv-existence}
Let $u$ be as in Theorem~\ref{thm:monotonicity}. Then there exists a function $v:[0,+\infty)\times \T \to \R$ such that the couple $(u,v)$ is a weak $uv$-evolution.
\end{prop}

\begin{proof}
Let $\ep_n\to 0^+$ be an infinitesimal sequence, $u^n:=u^{\ep_n}$ be a sequence of solutions as in Theorem~\ref{thm:main} such that \eqref{strong_conv_un} holds, and let us set
\begin{equation*}
    v^n:=-\ep_n u^n _{xxx} +\phi'(u^n_x),
\end{equation*}
so the equation \eqref{eq:PM_ep} reads $u^n _t=v^n _x$.

Let us fix $T>0$. By \eqref{eq: energy diss}, we know that $\{v^n _x\}$ is bounded in $L^2((0,T)\times \T)$ and arguing as in \eqref{est:v_n-mean} and using \eqref{eq: L^2 diss} we deduce that
$$\int_0 ^T \left|\int_\T v^n(t,x)\,dx \right|^2 dt\leq 2T\|\phi'\|_{L^\infty (-1,1)}^2 + 2\|f_{\ep_n}\|_{L^2(\T)} ^2 \int_0 ^T \int_\T (v^n _x) ^2 \,dx \,dt.$$

By the Poincaré inequality, this implies that $\{v_n\}$ is bounded in $L^2(0,T;H^1(\T))$, and hence there exists $v\in L^2 (0,T;H^1(\T))$ such that, up to a subsequence, $v^n\weakto v$ and $v^n_x \weakto v_x $ in $L^2((0,T)\times \T)$. In particular, \eqref{hp:reg-v} holds true.

Moreover, we observe that \eqref{hp:reg-u} is an immediate consequence of \eqref{strong_conv_un} and \eqref{eq: energy diss}, and passing to the limit in the equation we obtain that $u_t=v_x$, that is \eqref{hp:eqn-uv}. 

We are left to check \eqref{hp:sign-uv}. To this end, let us fix test functions $\psi\in C^\infty (\T;[0,+\infty))$ and $\eta\in C^\infty_c ((0,T);[0,+\infty))$. Then we have
\begin{align}
-\int_0 ^T \eta(t)\,dt \int_\T u^n (v^n_x \psi + v^n \psi')\,dx &= \int_0 ^T \eta(t)\, dt \int_\T v^n u^n_x \psi \,dx\nonumber\\
&= \int_0 ^T \eta(t)\, dt \int_\T \bigl\{[\ep_n(u^n _{xx})^2 +\phi'(u^n _x)u^n _x]\psi + \ep_n u^n _{xx} u^n _x \psi' \bigr\} \,dx\nonumber\\
&\geq \int_0 ^T \eta(t)\, dt \int_\T \ep_n u^n _{xx} u^n _x \psi' \,dx.\label{sign_condition_n}
\end{align}
The right-hand side converges to zero as $n\to +\infty$, because arguing as in \eqref{est:u''u'} and exploiting the usual energy and $L^2$ bounds \eqref{eq: energy diss} and \eqref{eq: L^2 diss} we get
\begin{align*}
\int_{\T}\ep_n |u^n _{xx} u^n _x \psi'|\,dx &\leq \ep_n ^{1/4} \|\ep_n^{1/2} u^n_{xx}\|_{L^2(\T)} ^{3/2}\|u^n\|_{L^2(\T)}^{1/2} \|\psi'\|_{L^\infty(\T)}\\
&\leq  \ep_n^{1/4} \big( 2 E_{\ep_n} (f_{\ep_n}) \big)^{3/4} \|f_{\ep_n}\|_{L^2(\T)} ^{1/2}\|\psi'\|_{L^\infty(\T)},
\end{align*}
at every time $t\in [0,T]$.

Thus, passing to the limit in \eqref{sign_condition_n}, we get 
$$-\int_0 ^T \eta(t)\,dt \int_\T u (v_x \psi + v \psi')\,dx \geq 0.$$

Since $\eta$ is arbitrary, this means that $\langle v u_x,\psi\rangle\geq 0$ for almost every $t\in (0,T)$. At this stage, the exceptional sets of times might depend on $\psi$, but applying this on a countable set of test functions that is dense in $C^1(\T;[0,+\infty))$, we do obtain \eqref{hp:sign-uv} with a single negligible set of exceptional times, so we conclude the proof.
\end{proof}

At this point, the proof of Theorem~\ref{thm:monotonicity} follows from the following result, where we show that all $uv$-evolutions satisfy the required monotonicity properties. We remark that, a posteriori, the function $u$ in a weak $uv$-evolution has bounded total variation for every $t>0$ if this is true for $t=0$, so it also fits into the framework from \cite{PM-TV}.

\begin{thm}[Monotonicity properties of weak $uv$-evolutions]\label{thm:uv-monotonicity}
Let $(u,v)$ be a weak $uv$-evolution. Then the following monotonicity results hold true (here we always consider the representative of $u$ that is continuous with values in $L^{2}(\T)$).

\begin{enumerate}
\renewcommand{\labelenumi}{(\arabic{enumi})}

\item  \emph{(Maximum principle).} For every $t\geq 0$, let $M^{+}(t)$ and $M^{-}(t)$ denote, respectively, the (essential) supremum and infimum of the function $x\mapsto u(t,x)$.

Then, if $u(0,\cdot)$ is bounded, the function $t\mapsto M^{+}(t)$ is nonincreasing, while the function $t\mapsto M^{-}(t)$ is nondecreasing.

\item  \emph{(Monotonicity of the total variation).} For every $t\geq 0$, let $\TV (t)$ denote the total variation of the function $x\mapsto u(t,x)$.

Then, if $u(0,\cdot)$ has bounded variation, the function $t\mapsto \TV(t)$ is nonincreasing.
\end{enumerate}
\end{thm}

Before proceeding with the actual proof, let us provide a sketch in the smooth case, to illustrate the arguments used in \cite{PM-TV}. The main idea is that \eqref{hp:eqn-uv} and \eqref{hp:sign-uv} are exactly what we need to show that the entropy
$$t\mapsto \int_\T \Psi(u(t,x))\,dx$$
is nonincreasing for every convex function $\Psi:\R\to\R$.

In fact it holds that
\begin{multline}
\frac{d}{dt} \int_\T \Psi(u(t,x))\,dx = \int_\T \Psi'(u(t,x))u_t(t,x)\,dx\\
=\int_\T \Psi'(u(t,x))v_x(t,x)\,dx= - \int_\T \Psi''(u(t,x))v(t,x)u_x(t,x)\,dx
\label{eq:d/dt_psi(u)}
\end{multline}
and the last term is nonpositive thanks to \eqref{hp:sign-uv} when $\Psi$ is convex.

If we fix $t_0\geq 0$ and a convex function $\Psi$ such that
$$\Psi(z)=0 \iff z\in \left[\inf_{x\in\T} u(t_0,x), \sup_{x\in\T} u(t_0,x) \right],$$
we find that
\begin{equation}\label{choice_Psi}
\int_\T \Psi(u(t,x))\,dx = 0 \qquad \forall t\geq t_0,
\end{equation}
and this means that
$$\inf_{x\in\T} u(t_0,x)\leq \inf_{x\in\T} u(t,x)\leq \sup_{x\in\T} u(t,x)\leq \sup_{x\in\T} u(t_0,x) \qquad \forall t>t_0,$$
so this proves the maximum principle.

As for the total variation, the idea is to replicate the computation \eqref{eq:d/dt_psi(u)} replacing $u$ with the function $U^m:(0,+\infty)\times \Omega_m\to\R$ where
\begin{equation}\label{defn:U^m}
U^m(t,x_1,\dots,x_{2m}):=\sum_{j=1} ^{m} u(t,x_{2j})-u(t,x_{2j-1}),
\end{equation}
and
$$\Omega_m:=\{(x_1,\dots,x_{2m})\in \T^{2m}:x_1<x_2<\dots<x_{2m}\},$$
where the inequalities should be interpreted in the sense that, if we travel in the positive direction on $\T$ starting from $x_1$, then we encounter the points $x_i$ in increasing order.

We observe that $U^m$ solves $U^m _t = \div_x V^m$, where
$$V^m(t,x):=(-v(t,x_1),v(t,x_2),\dots,-v(t,x_{2m-1}),v(t,x_{2m}))$$
is a vector-field on $\T^{2m}$, and \eqref{hp:sign-uv} yields $V^m \cdot \nabla U^m \geq 0$. Then a computation similar to \eqref{eq:d/dt_psi(u)} gives
\begin{align}
\frac{d}{dt} \int_{\Omega_m} \Psi(U^m(t,x))\,dx &= \int_{\Omega_m} \Psi'(U^m(t,x))\div_x V^m(t,x) \,dx\nonumber\\[1ex]
&= -\int_{\Omega_m} \Psi''(U^m(t,x)) V^m(t,x)\cdot \nabla U^m(t,x)\nonumber\\[0.5ex]
&\quad + \int_{\partial \Omega_m} \Psi'(U^m(t,x)) V^m(t,x)\cdot \nu_{\partial \Omega_m}(x)\,d\mathcal{H}^{2m-1}(x),\label{eq:d/dt_psi(U^m)}
\end{align}
and the first addendum in the right-hand side is nonpositive.

As for the boundary term, we observe that $\partial \Omega_m$ consists of $2m$ faces $F_i:=\overline{\Omega}_m\cap \{x_i=x_{i+1}\}$ for $i\in \{1,\dots,2m\}$, with the understanding that $x_{2m+1}:=x_1$. On each of these faces, there is a cancellation in \eqref{defn:U^m}, so that
\begin{equation}\label{eq:boundary_cancel}
U^m(t,x_1,\dots,x_{2m})=U^{m-1}(t,x_1,\dots x_{i-1},x_{i+2},\dots ,x_{2m}) \qquad \text{on }F_i,
\end{equation}
with the obvious interpretation when $i=2m$.

If we argue by induction on $m$, then the induction hypothesis gives monotonicity of the supremum and infimum of $U^{m-1}$ and, since clearly
$$\sup_{x'\in \Omega_{m-1}} U^{m-1}(t,x')\leq \sup_{x\in \Omega_{m}} U^{m}(t,x)$$
for every $t\geq 0$, then choosing a convex $\Psi$ so that
\begin{equation}\label{choice_Psi_U}
\Psi(z)=0 \iff z\leq \sup_{x\in\Omega_m} U^m(t_0,x),
\end{equation}
it follows that $\Psi(U^m(t,x))=0$ on $\partial \Omega_m$ for every $t\geq t_0$ and hence \eqref{eq:d/dt_psi(U^m)} yields the maximum principle for $U^m$. Finally, we conclude by observing that
$$\TV(t)=2 \sup_{m\in\N} \sup_{x\in \Omega_m} U^m(t,x),$$
and that the supremum of nonincreasing functions is nonincreasing.

In \cite{PM-TV}, the above argument was adapted to the case of $u\in BV$ using the BV chain rule to justify \eqref{eq:d/dt_psi(u)} and \eqref{eq:d/dt_psi(U^m)}, and taking into account the Neumann boundary conditions since the case of an interval was considered.

Here we have even less regularity, but the same computation can be justified using the following lemma, which provides a way to exploit the sign condition without using the chain rule to differentiate $\Psi'(u)$ with respect to space.

\begin{lemma}\label{lemma:distr_chain}
Let $\Psi\in C^2(\R)$ be a convex function, with $\Psi''$ globally bounded. Let $N\geq 1$ be an integer, $U\in L^2(\T^N)$ be a function and $V\in H^1 (\T^N;\R^N)$ be a vector-field satisfying
$$V\cdot \nabla U:= \div(UV)-U \div V \geq 0 \qquad \text{in }\D'(\T^N).$$

Then it holds that
\begin{equation}\label{th:distr_chain}
\Psi'(U)\div V \leq \div (\Psi'(U)V) \qquad \text{in }\D'(\T^N)
\end{equation}
\end{lemma}

\begin{proof}
Let $\{\rho_j\}\subset C^\infty _c(\R^N)$ be a sequence of nonnegative mollifiers and let us set $U_j:=U*\rho_j$. From the Leibniz rule and chain rule for Sobolev functions we deduce that
\begin{align}
\div (\Psi'(U_j)V)&=\Psi'(U_j) \div V + \Psi''(U_j) V\cdot \nabla U_j\nonumber\\[0.5ex]
&=\Psi'(U_j) \div V + \Psi''(U_j) (V\cdot \nabla U)*\rho_j + \Psi''(U_j)[V \cdot \nabla U_j - (V\cdot \nabla U)*\rho_j]\nonumber\\[0.5ex]
&\geq \Psi'(U_j)\div V + \Psi''(U_j)[V\cdot \nabla U_j - (V \cdot \nabla U)*\rho_j],\label{eq:commutator}
\end{align}
where the inequality follows from the assumption $V\cdot \nabla U \geq 0$ and the convexity of $\Psi$.

We observe that $U_j\to U$ in $L^2 (\T^N)$ and $\Psi'$ is Lipschitz, so $\Psi'(U_j)\to \Psi'(U)$ in $L^2 (\T^N)$, while \cite[Lemma~II.1]{DiPerna-Lions} (applied to the periodic extensions of $U$, $V$ to $\R^N$) states that
$$(V\cdot \nabla U)* \rho_j - V\cdot \nabla U_j \to 0 \qquad \text{in }L^1 (\T^N).$$

Therefore, we can pass to the limit in \eqref{eq:commutator}, at least in the sense of distributions, and we obtain exactly \eqref{th:distr_chain}.
\end{proof}

We can now prove Theorem~\ref{thm:uv-monotonicity}.

\begin{proof}[Proof of Theorem~\ref{thm:uv-monotonicity}]
Let us start with the maximum principle. Let $\Psi\in C^2(\R)$ be a convex function with bounded second derivative. Then, as in \eqref{eq:d/dt_psi(u)} we have that
$$\frac{d}{dt} \int_\T \Psi(u(t,x))\,dx = \int_\T \Psi'(u(t,x))u_t(t,x)\,dx =\int_\T \Psi'(u(t,x))v_x(t,x)\,dx,$$
and hence Lemma~\ref{lemma:distr_chain} yields
$$\frac{d}{dt} \int_\T \Psi(u(t,x))\,dx=\langle\Psi'(u(t,\cdot))v_x(t,\cdot),1\rangle \leq \langle (\Psi'(u(t,x))v(t,x))_x,1\rangle=0.$$

Choosing $\Psi$ as in \eqref{choice_Psi} we obtain the maximum principle.

As for the total variation, we still argue by induction on $m$ to prove that the function $U^m$ defined in \eqref{defn:U^m} satisfies a maximum principle for every $m\in\N$, but now there is one additional complication in adapting \eqref{eq:d/dt_psi(U^m)}, due to the fact that $U^m$ is not regular enough to admit a trace on $\partial \Omega_m$, so also \eqref{eq:boundary_cancel} becomes more delicate. This can be fixed by introducing, for every $\delta>0$, a cut-off function $\eta_\delta\in C^\infty (\Omega_m;[0,1])$ such that
$$\eta_\delta(x)=0\quad \text{if}\quad \dist(x,\partial \Omega_m)\leq \delta, \qquad \eta_\delta(x)=1 \quad\text{if}\quad \dist(x,\partial \Omega_m)\geq 2\delta,$$
and $\|\nabla \eta_\delta\|_\infty \leq C/\delta$ for some constant $C>0$.

Let us also fix $S\geq 0$ and let us set $M_S:=\sup_{x\in \Omega_m} U^{m}(S,x)$. Then we fix a convex function $\Psi\in C^2(\R)$ such that \eqref{choice_Psi_U} holds. Since we already know that the maximum principle holds, so $U^m$ is uniformly bounded, we do not even need to assume boundedness of $\Psi''$ here.

Using again Lemma~\ref{lemma:distr_chain}, we compute
\begin{align}
\frac{d}{dt}\int_{\Omega_m} \Psi(U^m(t,x))\eta_\delta(x) \, dx &= \int_{\Omega_m} \Psi'(U^m(t,x))\div V^m(t,x) \eta_\delta(x) \, dx\nonumber\\
&\leq \int_{\Omega_m} \div(\Psi'(U^m(t,x)) V^m(t,x)) \eta_\delta(x) \, dx\nonumber\\
&=-\int_{\Omega_m} \Psi'(U^m(t,x)) V^m(t,x)\cdot \nabla \eta_\delta(x) \, dx\label{eq:d/dt_Psi(U^m)_eta}
\end{align}

By induction hypothesis we know that
$$U^{m-1}(t,x)\leq \sup_{x'\in \Omega_{m-1}} U^{m-1}(S,x') \leq M_S $$
for every $t>S$ and every $x\in \Omega_{m-1}$, so using the properties of $\Psi$ and $\eta_\delta$ we obtain that
\begin{align*}
\lefteqn{\left|\int_{\Omega_m} \Psi'(U^m(t,x)) V^m(t,x)\cdot \nabla \eta_\delta(x)\,dx \right| \leq \frac{C}{\delta}\int_{\{\dist_{\partial \Omega_m} <2\delta \}} \Psi'(U^m(t,x)) \|V^m(t)\|_\infty  \,dx}\\
&\hspace{8em}\leq \frac{C \|V^m(t)\|_\infty}{\delta}\sum_{i=1} ^{2m}\int_{\{\dist_{F_i} <2\delta \}} \Psi'(M_S + |u(t,x_{i+1})-u(t,x_i)|)  \,dx\\
&\hspace{8em}\leq \frac{C_{\Psi,\eta} \|V^m(t)\|_\infty}{\delta}\sum_{i=1} ^{2m}\int_\T dx_i \int_{0} ^{2\delta} |u(t,x_{i}+h)-u(t,x_i)| \,dh,
\end{align*}
and hence, by continuity of the translations in $L^2$, for every $T>S$ it holds
\begin{equation*}
\lim_{\delta\to 0^+} \int_S ^T dt \int_{\Omega_m} \Psi'(U^m(t,x))V^m(t,x)\cdot \nabla \eta_\delta(x) \,dx = 0.
\end{equation*}

Therefore, from \eqref{eq:d/dt_Psi(U^m)_eta} we deduce that
\begin{align*}
\lefteqn{\int_{\Omega_m} \Psi(U^m(T,x))\, dx-\int_{\Omega_m} \Psi(U^m(S,x))\, dx}\\
&\qquad=\lim_{\delta\to 0^+}\int_{\Omega_m} \Psi(U^m(T,x))\eta_\delta(x)\, dx-\int_{\Omega_m} \Psi(U^m(S,x))\eta_\delta(x)\, dx\\
&\qquad=\lim_{\delta\to 0^+} \int_S ^T \left[\frac{d}{dt}\int_{\Omega_m} \Psi(U^m(t,x))\eta_\delta(x) \, dx\right] dt \leq 0,
\end{align*}
and this proves the maximum principle for $U^m$, which in turn implies the monotonicity of the total variation.
\end{proof}

\subsection{Selection properties of the limits: proof of Theorem \ref{thm:key-1-4}}

Throughout this section, we assume that $\phi$ is given
by~\eqref{defn:phi_PM}. Our main result provides some evidence of a
selection mechanism associated with the fourth order
regularization~\eqref{eq:PM_ep}.

As discussed in the introduction,
Kim and Yan constructed infinitely many
global, locally Lipschitz distributional solutions for every smooth
nonconstant initial datum with homogeneous Neumann conditions on a
bounded interval~\cite{2018-Nonlinearity-KimYan}. These solutions become smooth after a finite time.
By even reflection, the same conclusion holds on $\T$ whenever the
initial datum is even.

For the same Neumann problem, Gobbino proved that no global $C^1$
solution exists when the initial datum is
transcritical~\cite[Theorem~5.1]{2007-CPDE-Gobbino}. In the proof of Theorem~\ref{thm:key-1-4} we adapt his argument to show that,
for every smooth transcritical initial datum on $\T$, no global,
locally Lipschitz distributional solution of~\eqref{eq:pm_div}
can arise as a limit in the sense of~\eqref{strong_conv_un}. The key ingredient is Proposition~\ref{prop:key-4-3}, which shows that if
a limit $u$ of~\eqref{eq:PM_ep} is a Lipschitz distributional solution
of~\eqref{eq:pm_div} on $(0,T)\times\T$, then $u_x$ exists
everywhere and is jointly continuous on $[0,T]\times\T$.

Although every limit of the regularized solutions is part of a weak
$uv$-evolution in the sense of Definition~\ref{defn_uv-evol}, it remains
open whether these limits are necessarily distributional solutions
of~\eqref{eq:pm_div} or whether they can be characterized by a
suitable notion of generalized solution formulated independently of
the regularization.

The proof of Proposition~\ref{prop:key-4-3} is based on two preliminary lemmas in the static setting,
which establish~$C^1$ regularity on $\{v\neq0\}$.
Given $\ep>0$ and $u\in H^4(\T)$, recall from~\eqref{defn:v_n} that
$v=-\ep u'''+\phi'(u')$, and set
\begin{equation*}
H:=\frac{\ep}{2}(u'')^2+vu'-\phi(u').
\end{equation*}
This quantity is a first integral of the Euler--Lagrange equation
for the energy $E_\ep$ defined in~\eqref{defn:E_ep}.
Indeed, if $u$ is a critical point of $E_\ep$, then $v'=0$,
and multiplying the equation defining $v$ by $u''$ gives
\[
0=\ep u'''u''+vu''-\phi'(u')u''=H'.
\]

For a general $u$, the same quantity arises from inner variations
of the energy. More precisely, given $\xi\in C^\infty$, define
$u_s(x):=u(x+s\xi(x))$. A direct computation gives
\[
\frac{d}{ds}E_\ep(u_s)|_{s=0}
=\int_\T H\xi'\,dx.
\]
Since $\partial_su_s|_{s=0}=u'\xi$ and $-v'$
represents the first variation of $E_\ep$, we obtain
\begin{equation}
    \label{eq:key-identity-H}
    \int_\T H\xi'\,dx
=-\int_\T v'u'\xi\,dx, \quad \text{and hence} \quad H'=v'u'.
\end{equation}
This identity will be very useful in the next lemma, as it allows
to control the derivative of $H$ using only the first derivatives of $u$ and $v$.

\begin{lemma}\label{lemma:conv_nonzero-bis}
Let $\{\ep_n\}\subset(0,+\infty)$ satisfy $\ep_n\to0$, and let
$\{u_n\}\subset H^4(\T)$.
Let $v_n$ be defined as in~\eqref{defn:v_n}, and assume that
$u_n\weakto u$ in $L^2(\T)$ and
$v_n\weakto v$ in $H^1(\T)$, for some
$u\in L^2(\T)$ and $v\in H^1(\T)$.
Set
\[
H_n:=\frac{\ep_n}{2}(u_n'')^2+v_nu_n'-\phi(u_n').
\]
Then $u_n \stackrel{*}{\weakto} u$ in
$W^{1,\infty}_{\mathrm{loc}}(\{v\neq0\})$ and, after passing
to a subsequence, $H_n\to H$ in
$C^0_{\mathrm{loc}}(\{v\neq0\})$
for some $H\in C^0(\{v\neq0\})$.
\end{lemma}

\begin{proof}
Let $I\Subset\{v\neq0\}$ be an open interval.
Since $v$ is continuous, it has constant sign on $\overline I$.
We first consider the case $I\Subset\{v<0\}$.
The weak convergence of $v_n$ in $H^1(\T)$ implies uniform
convergence to $v$, so there exists $c>0$ such that
$v_n\le-c$ on $\overline I$ for all sufficiently large $n$.

From the proof of Lemma~\ref{lemma:conv_nonzero}, and more precisely from~\eqref{eq:above-u-prime} and the uniform $L^2$-bound on $u_n$, we deduce that there
exists $C_1=C_1(I)>0$ such that
\begin{equation}\label{eq:est-1}
u_n'\le C_1 \quad \text{on $I$},
\qquad
\int_I|u_n'|\,dx\le C_1, \qquad \forall n \in \mathbb{N}.
\end{equation}
We set $A_n:=\max_{\overline I}(u_n')_-$.
The previous estimates give
\[
\int_I(u_n')^2\,dx
\le
C_1\int_I(u_n')_+\,dx
+
A_n\int_I(u_n')_-\,dx
\le C_1^2+C_1A_n.
\]

Moreover, the second estimate in~\eqref{eq:est-1},
together with~\eqref{est:mu_n}, yields
\[
\sup_{n \in \mathbb{N}}\int_I
\bigl(|u_n'|+\ep_n(u_n'')^2\bigr)\,dx<+\infty.
\]
Hence there exists $x_n\in I$ such that
$|u_n'(x_n)|+\ep_n(u_n''(x_n))^2$ is uniformly bounded.
By the definition of $H_n$ and the uniform bound on $v_n$,
it follows that
\[
|H_n(x_n)|\le C_2
\]
for some constant $C_2>0$ independent of $n$.

From~\eqref{eq:key-identity-H}, it follows that $H_n'=u_n'v_n'$. Consequently,
\[
    \|H_n\|_{L^\infty(I)}
    \le C_2+\|u_n'\|_{L^2(I)}\|v_n'\|_{L^2(I)}
\   \le C_3\bigl(1+\sqrt{A_n}\bigr),
\]
where $C_3 > 0$ is independent of $n$.

If $A_n>0$, we choose $y_n\in\overline I$ such that
$u_n'(y_n)=-A_n$.
Since $v_n\le-c$ on $\overline I$, the definition of $H_n$
gives
\[
cA_n-\phi(-A_n)
\le H_n(y_n)
\le C_3\bigl(1+\sqrt{A_n}\bigr).
\]
As $\phi(-A)=o(A)$ when $A\to+\infty$, this inequality
implies that $\{A_n\}$ is bounded.
Together with~\eqref{eq:est-1}, this yields a uniform
$L^\infty(I)$-bound on $u_n'$.
The uniform $L^2$-bound on $u_n$ then gives a uniform $W^{1,\infty}$-bound
on $I$.
Furthermore, the identity~\eqref{eq:key-identity-H} implies
\[
\|H_n'\|_{L^2(I)}
\le
\|u_n'\|_{L^\infty(I)}\|v_n'\|_{L^2(I)}
\le C_4.
\]
Thus $\{H_n\}$ is bounded in $H^1(I)$.
Consequently, $u_n\stackrel{*}{\weakto} u$ in $W^{1,\infty}(I)$
and, up to a subsequence, $H_n\weakto H$ in $H^1(I)$,
which in particular implies that $H_n\to H$ uniformly
on $\overline I$.

The case $I\Subset\{v>0\}$ is similar. Finally, $u_n\stackrel{*}{\weakto} u$ in $W^{1,\infty}(I)$
for every interval $I$ whose closure is contained in $\{v\neq0\}$,
and passing to a subsequence we have
$H_n\to H$ uniformly on every such interval,
for some $H\in C^0(\{v\neq0\})$.
This completes the proof.
\end{proof}

We now prove that $u\in C^1(\{v\neq0\})$. We use the following elementary criterion for differentiability. Let $I$ be an open interval, let $x_0 \in I$, and identify
$u\in W^{1,1}(I)$ with its absolutely continuous representative.
For every sequence $t_k\to0$ with $t_k\ne0$, we define
\[
w_{u, x_0, k}(s):=
\frac{u(x_0+t_ks)-u(x_0)}{t_k},
\quad \text{and} \quad
\nu_{u, x_0,k}:=(w_{u, x_0,k}')_\#
\bigl(\mathcal L^1\mres[0,1]\bigr).
\]
The barycenter of $\nu_{u, x_0,k}$ is the difference quotient
\[
\int_{\R}p\,d\nu_{u, x_0,k}(p)
=
\frac{u(x_0+t_k)-u(x_0)}{t_k}.
\]
Thus $u$ is differentiable at $x_0$ with derivative $\ell$ if and
only if these barycenters converge to the same $\ell$ for every sequence $t_k \to 0$.

On each interval $I\Subset\{v\neq0\}$,
Lemma~\ref{lemma:conv_nonzero-bis} gives uniform convergence
$u_n\to u$ and a uniform $L^\infty(I)$-bound on $u_n'$.
We can therefore formulate a version of the criterion that uses
this information.
Let $\{u_{n_k}\}$ be a subsequence and define
\begin{equation}
    \label{eq:def-w-nu}
w_{x_0,k}(s):=
\frac{u_{n_k}(x_0+t_ks)-u_{n_k}(x_0)}{t_k},
\quad \text{and} \quad
\nu_{x_0,k}:=(w_{x_0,k}')_\#
\bigl(\mathcal L^1\mres[0,1]\bigr),
\end{equation}
where, for simplicity, we omit $u_{n_k}$ from the subscripts. Since
\[
\left|
\int_{\R}p\,d\nu_{x_0,k}(p)
-\frac{u(x_0+t_k)-u(x_0)}{t_k}
\right|
\le
\frac{2\|u_{n_k}-u\|_{L^\infty(I)}}{|t_k|},
\]
it follows that $u$ is differentiable at $x_0$, with derivative $\ell$,
if and only if, for every sequence $t_k\to0$ with $t_k\neq0$,
there exists a subsequence $n_k\to\infty$ such that
$\|u_{n_k}-u\|_{L^\infty(I)}=o(|t_k|)$ and
\begin{equation*}
\int_{\R}p\,d\nu_{x_0,k}(p)\to\ell.
\end{equation*}
The uniform bound on $u_n'$ gives a common compact support
for the measures $\nu_{x_0,k}$.
They therefore admit weakly convergent subsequences, along which
their barycenters converge to that of the limiting measure.
It is therefore sufficient to show that all their weak limits
coincide with a measure independent of $t_k$.
In the following lemma we show this by identifying a support
constraint and a differential identity satisfied by every such
limit, and then proving uniqueness under these constraints.

\begin{lemma}\label{lemma:c1_nonzero}
Under the assumptions of Lemma~\ref{lemma:conv_nonzero-bis},
it holds $u \in C^1(\{v\neq0\})$.
\end{lemma}

\begin{proof}
We work along the subsequence provided by the preceding lemma,
so that $H_n\to H$ locally uniformly on $\{v\neq0\}$.
Fix $x_0\in I\Subset\{v\neq0\}$ and an arbitrary sequence
$t_k\to0$, $t_k\neq0$.
We choose $n_k\to\infty$ so that
\begin{equation}\label{eq:speed-ep}
\delta_k:=\frac{\sqrt{\ep_{n_k}}}{|t_k|}\to0,
\qquad
\frac{\|u_{n_k}-u\|_{L^\infty(I)}}{|t_k|}
\to0.
\end{equation}
Let $w_k$ and $\nu_k$ be defined as in~\eqref{eq:def-w-nu},
where we omit the dependence on $x_0$ for simplicity.

We first observe that $w_k'$ satisfies the equation
\begin{equation*}
\delta_k^2w_k'''(s)
=
\phi'(w_k'(s))-v_{n_k}(x_0+t_ks),
\qquad s\in[0,1].
\end{equation*}
Since we want to study the distribution of the values of $w_k'$,
we test the previous equation with $f(w_k')$, for $f\in C^1(\R)$.
Integration by parts gives
\begin{equation}\label{eq:c1-rescaled-balance}
\int_0^1
\bigl(\phi'(w_k')-v_{n_k}(x_0+t_ks)\bigr)
f(w_k')\,ds =
\delta_k^2[w_k''f(w_k')]_0^1
-\delta_k^2\int_0^1(w_k'')^2f'(w_k')\,ds.
\end{equation}
This suggests introducing the nonnegative measures
\[
\mu_k:=(w_k')_\#
\bigl(\delta_k^2(w_k'')^2\,
\mathcal L^1\mres[0,1]\bigr).
\]
The local bounds on $u_n'$, $H_n$, and $v_n$, together with
the definition of $H_n$, also bound $\sqrt{\ep_n}u_n''$.
Thus $w_k'$ and $\delta_kw_k''$ are uniformly bounded.
In particular, $\nu_k,\mu_k$ have supports in a common compact
interval, and $\mu_k$ has uniformly bounded mass, while $\nu_k$
is a probability measure.
After passing to a subsequence, we may therefore assume that
\[
\nu_k\rightharpoonup\nu,
\qquad
\mu_k\rightharpoonup\mu.
\]

The boundary term in~\eqref{eq:c1-rescaled-balance} tends to zero,
since $\delta_k\to0$ and $\delta_kw_k''$ is uniformly bounded.
By assumption, $v_{n_k}(x_0+t_k\cdot)\to v(x_0)$ uniformly on $[0,1]$.
Passing to the limit in~\eqref{eq:c1-rescaled-balance}, we obtain
\begin{equation}\label{eq:c1-limit-balance}
\int_{\R}f'(p)\,d\mu(p)
+
\int_{\R}(\phi'(p)-v(x_0))f(p)\,d\nu(p)=0,
\qquad
\forall f\in C^1(\R),
\end{equation}
or, equivalently, $\mu'=(\phi'-v(x_0))\nu$
in $\mathcal D'(\R)$.

On the other hand, the definition of $H_n$ gives
\begin{equation*}
\frac{\delta_k^2}{2}(w_k'')^2
=
H_{n_k}(x_0+t_ks)
-v_{n_k}(x_0+t_ks)w_k'
+\phi(w_k').
\end{equation*}
Multiplying by $f(w_k')$, integrating over $[0,1]$, and using
the local uniform convergence of $H_n,v_n$, we obtain
\[
\frac12\int_{\R}f(p)\,d\mu(p)
=
\int_{\R}
f(p)\bigl(H(x_0)-v(x_0)p+\phi(p)\bigr)\,d\nu(p).
\]
Hence
\begin{equation}\label{eq:c1-energy-measures}
\mu=2\bigl(H(x_0)-v(x_0)p+\phi(p)\bigr)\nu.
\end{equation}
Finally, we set
\begin{equation*}
\varrho(p):=H(x_0)-v(x_0)p+\phi(p),
\qquad \forall p\in\R.
\end{equation*}
Since $\nu$ and $\mu$ are nonnegative, \eqref{eq:c1-energy-measures}
implies that $\operatorname{supp}\nu\subset\{\varrho\ge0\}$, while
\eqref{eq:c1-limit-balance} and \eqref{eq:c1-energy-measures}
give the integral identity:
\begin{equation}\label{eq:c1-measure-conditions}
\int_{\R}(2\varrho f'+\varrho'f)\,d\nu=0,
\qquad
\forall f\in C^1(\R).
\end{equation}

We claim that $\nu$ is the unique probability measure with compact
support in $\{\varrho\ge0\}$ satisfying~\eqref{eq:c1-measure-conditions}.
On each component $J$ of $\{\varrho>0\}$, we test~\eqref{eq:c1-measure-conditions} with
$f=g/\sqrt \varrho$, where $g\in C_c^1(J)$, and obtain
\[
\int_Jg'\sqrt \varrho\,d\nu=0.
\]
Therefore
\begin{equation}\label{eq:c1-measure-density}
\nu=\frac{C_J}{\sqrt \varrho} \, \mathcal L^1
\quad\text{on $J$ for some $C_J \ge 0$}.
\end{equation}
The constant $C_J$ vanishes on an unbounded component $J$ because $\nu$
has compact support.
For a bounded component $J$, a positive coefficient $C_J$
requires $\varrho'$ to be nonzero at both endpoints.
Indeed, if $\varrho(p_0)=\varrho'(p_0)=0$, Taylor's formula gives
\[
0<\varrho(p)\le C|p-p_0|^2
\qquad\text{for $p \in J$ near $p_0$}.
\]
Thus $\varrho(p)^{-1/2}\ge c/|p-p_0|$, which is not integrable.

Since $\nu$ vanishes on $\{\varrho<0\}$ and
\eqref{eq:c1-measure-density} describes its restriction
to $\{\varrho>0\}$, the remaining measure is supported on $\{\varrho=0\}$.
This set is finite, because
\[
\varrho'(p)=\frac{p}{1+p^2}-v(x_0)
\]
has at most two zeros.
Let $p_0\in\{\varrho=0\}$ and choose $f\in C^1(\R)$ such that $f(p_0)=1$
and $f$ vanishes at every other zero of $\varrho$. From~\eqref{eq:c1-measure-conditions} and~\eqref{eq:c1-measure-density}, we get
\begin{align*}
    0 = \int_{\R}(2\varrho f'+\varrho'f)\,d\nu & =
    \int_{\{ \varrho > 0 \}} (2\varrho f'+\varrho'f)\,d\nu
    +
    \int_{\{ \varrho = 0 \}} (2\varrho f'+\varrho'f)\,d\nu \\[1ex]
    & =
    \sum_{J} 2C_J \int_J ( f \sqrt{\varrho})' \, dp +  
    \int_{\{ \varrho = 0 \}} \varrho'f \,d\nu \\[1ex]
    & = \varrho'(p_0)\nu(\{p_0\}).
\end{align*}
As observed above, nonzero densities can occur only on bounded
components of $\{\varrho>0\}$ with noncritical endpoints, whereas
atoms can occur only at critical zeros of $\varrho$.
Any two such components or critical zeros would give at least three distinct zeros of $\varrho'$, which has at most two.
Thus $\nu$ consists of a single density of the
form~\eqref{eq:c1-measure-density} on one bounded component
or of a single atom, and normalization determines it uniquely.
This proves the claim.

Consequently, the whole sequence $\nu_k$ converges to the same
probability measure $\nu$, determined only by $H(x_0)$ and $v(x_0)$.
By the second condition in~\eqref{eq:speed-ep},
\[
\frac{u(x_0+t_k)-u(x_0)}{t_k}
=
\int_{\R}p\,d\nu_k(p)+o(1)
\to
\int_{\R}p\,d\nu(p).
\]
Since $t_k$ is arbitrary and may have either sign,
$u$ is differentiable at $x_0$.

Moreover, if $x_j\to x_0$, let $\nu_j$ be the corresponding
probability measures.
The local uniform bound on $u_n'$ gives a common compact support.
By continuity of $H,v$, every weak limit of $\nu_j$ satisfies
\eqref{eq:c1-measure-conditions}, hence coincides with $\nu$.
Passing to the barycenters gives $u'(x_j)\to u'(x_0)$.
Therefore $u\in C^1(\{v\neq0\})$.
\end{proof}

To prove the main result of this section, we use the following stronger version of Proposition~\ref{prop:uv-existence}. This refinement relies on the inequality $p\phi'(p)\ge|\phi'(p)|^2$ and on Lemma~\ref{lemma:c1_nonzero}.

\begin{prop}\label{prop:uniqueness-vv}
Let $f$ and $\{f_\ep\}$
be as in Theorem~\ref{thm:main} and let $u\in C^0([0,+\infty);L^2(\T))$
be any limit of the regularized solutions as in~\eqref{strong_conv_un}. Then, for every $T>0$, there exists a unique
$v\in L^2(0,T;H^1(\T))$ such that $(u,v)$ is a weak $uv$-evolution
on $(0,T)$ in the sense of Definition~\ref{defn_uv-evol} and, for almost every $t\in(0,T)$,
\begin{equation}\label{eq:strong-sign-uv}
    v(t,\cdot)\,u_x(t,\cdot)\ge |v(t,\cdot)|^2
    \qquad\text{in $\D'(\T)$}.
\end{equation}
Moreover, for almost every $t \in (0,T)$, it holds $u(t,\cdot) \in C^1(\{ v(t,\cdot) \neq 0 \})$.
\end{prop}

\begin{proof}
Let $u^n$ and $v^n$ be as in the proof of Proposition~\ref{prop:uv-existence}. We show that $v^n$ converges weakly in $L^2(0,T;H^1(\T))$
to a unique function $v$ for which $(u,v)$ is a weak $uv$-evolution
satisfying~\eqref{eq:strong-sign-uv}.

Since $v^n$ is bounded in $L^2(0,T;H^1(\T))$, it admits a weakly
convergent subsequence. Let~$v$ be any such weak limit. By the proof
of Proposition~\ref{prop:uv-existence}, $(u,v)$ is a weak $uv$-evolution. Moreover,~\eqref{eq: energy diss} implies that $\ep_n u_{xx}^n \to 0$ in
$L^2((0,T)\times\T)$, so
$\phi'(u_x^n)-v^n=\partial_x(\ep_n u_{xx}^n)\to0$ in the sense of distributions. Since $\phi'$ is bounded, it follows that
$\phi'(u_x^n)\weakto v$ in $L^2((0,T)\times\T)$ along the same
subsequence. Using $p\phi'(p)\ge|\phi'(p)|^2$ in the derivation of~\eqref{sign_condition_n}, we obtain~\eqref{eq:strong-sign-uv}
by weak lower semicontinuity.

For uniqueness, suppose that $v$ and $\widetilde v$ both satisfy the
conclusion of the proposition. For almost every $t$, both functions admit
continuous representatives in space and, by~\eqref{hp:eqn-uv}, their
difference is constant. Fix a time for which~\eqref{eq:strong-sign-uv}
holds for both functions, and write $\widetilde v=v+c$. The constant $c$ may depend on $t$, but we omit this dependence
from the notation. Dividing
\eqref{eq:strong-sign-uv} by $v$ on intervals where $v\ne0$, we obtain
$u_x\ge v$ where $v>0$ and $u_x\le v$ where $v<0$, in the sense of
distributions. The same holds for $\widetilde v$.

Suppose that $c>0$. On any interval where $-c<v<0$, we have
$\widetilde v=v+c>0$, so the previous inequalities would give
$v+c\le u_x\le v$, which is impossible. Since $v$ is continuous,
it follows that $v$ takes no value in $(-c,0)$. Therefore, one of the
inequalities $v(x)\le -c$ or $v(x)\ge0$ holds for every $x\in\T$.
In the first case $u_x\le -c$, while in the second
$u_x\ge\widetilde v\ge c$. Both cases contradict the fact that $u_x$
has zero mean on $\T$. The case $c<0$ follows by interchanging $v$
and $\widetilde v$. Hence $v=\widetilde v$, and the whole sequence
$v^n$ converges weakly to $v$.

We claim that $u(t,\cdot)\in C^1(\{v(t,\cdot)\ne0\})$ for almost every
$t\in(0,T)$. For every $M>0$, let $\mathcal{T}_M^n$ be as
in~\eqref{eq:TM} in the proof of Theorem~\ref{thm:main}, and set
$v_M^n(t,x):=\mathbbm{1}_{\mathcal{T}_M^n}(t)v^n(t,x)$. Passing to a subsequence,
we have $v_M^n\weakto v_M$ in $L^2(0,T;H^1(\T))$ for every $M\in\N$.
By lower semicontinuity and an argument similar to the one used
in~\eqref{est:I_out_T}, we obtain
\[
    \|v-v_M\|_{L^1(0,T;H^1(\T))}
    \le \liminf_{n\to+\infty}
    \|v^n-v_M^n\|_{L^1(0,T;H^1(\T))}
    \le \frac{C}{\sqrt{M}},
\]
where $C$ depends only on $T$ and on a uniform upper bound for the energies $E_\ep(f_\ep)$. Therefore, up to a subsequence, $v_M(t)\to v(t)$ in $H^1(\T)$ for almost every $t\in(0,T)$ as $M\to+\infty$.

Fix such a time $t$ that is also a Lebesgue point of every $v_M$ with values in $H^1(\T)$, $M \in \mathbb{N}$, and let $x_0 \in\{v(t,\cdot)\ne0\}$.
We want to prove that $u(t,\cdot)$ is $C^1$ in a neighborhood of~$x_0$.
Since convergence in $H^1(\T)$ implies uniform convergence, there exists
$M \in \mathbb{N}$ such that $v_M(t,x_0) \ne 0$. Since $t$ is a Lebesgue point of $v_M$ and $v_M^n \weakto v_M$
in $L^2(0,T;H^1(\T))$, we obtain
\[
    \bigg|\frac{1}{2\delta}\int_{t-\delta}^{t+\delta}
    v_M^n(s,x_0) \, ds\bigg|
    > \frac12\,|v_M(t,x_0)|
\]
for every sufficiently small $\delta>0$ and all sufficiently large $n$
depending on $\delta$. Since $v_M^n$ vanishes outside
$\mathcal{T}_M^n$, letting $\delta\to0$ and passing to a
subsequence, we find $t_n\in\mathcal{T}_M^n$ such that
$t_n\to t$ and $|v^n(t_n,x_0)|>|v_M(t,x_0)|/2$.

To conclude, we adapt the argument used to prove~\eqref{est:I_in_T}. By the definition of $\mathcal{T}_M^n$ and the estimate~\eqref{est:v_n-mean},
Poincaré inequality gives a uniform $H^1(\T)$ bound on $v^n(t_n)$. Therefore, a subsequence
converges weakly in $H^1(\T)$ and uniformly to a function $\tilde{v}$ with
$\tilde{v}(x_0) \neq 0$. Since $u^n(t_n)\to u(t)$ in $L^2(\T)$
by~\eqref{strong_conv_un}, Lemma~\ref{lemma:c1_nonzero} gives
$C^1$ regularity of $u(t,\cdot)$ in a neighborhood of $x_0$, proving
the claim.
\end{proof}

We now combine Lemma~\ref{lemma:c1_nonzero} with
Proposition~\ref{prop:uniqueness-vv} to prove the key result of this section.

\begin{prop} \label{prop:key-4-3}
Let $f$ and $\{f_\ep\}$
be as in Theorem~\ref{thm:main} and let $u\in C^0([0,+\infty);L^2(\T))$
be any limit of the regularized solutions as in~\eqref{strong_conv_un}. If, for some $T>0$,
$u\in W^{1,\infty}((0,T)\times\T)$ and $u$ is a distributional solution
of~\eqref{eq:pm_div} with initial datum
$f$, then $u \in C^0([0,T];C^1(\T))$.
\end{prop}

\begin{proof}
Since $u$ is a Lipschitz distributional solution of the Perona-Malik
equation, the pair $(u,\phi'(u_x))$ is a weak $uv$-evolution in the
sense of Definition~\ref{defn_uv-evol} and satisfies~\eqref{eq:strong-sign-uv}. It follows that $v=\phi'(u_x)$ almost everywhere in $(0,T)\times\T$,
where $v$ is the unique function given by Proposition~\ref{prop:uniqueness-vv}. Moreover, it holds $u(t,\cdot)\in C^1(\{v(t,\cdot)\ne0\})$ for almost every $t\in(0,T)$.

Fix such a time $t$ at which $v(t,\cdot)$ is continuous and
$v(t,\cdot)=\phi'(u_x(t,\cdot))$ almost everywhere. Since
$\phi'(p)=p/(1+p^2)$, setting $M=\|u_x\|_{L^\infty((0,T)\times\T)}$
gives
\[
    |u_x(t,\cdot)|\le (1+M^2)|v(t,\cdot)|
    \qquad\text{a.e. on $\T$}.
\]
By continuity, this bound holds pointwise on $\{v(t,\cdot)\ne0\}$.
Extending $u_x(t,\cdot)$ by zero on $\{v(t,\cdot)=0\}$
therefore gives a continuous function on $\T$. Hence $u(t,\cdot)\in C^1(\T)$.

Let $\mathcal{T} \subset [0,T]$ be a set of full measure such that
$u(t,\cdot)\in C^1(\T)$ for every $t\in\mathcal{T}$.
Since $(\phi'(u_x))_x=u_t\in L^\infty((0,T)\times\T)$, we may
choose $\mathcal{T}$ so that the functions $\phi'(u_x(t,\cdot))$,
$t\in\mathcal{T}$, are equi-Lipschitz. In particular, the functions $u_x(t,\cdot)$,
$t\in\mathcal{T}$, are equicontinuous. Otherwise, by
continuity and the uniform $L^\infty$-bound, we could find times
$t_n\in\mathcal{T}$ and intervals $J_n$ with $|J_n|\to0$ such that
each $u_x(t_n,J_n)$ contains a fixed interval $(p_1,p_2)$ with
$p_1<p_2$. Since $\phi'$ is nonconstant on every open interval,
this contradicts the equicontinuity of the functions
$\phi'(u_x(t,\cdot))$. By Ascoli-Arzelà,
the time slices $u(t,\cdot)$, $t\in\mathcal{T}$, are relatively
compact in $C^1(\T)$. Since $\mathcal{T}$ is dense in $[0,T]$
and $u\in C^0([0,T];L^2(\T))$, we conclude that
$u\in C^0([0,T];C^1(\T))$.
\end{proof}

We would now like to apply Gobbino's result, recalled at the beginning
of this section, to deduce Theorem~\ref{thm:key-1-4} directly from the
previous proposition. However, we work in the periodic setting, and
Proposition~\ref{prop:key-4-3} gives continuity of $u_x$ in space and
time for $t>0$, whereas Gobbino also assumes continuity of $u_t$.
His argument carries over to our setting with only minor changes.

\begin{proof}[Proof of Theorem~\ref{thm:key-1-4}]
Suppose that $u$ is a locally Lipschitz global distributional solution
of the equation $u_t=(\phi'(u_x))_x$ with initial datum $f$, and that
$u$ is also a limit of the fourth order regularization in the sense
of~\eqref{strong_conv_un}. By~\eqref{hp:energy_bound},~\eqref{eq: energy diss},~\eqref{weak_conv_un}, and lower semicontinuity,
\[
    \int_0^{+\infty}
    \big\|(\phi'(u_x))_x\big\|_{L^2(\T)}^2\,dt
    =
    \int_0^{+\infty}\|u_t\|_{L^2(\T)}^2\,dt
    <+\infty.
\]
Therefore, there exists $t_0>0$ such that
\begin{equation}\label{eq:small-flux-derivative}   
\|(\phi'(u_x(t_0,\cdot)))_x\|_{L^2(\T)}
    <\frac{1}{2}.
\end{equation}
By Proposition~\ref{prop:key-4-3}, $u_x$ is continuous on
$(0,+\infty)\times\T$. Since $u_x(t_0,\cdot)$ has zero mean, it
vanishes at some $x_0\in\T$, and hence $\phi'(u_x(t_0,x_0))=0$.
In particular, from~\eqref{eq:small-flux-derivative}, it follows that
$\|\phi'(u_x(t_0,\cdot))\|_{L^\infty(\T)}<1/2$.
Since $\phi'(\pm1)=\pm1/2$, the continuity of $u_x(t_0,\cdot)$
gives $\|u_x(t_0,\cdot)\|_{L^\infty(\T)}<1$.

Fix $1<L<\|f'\|_{L^\infty(\T)}$ and set
$\Psi(p)=(|p|-L)_+^3$. A computation similar to the one in
Section~\ref{sez:max-BV}, applied to $u_x$ in place of $u$ (see also
\cite[equation~(5.5)]{2007-CPDE-Gobbino}), gives
\[
    \frac{d}{dt}\int_{\T}\Psi(u_x)\,dx
    =
    -\int_{\{|u_x|>L\}}
    \Psi''(u_x)\,\phi''(u_x)\,|u_{xx}|^2\,dx
    \ge 0.
\]
The calculation is justified because $\Psi$ vanishes in a neighborhood
of $[-1,1]$ and $u_x$ is smooth on $\{|u_x|>1\}$ by interior regularity
for backward parabolic equations. The integral is nondecreasing
and vanishes at $t_0$, so it vanishes for every $0<t<t_0$.
Hence $u(t,\cdot)$ is $L$-Lipschitz for every such $t$. Passing to
the limit as $t \to 0$ in $L^2(\T)$, we conclude that $f$ is
$L$-Lipschitz, which is impossible by the choice of $L$.
\end{proof}

\section{Discontinuous dependence on initial data: Theorem \ref{thm:counterex}}

In this section we prove Theorem \ref{thm:counterex}. We start with the proof of $(i)$; the proof of $(ii)$, which is done in Section \ref{sbs: counterex fixed data}, will be a modification of the argument for $(i)$.

\subsection{Proof strategy of $(i)$: reduction to anomalous dissipation}

We construct two sequences separately that converge to the same nearly critical datum $f$. The subcritical sequence yields solutions whose $L^2$ norm dissipates substantially at time $1$. For the supercritical sequence, a rapid energy drop keeps the solutions close to their initial data up to time $1$. Throughout this section $S^\ep(t)g$ denotes the solution of the regularized problem \eqref{eq:PM_ep} with initial datum $g$. All norms below are taken on $\T=\R/\Z$.

\medskip
\noindent\textbf{The common initial datum.}
The initial datum $f$ of $(i)$ in Theorem \ref{thm:counterex} is just a fine smoothing of a periodic triangle wave. Let $T(x)=\frac14-|x-\frac12|$ on $[0,1]$, extended periodically, and set 
\begin{equation}\label{eq: f definition}
    f=T*\rho_\kappa , 
\end{equation}
where $\rho_\kappa(x)=\kappa^{-1}\rho(x/\kappa)$ is a standard mollifier supported in $(-\kappa,\kappa)$. Then $f$ is smooth, has zero mean, and satisfies $\|f_x \|_{L^\infty} \leq 1$, with
\[
 f_x =1\quad\text{on }I_+=(\kappa,\tfrac12-\kappa),\qquad
 f_x=-1\quad\text{on }I_-=(\tfrac12+\kappa,1-\kappa).
\]
Thus $I_+\cup I_-$ covers all but a set of measure $4\kappa$. The constant $\kappa$ is fixed so that \eqref{eq: choice of kappa} below holds, and the choice $\kappa= 10^{-1000}$ works. 

\medskip
\noindent\textbf{The subcritical sequence.}
For $n\geq2$, set $f_n^-:=(1-1/n)f$ so that $\|\partial_x f_n^-\|_{L^\infty} <1$. We use the following stability fact for strictly subcritical data: for a subcritical initial datum, the regularized solution converges as $\ep \downarrow 0 $ to the global solution of the unperturbed problem.

\begin{prop}\label{prop: subcritical stability}
Let $g\in C^\infty(\T)$ satisfy $\|g'\|_{L^\infty}<1$. Then the
Perona-Malik equation
 \begin{equation*}
		\begin{cases}
			v_t =  (\phi'(v_x))_x, & \text{in } (0,+\infty) \times \T, \\[1ex]
			v(0)= g . 
		\end{cases}
	\end{equation*}
    has a unique smooth global solution with $\|v_x(t)\|_{L^\infty} \le\|g'\|_{L^\infty} $. Moreover, for every $T<\infty$,
\begin{equation*}
  \sup_{0\le t\le T}\|S^\varepsilon(t)g-v(t)\|_{H^2} \to 0 , \quad\text{as }\ep\downarrow0.
\end{equation*}
\end{prop}

\begin{proof}
    Existence for the unperturbed problem with subcritical data is classical and follows from the maximum principle, see \cite{1998-MathAnn-KK}. We prove the stability for the regularized evolution. 
    
Fix $T>0$, and set $u(t):=S^\varepsilon(t)g$ and $w:=u-v$. We denote by $C>0$ a
constant depending only on $g$ and $T$, which may change from line to line.
Since both equations preserve the spatial mean and $u(0)=v(0)=g$,
Poincar\'e's inequality gives $ \|w\|_{H^2}\le C_P \|w_{xx}\|_{L^2}$. By the fundamental theorem of calculus,
\[
A:=\phi'(u_x)-\phi'(v_x)=a w_x,
\qquad
a:=\int_0^1\phi''(v_x+\theta w_x)\,d\theta.
\]
We claim that there exists $\delta>0$ such that, for $s \in (0,T]$, 
\begin{equation}\label{eq: qual to quant w}
    \sup_{0\le t\le s}\|w(t)\|_{H^2}\le\delta \quad \implies \quad  \sup_{0\le t\le s}\|w(t)\|_{H^2}\le C_0 \ep , 
\end{equation}
for some $C_0$ independent of $\ep$, $s$, and $\delta$.

First, since $\|v_x(t)\|_{L^\infty}\le\|g'\|_{L^\infty}<1$, by the Sobolev
embedding there exist
$\delta_0\in(0,1]$ and a constant $c_0>0$, independent of $\varepsilon$, such that
\[
\|w(t)\|_{H^2}\le\delta_0
\quad \implies \quad
a(t,x)\ge c_0 , 
\qquad \forall x\in\mathbb T.
\]
For $\delta \le \delta_0\le 1$, differentiation under the integral gives
\[
|a_x|\le C(1+|w_{xx}|),
\qquad
|a_{xx}|\le C(1+|w_{xx}|^2+|w_{xxx}|).
\]
Using the interpolation inequality
\[
\|w_{xx}\|_{L^4}^2
\le 3\|w_x\|_{L^\infty}\|w_{xxx}\|_{L^2},
\]
the fact that 
\begin{equation*}
    A_{xx} = a_{xx} w_x + 2 a_x w_{xx} + a w_{xxx} , 
\end{equation*}
and that $\delta \le 1$, we obtain
\[
\begin{aligned}
\|A_{xx}-a w_{xxx}\|_{L^2}
 =\|2a_xw_{xx}+a_{xx}w_x\|_{L^2} \le C \|w\|_{H^2} + C\delta \|w_{xxx}\|_{L^2}.
\end{aligned}
\]
Testing $w_t=-\varepsilon w_{xxxx}+A_x-\varepsilon v_{xxxx}$
with $w_{xxxx}$ and integrating by parts, we obtain on $[0,s]$
\begin{align*}
    \frac12\frac{d}{dt}\|w_{xx}\|_{L^2}^{2}
    &\le - \varepsilon\|w_{xxxx}\|_{L^2}^{2} - c_0 \|w_{xxx}\|_{L^2}^{2} + 
    \bigl(\|A_{xx}-a w_{xxx}\|_{L^2}
      +\varepsilon\|v_{xxxxx}\|_{L^2}\bigr)\|w_{xxx}\|_{L^2}\\
    &\le - c_0 \|w_{xxx}\|_{L^2}^{2}  + C \delta\|w_{xxx}\|_{L^2}^{2}
      +(C \|w\|_{H^2}+C\varepsilon)\|w_{xxx}\|_{L^2}\\
    &\le - c_0 \|w_{xxx}\|_{L^2}^{2} +  \frac{c_0}{4} \|w_{xxx}\|_{L^2}^{2} +  \frac{c_0}{4} \|w_{xxx}\|_{L^2}^{2}   + C\|w_{xx}\|_{L^2}^{2}+C\varepsilon^{2}  \\ & \le C\|w_{xx}\|_{L^2}^{2}+C\varepsilon^{2} , 
\end{align*}
where we have chosen $C \delta \le c_0/4$, and used Young's inequality and
Poincar\'e's inequality. Since $w(0)=0$, Gronwall's inequality gives
\begin{equation*}
    \sup_{0\le t\le s} \|w_{xx}  \|_{L^2}^2 \le  \varepsilon^2(e^{2CT}-1) ,
\end{equation*}
which implies \eqref{eq: qual to quant w} with $C_0=C_P\sqrt{e^{2CT}-1}$ as desired. 

Finally, choose $\varepsilon>0$ so small that
$C_0 \varepsilon<\delta/2$. If $\|w(t)\|_{H^2}$ reaches $\delta$
in $[0,T]$, let $\tau>0$ be the first such time. By continuity and
$w(0)=0$, the preceding estimate applies, giving
\begin{equation*}
    \delta=\|w(\tau)\|_{H^2}
    \le C_0 \varepsilon< \delta/2 , 
\end{equation*}
a contradiction. Hence $\|w(t)\|_{H^2}<\delta$ throughout $[0,T]$,
and applying the estimate with $s=T$ concludes the proof.
\end{proof}

In the following lemma, we show that the subcritical sequence dissipates a fixed ratio of $L^2$ energy rapidly.

\begin{lemma}\label{lem:normdrop}
Let $f$ be as in \eqref{eq: f definition} and $f_n^-=(1-1/n)f$. Then, for all
sufficiently small $\ep$, depending on $n$, we have
\begin{equation}\label{eq: subcritical dissipation}
 \|S^\ep(1)f_n^-\|_{L^2(\T)}<\frac{1}{10}\|f\|_{L^2(\T)}.
\end{equation}
\end{lemma}

\begin{proof}
    For each fixed $n$, let $v$ be the solution given by Proposition \ref{prop: subcritical stability} with subcritical initial data $g=f_n^-$. In particular, for every $t>0$, $\|v_x(t)\|_{L^\infty} \le \| \partial_x f_n^-\|_{L^\infty} <1$ and $v(t)$ has zero mean. Hence, by the Poincaré inequality
    \begin{equation*}
        \frac{d}{dt} \|v\|_{L^2}^2 = - 2 \int_\T \frac{v_x^2}{1+v_x^2} \, dx \le - \int_\T v_x^2 \, dx \le - 4\pi^2 \|v\|_{L^2}^2 , 
    \end{equation*}
    which gives 
    \begin{equation*}
        \|v(1)\|_{L^2(\T)} \le e^{-2\pi^2  } \|f_n^-\|_{L^2(\T)} \le \frac{1}{20} \|f\|_{L^2(\T)} . 
    \end{equation*}

Since $f$ is fixed, $v$ depends only on $n$. Hence the convergence
$S^\ep(1)f_n^- \to v(1)$ in $L^2(\T)$ as $\ep\downarrow0$, given by
Proposition~\ref{prop: subcritical stability}, yields the conclusion for $\ep$ sufficiently small depending on $n$.
     
\end{proof}

\medskip
\noindent\textbf{The supercritical sequence.}
The construction of the supercritical approximating sequence $f_n^+$ is more involved. The main input is the following \emph{anomalous dissipation} result, which we prove in the next subsections. It allows us to perturb a datum with critical affine pieces so that its energy becomes small at times tending to zero under the evolution.

\begin{prop}[Anomalous energy dissipation]\label{prop: anomalous dissipation}
Let $f$ and $\kappa>0$ be as in \eqref{eq: f definition}. There exist sequences $\ep_n \downarrow 0$, $ t_n \downarrow 0$, and $\{g_n\} \subset C^\infty(\T)$ such that
\[
 g_n \to f\quad\text{in }C^\infty(\T),
 \qquad
 \int_\T g_n \, dx=0,
\]
and, for every $n$, 
\begin{equation}\label{eq: energy diss equation in Prop 5.3}
 E_{\ep_n}\bigl(S^{\ep_n}(t_n)g_n\bigr)< 10 \kappa .
\end{equation}
\end{prop}

Let us see how to conclude the proof of $(i)$ in Theorem \ref{thm:counterex} with this result. Let $(\ep_n,t_n,g_n)$ be the sequences given by Proposition~\ref{prop: anomalous dissipation}. Passing to a subsequence and relabeling, we may assume that $t_n<1/n$ and \eqref{eq: subcritical dissipation} holds for $f_n^-=(1-1/n)f$ with $\ep=\ep_n$, for every $n\ge2$. Set
\[
 f_n^+:=g_n,\qquad
 u_n^\pm(t):=S^{\ep_n}(t)f_n^\pm.
\]
Then $f_n^\pm\to f$ in $C^\infty$, $t_n\to0$, and the initial energies $E_{\ep_n}(f_n^\pm)$ are uniformly bounded.

The energy identity~\eqref{eq: energy diss} and Cauchy-Schwarz give, for every regularized solution $u$, 
\begin{equation*}
 \|u(t)-u(s)\|_{L^2}
 \leq\sqrt{(t-s)E_\ep(u(s))}, \qquad 0\leq s<t . 
\end{equation*}
Applying this separately on $[0,t_n]$ and $[t_n,1]$, we obtain
\begin{align*}
 \|u_n^+(1)-f\|_{L^2}
 &\leq\|f_n^+-f\|_{L^2}
   +\sqrt{t_nE_{\ep_n}(f_n^+)}
   +\sqrt{(1-t_n)E_{\ep_n}(u_n^+(t_n))}\\
 &\leq\|f_n^+-f\|_{L^2}+C\sqrt{t_n}+  \sqrt{ 10 \kappa} , 
\end{align*}
where in the last line we have crucially used \eqref{eq: energy diss equation in Prop 5.3} from Proposition \ref{prop: anomalous dissipation}. 
Hence, choosing $\kappa=10^{-1000}$ we get
\begin{equation}\label{eq: choice of kappa}
     \limsup_{n\to\infty}\|u_n^+(1)-f\|_{L^2}
 \leq \sqrt{ 10 \kappa} <\frac{1}{100}\|f\|_{L^2}.
\end{equation}

Finally, Theorem~\ref{thm:main} yields a common subsequence, not relabeled, such that
\[
 u_n^\pm\to u^\pm\quad\text{in }C([0,T];L^2(\T))
 \quad\text{for every }T>0.
\]
Both limits start from $f$. Passing to the limit in the preceding bounds and using \eqref{eq: subcritical dissipation}, we find
\begin{align*}
 \|u^+(1)-u^-(1)\|_{L^2}
&  \geq\|f\|_{L^2}-\|u^+(1)-f\|_{L^2}-\|u^-(1)\|_{L^2}
 \\ & \geq \left(1-\tfrac{1}{100}- \tfrac{1}{10} \right)\|f\|_{L^2} \ge \tfrac{1}{100}  ,
\end{align*}
which proves $(i)$ in Theorem~\ref{thm:counterex}, once Proposition~\ref{prop: anomalous dissipation} is established.

\subsection{Anomalous energy dissipation}

To avoid carrying the dependence from the sequence indexing $n$ everywhere, we prove the following version of Proposition \ref{prop: anomalous dissipation}, which clearly implies the statement of the proposition by iteration.

\begin{prop}\label{prop: prop: anomalous dissipation tau ep}
    Fix $\tau,\ep_0>0$ and an integer $k\ge 2$, then there exist $g \in C^\infty(\T)$, $\ep \in (0, \ep_0)$, and $t \in (0, \tau)$ such that 
\[
 \|g-f\|_{C^k(\T)} < \tau ,
 \qquad
 \int_\T g \, dx =0, \qquad E_\ep(S^{\ep}(t) g) < 10 \kappa .
\]
\end{prop}

Applying this assertion with \(k=n\) and \(\tau=\varepsilon_0=1/n\) gives sequences \(\varepsilon_n,t_n\to0\) and
\[
\|g_n-f\|_{C^k}\le \|g_n-f\|_{C^n}<1/n , 
\]
for every fixed $k$ and $n\ge\max\{k,2\}$. Thus \(g_n\to f\) in \(C^\infty(\mathbb T)\). Passing to a subsequence would then prove Proposition \ref{prop: anomalous dissipation}.

\subsubsection{Perturbation of $f$ where $|f_x| = 1$ and the ansatz flow}

Take an open interval $J\Subset(1,2)$ sufficiently close to $1$ so that
\begin{equation}\label{eq: fixed J property}
    \|rf-f\|_{C^k}<\tau/2 , \qquad \mbox{for every }  r\in J . 
\end{equation}
Fix also cut-off functions $\chi_\pm\in C^\infty_c(I_\pm)$. We insert small periodic oscillations into the initial datum at scale $\delta \in (0,1)$, to be chosen sufficiently small later. Let $w\in C^\infty(\T)$ be a general smooth function to be chosen, such that
\begin{equation*}
 \| w\|_{C^k} \le \delta^k , \qquad \int_\T w\,dy=0,
\end{equation*}
and set
\begin{equation}\label{eq: g def in terms of w}
    g(x):=rf(x)+\delta(\chi_+(x)-\chi_-(x))w\biggl(\frac{x}{\delta}\biggr)- m,
\end{equation}
where the constant
\begin{equation*}
    m:=\delta\int_\T (\chi_+(x)-\chi_-(x)) w \biggl(\frac{x}{\delta}\biggr)\,dx
\end{equation*}
ensures that $g$ has zero average. Here we evaluate $w(x/\delta)$ using the periodic extension of \(w\), the cutoffs vanish near both endpoints of $[0,1)$, and then extend the resulting function periodically.

From the definition of $g$, it is easily checked that
\begin{align*}
    \|g-rf\|_{C^k}
    \le C_k  \delta \sum_{j=0}^k \delta^{-j} \|\partial^{(j)}_x w\|_{L^\infty} \le C_k  \delta^{1-k} \|w\|_{C^k} \le C_k \delta < \tau/2 , 
\end{align*}
for $\delta < \tau/(2C_k)$. Thus, using also \eqref{eq: fixed J property}, we get $\|g-f\|_{C^k}<\tau$ for $\delta$ sufficiently small.

Now, we want to estimate the energy of the Perona-Malik evolution from $g$ in terms of a suitable energy of $w$. To do so, we will use an ansatz flow to be used as a comparison with the real Perona-Malik evolution starting from $g$. Precisely, let $W \in C^\infty((0,\infty) \times \T) $ be such that 
\begin{equation*}
   W(0, \cdot) = w ,
\end{equation*}
and set
\begin{equation}\label{eq: V def}
   V(t,x):=rf(x)+\delta(\chi_+(x)-\chi_-(x))W\biggl(\frac{t}{\delta^2},\frac{x}{\delta}\biggr)-m ,
\end{equation}
so that $V(0)=g$.

\begin{lemma}\label{lem: V solves PM}
   Set $\eta=\ep/\delta^2$ and $\Omega_\chi := \operatorname{int}\{\chi_\pm=1\}$. If $W$ solves 
    \begin{equation}\label{eq: flow W}
        W_s = -\eta W_{yyyy} + \partial_y (\phi'(r+W_y)) , 
    \end{equation}
   then the ansatz $V$ in \eqref{eq: V def} solves the Perona-Malik equation on $(0, +\infty) \times \Omega_\chi$. 
\end{lemma}

\begin{proof}
    We consider the case where $\chi_+=1$, so we have $\chi_-=0$ and $f_x=1$. The other case where $\chi_+=0$ and $\chi_-=1$ is analogous. Writing $(s,y)=(t/\delta^2,x/\delta)$, direct computation gives
    \begin{align*}
        V_t (t,x)=\frac{1}{\delta}  W_s  (s,y), \quad
          V_x (t,x)=r +  W_y (s,y) ,  \quad   V_{xxxx} (t,x) = \frac{1}{\delta^3} W_{yyyy} (s,y) .
    \end{align*}
     Hence, if $W$ solves \eqref{eq: flow W}, 
     \begin{align*}
         V_t 
        &=\frac{1}{\delta } W_s \\
        &=\frac{1}{\delta }\bigl(-\eta W_{yyyy} + \partial_y (\phi'(r+W_y)) \bigr) \\
        &=- ( \eta \delta ^2 ) V_{xxxx} +\phi''(V_x)  V_{xx} , 
    \end{align*}
   which is the Perona-Malik equation with $\ep=\eta\delta^2$. 
\end{proof}

Hence, from now on we always take
\begin{equation*}
\boxed{
    \ep =\eta \delta^2 ,
    }
\end{equation*}
where \(\eta\) will remain fixed and \(\delta\) will tend to zero. Constants may depend on $\eta$ but are independent of \(\delta\). It is convenient to let 
\begin{equation*}
    F_{\eta,r}(U) :=  \int_\T \biggl[\frac{\eta}{2}|U_{yy}|^2+ \phi(U_y+r) \biggr] dy , 
\end{equation*}
which is the energy associated to the flow \eqref{eq: flow W}. 

\begin{lemma}\label{lem: local energy V}
    Let $K\Subset \Omega_\chi =\operatorname{int}\{\chi_\pm=1\}$ be a finite union of intervals, $\delta \in (0,1)$ and $\ep=\eta\delta^2$. Then, for every $t>0$,
    \begin{equation*}
        \int_K\biggl[\frac{\ep}{2}|V_{xx}(t,x)|^2+\phi(V_x(t,x))\biggr]dx
        \le 2 F_{\eta,r}(W(t/\delta^2)) . 
    \end{equation*}
    
\end{lemma}
\begin{proof}
    Fix $t>0$, set $s=t/\delta^2$ and
    \begin{equation*}
        q(y):=\frac{\eta}{2}|W_{yy}(s,y)|^2+\phi(W_y(s,y)+r).
    \end{equation*}
    By the definition of $V$, i.e. \eqref{eq: V def}, and the evenness of $\phi$, on $K$ we have
    \begin{equation*}
        \frac{\ep}{2}|V_{xx}(t,x)|^2+\phi(V_x(t,x))=q(x/\delta).
    \end{equation*}
    Since $q$ is nonnegative and $1$-periodic, for every $a\in\R$ we have
    \begin{equation*}
        \int_a^{a+\delta}q(x/\delta)\,dx
        =\delta\int_\T q(y)\,dy.
    \end{equation*}
    Identify $\T$ with $[0,1)$ and split $[0,1)$ into intervals of length $\delta$ and at most one incomplete end piece. By nonnegativity, the incomplete end piece contributes at most one full interval. Thus
    \begin{equation*}
        \int_K q(x/\delta)\,dx
        \le \int_0^1 q(x/\delta)\,dx
        \le (1+\delta)\int_\T q(y)\,dy
        \le 2 \int_\T q(y)\,dy,
    \end{equation*}
    since $\delta\le1$.
\end{proof}

In the next lemma, we find small times at which the true solution and the ansatz flow $V$ are arbitrarily close in the Perona-Malik energy.

\begin{lemma}\label{lem: interior comparison}
    Let $g$ be as in \eqref{eq: g def in terms of w}, let $V$ be the ansatz in \eqref{eq: V def} and let $W$ solve \eqref{eq: flow W} with initial data $w$. Set $u(t)=S^\ep(t)g$ where $\ep=\eta\delta^2$. Fix two intervals $ K_\pm\Subset \Omega_\chi = \operatorname{int}\{\chi_\pm=1\}$. Then, for every $\Lambda>0$ and $\delta$ sufficiently small, there exists a time $t_\delta $ such that
    \begin{equation*}
      \frac{t_\delta}{\delta^2 |\log(\delta)| } \in (\Lambda, 2 \Lambda) , 
    \end{equation*}
    and 
    \[
    \begin{aligned}
        \|u_x(t_\delta)-V_x(t_\delta)\|_{L^2(K_\pm)}
        &\to 0 ,\\
        \sqrt{\ep}\,
        \|u_{xx}(t_\delta)-V_{xx}(t_\delta)\|_{L^2(K_\pm)}
        &\to 0 , 
    \end{aligned}
    \qquad\text{as }\delta\downarrow0.
\]
\end{lemma}

\begin{proof}
  Let $h := u-V$ so that $h(0)=0$. By \eqref{eq: L^2 diss} and the definition of $g$,
$\|u(t)\|_{L^2}\le\|g\|_{L^2}\le C$ uniformly in $\delta$.
Energy dissipation gives $F_{\eta,r}(W(s))\le F_{\eta,r}(w)$,
and $\|w\|_{C^2}\le1$ bounds the initial energy uniformly in $\delta$.
Since $W$ has zero mean, Poincar\'e inequality and Sobolev embedding
give $\|W(s)\|_{L^\infty}\le C_\eta$. Thus \eqref{eq: V def} bounds
$\|V(t)\|_{L^2}$ uniformly in $\delta$, and hence
$\|h(t)\|_{L^2}^2\le M$ for every $0\le t\le1$.
  
  Direct computation shows that $h$ solves
\begin{equation}\label{eq:h}
h_t+\varepsilon h_{xxxx}=\partial_x (\phi'(u_x) - \phi'(V_x))-R,
\end{equation}
where $R=0$ on $(0,\infty)\times \Omega_\chi $ since, by Lemma \ref{lem: V solves PM}, $V$ solves the Perona-Malik equation on $\Omega_\chi$. Fix any $\theta\in C_c^\infty(\Omega_\chi)$ with $0\le\theta\le1$ and
$\theta=1$ near $K_\pm $, and for $N\ge 2$ set 
\[
Y (t)= \|\theta^N h\|_{L^2 }^2,\qquad
Z (t)=\|\theta^N h_{xx}\|_{L^2  }^2.
\]
We refer to Remark \ref{rem: why cutoff} below for a comment on this particular choice of the cutoff functions. With this choice $Y (0)=0$, and $\theta R=0$ since $R=0$ where $\theta \neq 0$. We will use multiple times the elementary bounds
\[
|\partial_x(\theta^N)|\le C_{N, \theta} \, \theta^{N-1},
\qquad
|\partial_x^2 (\theta^N)|\le C_{N, \theta} \,  \theta^{N-2} . 
\]

Testing \eqref{eq:h} with $\theta^{2N}h$, using $\theta  R=0$, and integrating by parts yields 
\begin{equation}\label{eq: h tested}
    \frac{1}{2} Y'(t) + \ep \int_{\mathbb T}\theta^{2N} hh_{xxxx} = - \int_\T (\phi'(u_x) - \phi'(V_x)) \partial_x(\theta^{2N} h ) . 
\end{equation}
Integrating by parts two times and using Young's inequality gives
\begin{equation*}
    \int_{\mathbb T}\theta^{2N} hh_{xxxx}
\ge \frac12 Z(t)
-C_N \|\theta^{N-2} h\|_{L^2 }^2 , 
\end{equation*}
and similarly 
\begin{equation}\label{eq: radice YT}
    \|\theta^N h_x\|_{L^2}^2
\le  \sqrt{Y(t)  Z(t) }
+C_N \|\theta^{N-1} h\|_{L^2 }^2 . 
\end{equation}
Moreover, since $\|\phi''\|_{L^\infty} \le 3$, the right-hand side of \eqref{eq: h tested} can be bounded by 
\begin{align*}
    3 \int_{\T} |h_x|| \theta^{2N} h_x + \partial_x(\theta^{2N}) h | & \le   C \| \theta^{N} h_x \|_{L^2}^2 + C_N \int_{\T} \theta^{2N-1} |h||h_x|   \\ & \le  C \| \theta^{N} h_x \|_{L^2}^2 +  C_N \| \theta^{N-1} h \|_{L^2}^2 \\ & \le C \sqrt{Y(t)  Z(t) }
+C_N \|\theta^{N-1} h\|_{L^2 }^2 ,
\end{align*}
where we have used \eqref{eq: radice YT} in the last line. Note that, in the second line, we have used Young's inequality in such a way to obtain a constant $C$ independent of $N$ on the first term. Putting together these estimates yields
\begin{equation*}
       \frac{1}{2} Y'(t) + \frac{\ep}{2} Z(t) \le C \sqrt{Y(t)  Z(t) }
+C_N \ep \|\theta^{N-2} h\|_{L^2 }^2 + C_N \|\theta^{N-1} h\|_{L^2 }^2 , 
\end{equation*}
and using Young's inequality
\begin{equation}\label{eq: diff inequlity theta_N}
Y '(t)+ \frac{\ep}{4}  Z (t)
\le \frac{C}{\varepsilon }Y (t)
+C_N\int_{\mathbb T}
\left(\theta^{2N-2}+\varepsilon \theta^{2N-4}\right)h^2.
\end{equation}
Here $C >0$ is independent of $N$ and $\varepsilon$. By the elementary inequality
\[
C_N(s^{2N-2}+s^{2N-4})\le s^{2N}+C_N'
\qquad \mbox{for all } s\ge 0 , 
\]
valid for some $C_N'>0$, taking $s=\theta/\sqrt{\varepsilon}$ gives
\[
C_N\left(\theta^{2N-2}+\varepsilon \theta^{2N-4}\right)
\le \varepsilon^{-1}\theta^{2N}
+C_N ' \varepsilon^{N-1}.
\]
Thus \eqref{eq: diff inequlity theta_N} and the global $L^2$ bound on $h$ imply, for $0 < t\le 1$,
\begin{align*}
Y '(t) + \frac{\ep}{4} Z (t)
& \le \frac{C}{\varepsilon }Y (t)
+C_N' M \varepsilon^{N-1} \\ & \le \frac{C}{\varepsilon }\left( Y  (t) + \frac{\ep}{4} \int_0^t Z (s) \, ds \right) 
+C_N' M \varepsilon^{N-1} . 
\end{align*}
By Gr\"onwall's inequality, for $0 < \tau \le 1$, 
\[
\sup_{t \le \tau }Y (t)
+\frac{\ep}{4} \int_0^\tau Z (t)\,dt
\le
C_N M\varepsilon^{N}
\left(e^{C \tau/\varepsilon }-1\right) .
\]
For $\Lambda>0$ as in the statement set
\[
\tau_\delta:=2\Lambda\delta^2|\log\delta|,
\]
and take $\delta$ small so that $\tau_\delta \le 1$. Since $\ep=\eta\delta^2$ the last estimate gives
\[
\sup_{t\le\tau_\delta}Y (t)
+ \frac{\ep}{4} \int_0^{\tau_\delta}Z (t)\,dt
\le C_{N,M,\eta}\delta^{2N-2C\Lambda/\eta}.
\]
Choose $N\ge2$ so that $2N-2C\Lambda/\eta>10$, and keep it fixed as $\delta\downarrow0$. Since $\theta=1$ on $K_\pm$, we obtain
\[
\sup_{t\le\tau_\delta}\|h(t)\|_{L^2(K_\pm)}^2
+ \frac{\ep}{4} \int_0^{\tau_\delta}\|h_{xx}(t)\|_{L^2(K_\pm)}^2\,dt
\le C\delta^{10}.
\]
By the integral mean value theorem, there exists $t_\delta \in (\tau_\delta/2, \tau_\delta)$ such that
\[
\varepsilon\|h_{xx}(t_\delta)\|_{L^2(K_\pm)}^2
\le\frac{\varepsilon}{\tau_\delta/2}
\int_{\tau_\delta/2}^{\tau_\delta}\|h_{xx}(t)\|_{L^2(K_\pm)}^2\,dt
\le\frac{C\delta^{10}}{\tau_\delta}
\le\frac{C\delta^8}{|\log\delta|}\to0.
\]
Moreover, since $\ep=\eta\delta^2$ we have 
$\|h_{xx}(t_\delta)\|_{L^2(K_\pm)}\le C\delta^3/\sqrt{|\log\delta|}$. Applying the interpolation inequality on each of $K_+$ and $K_-$ and summing gives
\[
\begin{aligned}
\|h_x(t_\delta)\|_{L^2(K_\pm)}^2
&\le C_K\left(
\|h(t_\delta)\|_{L^2(K_\pm)}\|h_{xx}(t_\delta)\|_{L^2(K_\pm)}
+\|h(t_\delta)\|_{L^2(K_\pm)}^2
\right)\\
&\le C\left(\frac{\delta^8}{\sqrt{|\log\delta|}}+\delta^{10}\right)\to0.
\end{aligned}
\]
Since $t_\delta \in (\tau_\delta/2,\tau_\delta)=(\Lambda \delta^2|\log\delta|, 2 \Lambda\delta^2|\log\delta|)$, this concludes the proof.
\end{proof}

\begin{rmk}\label{rem: why cutoff} 
In principle, one would like to choose a single cutoff $\theta$ with $\theta = 0$ outside $\Omega_\chi$ and such that $|\partial_x^{(k)}\theta|\le C_k\theta$ for $k=1,2$, but these requirements
cannot hold simultaneously for a nontrivial cutoff. We therefore fix a standard cutoff $\theta$ and use its powers, which satisfy
\[
|\partial_x^{(k)}(\theta^N)|\le C_{N,k} \theta^{N-k} , 
\qquad k=1,2.
\]
Choosing $N$ sufficiently large, and then keeping it fixed as
$\delta \downarrow 0$, allows the localization errors to be absorbed. 
\end{rmk}

Since $\phi$ is globally Lipschitz, Lemma \ref{lem: local energy V} and Lemma \ref{lem: interior comparison} immediately imply that the energy of the true solution $u(t)=S^\ep(t)g$ in $K_\pm$ at time $t = t_\delta$ is bounded by that of $W$ at time $s \sim t_\delta/\delta^2 \sim |\log(\delta)|$. 

\begin{cor}\label{cor: small enerhy Kpm} 
Let $\Lambda >0$, $\delta \in (0,1)$, $\ep=\eta\delta^2$, and $t_\delta$ be the time given by Lemma \ref{lem: interior comparison} relative to $\Lambda$. Then 
\begin{equation*}
      \int_{K_+ \cup K_-} \biggl[\frac{\ep}{2}|u_{xx}(t_\delta)|^2+\phi(u_x(t_\delta))\biggr]dx \le 2  F_{\eta,r}\big(W(\Lambda |\log(\delta)|) \big) + o_\delta(1) , 
\end{equation*}
where $o_\delta(1) \to 0$ as $\delta \downarrow 0$ for $\eta, \Lambda$ fixed. 
\end{cor}

\begin{proof}
    Set $K_{\pm}:=K_+\cup K_-$. By \eqref{eq: flow W} we have
    \begin{equation*}
        \frac{d}{ds}F_{\eta,r}(W(s))=-\|W_s(s)\|_{L^2(\T)}^2\le 0 . 
    \end{equation*}
 By Lemma \ref{lem: local energy V} we get
    \begin{align*}
        \int_{K_\pm} \biggl[\frac{\ep}{2}|V_{xx}(t_\delta)|^2+\phi(V_x(t_\delta))\biggr]dx \le 2 F_{\eta,r}\bigl(W(t_\delta/\delta^2)\bigr) \le 2 F_{\eta,r}\bigl(W(\Lambda|\log\delta|)\bigr),
    \end{align*}
    where we used $t_\delta \ge \Lambda \delta^2 |\log(\delta)|$ and monotonicity. Lemma \ref{lem: interior comparison} and the boundedness of $\phi'$ therefore imply
    \begin{equation*}
        \int_{K_\pm}\biggl[\frac{\ep}{2}|u_{xx}(t_\delta)|^2+\phi(u_x(t_\delta))\biggr]dx \le 2 F_{\eta,r}\bigl(W(\Lambda|\log\delta|)\bigr)+o_\delta(1),
    \end{equation*}
   as desired.
\end{proof}

Thus, to complete the proof of Proposition \ref{prop: prop: anomalous dissipation tau ep} (which, in turn, implies Proposition \ref{prop: anomalous dissipation}), we are left with two tasks: to find an initial datum $w$ such that $\| w\|_{C^k} \le \delta^k$ and $F_{\eta,r}\bigl(W(\Lambda|\log\delta|)\bigr)$ is very small, and to estimate the Perona-Malik energy of $u(t_\delta)$ outside $K_\pm$. We do this, respectively, in Sections \ref{sbs: decay W in log time} and \ref{sbs: gluing errors and final} below.

\subsubsection{Rapid energy dissipation for the rescaled flow}\label{sbs: decay W in log time}

 For $\eta>0, r>1$, consider the flow
 \begin{equation}
\begin{cases}\label{eq: flow W with data w}
W_s = -\eta W_{yyyy} + \partial_y (\phi'(r+W_y)) & \text{in }(0,+\infty)\times \T,\\
W(0,\cdot)=w & \text{on } \T , 
\end{cases}
\end{equation}
where $w \in C^\infty(\T)$ has zero mean, and this condition is preserved by the flow. The goal of this subsection is to prove the following result. 

\begin{prop}\label{prop: existence perturbation small energy flow} Fix $e>0$ and $k\ge 2$ integer. Then, for every $r,\eta$ as in Proposition \ref{prop: nondeg for a.e. r eta} with $\eta$ sufficiently small, there exists a constant $C_\circ=C_\circ(e,k, r,\eta)>0$ such that, for every $\mu>0$ small (possibly depending on $k$), there exists an odd initial datum $w_\mu \in C^\infty_{\rm odd}(\T)$ and a time $T_\mu \le C_\circ |\log(\mu)|$ such that 
\begin{equation*}
    \| w_\mu \|_{C^k(\T)} < \mu, \qquad F_{\eta,r} \bigl( W(T_\mu) \bigr) < e , 
\end{equation*}
where $W$ is the solution to \eqref{eq: flow W with data w} starting from $w_\mu$.
    
\end{prop}

\medskip
\noindent\textbf{Stationary profiles: stability and nondegeneracy.} A stationary solution of \eqref{eq: flow W with data w} satisfies 
\begin{equation}\label{eq: stationary states flow W}
    -\eta \overline{W}_{yyy} + \phi'(r+\overline{W}_y) = \lambda , 
\end{equation}
for some constant $\lambda \ge 0$. The fact that $\lambda \ge 0$ can be seen by multiplying the equation by $r+\overline{W}_y$ and integrating on $\T$. 

We say that a stationary solution $\overline{W}$ to \eqref{eq: stationary states flow W} is stable if 
\begin{equation*}
 Q_{\overline{W}}(h,h):=\int_\T \bigl[\eta |h_{yy}|^2+\phi''(r+\overline{W}_y) |h_y|^2  \bigr]
 \geq 0 , 
 \quad \forall \, h\in H^2(\T)
 \text{ with} \int_\T  h=0.
\end{equation*}
\begin{rmk}\label{rem: constant func instability}
Testing stability with $h(y)=\sin(2\pi y)$, it is easily seen that the constant solution $\overline{W} \equiv c \in \R$ is unstable if $  \eta (2\pi)^2 + \phi''(r) < 0 $, which is always the case for $\eta$ sufficiently small since $\phi''(r)<0$ for $r>1$.  
\end{rmk}

From now on, we will restrict to the class of odd\footnote{Referring to the periodic extension to $\R$.} functions to exclude the translation \(\overline{W}_y\), which is even for an odd stationary profile \(\overline{W}\), and lies in the kernel of the linearized operator because every translate of \(\overline{W}\) is also stationary. This is convenient to remove this degenerate direction from every stationary solution. 

\begin{lemma}\label{lem: one oscillation} Every nonconstant, odd, stable (with respect to odd perturbations) solution $\overline{W}$ of \eqref{eq: stationary states flow W} has $\overline{W}_y$ monotone on each of the intervals $(0, 1/2)$ and $ (1/2, 1)$.   
\end{lemma}

\begin{proof}
Set $p:=r+\overline W_y$. By \eqref{eq: stationary states flow W}, $p$ satisfies
$-\eta p_{yy}+\phi'(p)=\lambda$ and has mean $r$. Since $\overline W$ is nonconstant
and periodic, $p$ is nonconstant. By uniqueness for the ODE, every critical point
of $p$ is nondegenerate, and $p$ is symmetric with respect to each such point. In particular,
reflection about each extremum shows that consecutive minima have the same value
and are equally spaced, and likewise for the maxima.

Every even mean-zero $v\in H^1(\T)$ has an odd periodic primitive $h\in H^2(\T)$. Applying the stability of $\overline W$ to $h$ gives
\begin{equation}\label{eq: slope stability}
    Q_p(v,v):=\int_\T
    \bigl[\eta |v_y|^2+\phi''(p)v^2\bigr]\,dy\ge0.
\end{equation}
Since $p$ is even, $y_0=0$ is an extremum. If $p$ had more than one oscillation per period,
the next extremum $y_1>0$ of the same type would satisfy $y_1\le 1/2$. Set $v=p_y\chi_{(y_0,y_1)}$, so that $\int_\T v=p(y_1)-p(y_0)=0$.

We compute two weak derivatives of $v$. For any $\psi\in C^\infty(\T)$,
integration by parts gives
\begin{align*}
    \langle v_y,\psi\rangle
     =-\int_{y_0}^{y_1}p_y\psi_y\,dy 
     =p_y(y_0)\psi(y_0)-p_y(y_1)\psi(y_1)
      +\int_{y_0}^{y_1}p_{yy}\psi\,dy , 
\end{align*}
and both endpoint terms vanish because $y_0$ and $y_1$ are extrema of $p$. Thus $v_y=p_{yy}\chi_{(y_0,y_1)}$ and $v\in H^1(\T)$. Hence, a second integration by parts gives
\begin{align*}
    \langle v_{yy},\psi\rangle
     =-\int_{y_0}^{y_1}p_{yy}\psi_y\,dy 
     =p_{yy}(y_0)\psi(y_0)-p_{yy}(y_1)\psi(y_1)
      +\int_{y_0}^{y_1}p_{yyy}\psi\,dy.
\end{align*}

Set $L=-\eta\partial_y^2+\phi''(p)$ and note that, differentiating $-\eta p_{yy}+\phi'(p)=\lambda$, it follows that $L(p_y) =0$. Then, by the formulas above
\begin{align*}
    \langle Lv,\psi\rangle
    & =\eta p_{yy}(y_1)\psi(y_1)-\eta p_{yy}(y_0)\psi(y_0) 
    +\int_{y_0}^{y_1} L(p_y)\psi\,dy \\ & = \eta p_{yy}(y_1)\psi(y_1)-\eta p_{yy}(y_0)\psi(y_0) .
\end{align*}
Moreover, since $p(y_0)=p(y_1)$, the ODE implies $p_{yy}(y_0)=p_{yy}(y_1)$.
This common value is nonzero because the extrema are nondegenerate. Hence  
\begin{equation*}
    Lv=\eta p_{yy}(y_0)(\delta_{y_1}-\delta_{y_0}).
\end{equation*}
Since $v(y_0)=v(y_1)=0$, we have
    \begin{equation*}
        Q_p(v,v) = \langle Lv, v \rangle =0 . 
    \end{equation*}
Set $v_e(y):=v(y)+v(-y)$. This function is even and has mean zero. Since $p$ is even
and the two summands are supported on opposite half-periods, $Q_p(v_e,v_e)=2Q_p(v,v)=0$.
By stability $Q_p(v_e+t\xi,v_e+t\xi)\geq0$ for every $t\in\R$ and every even mean-zero $\xi\in H^1(\T)$. Differentiating at $t=0$ gives
\begin{equation*}
 0=Q_p(v_e,\xi)=2\langle Lv,\xi\rangle
 =2\eta p''(y_0)\bigl(\xi(y_1)-\xi(y_0)\bigr).
\end{equation*}
Choosing $\xi$ with $\xi(y_0)\ne \xi(y_1)$ gives a contradiction.

Thus $p$ has exactly one oscillation. Since $\overline{W}$ is odd,
$p=r+\overline W_y$ is even, and periodicity gives
$p_y(0)=p_y(1/2)=0$. These are therefore its only critical
points modulo $1$, so $\overline W_y=p-r$ is monotone on each of
$(0,1/2)$ and $(1/2,1)$.
\end{proof}

The following lemma is the only point in the argument where the supercriticality assumption \(r>1\) is essential, and its statement fails even for $r=1$. 

\begin{lemma}\label{lem: stable small energy}
Let $K\Subset(1,\infty)$ be compact, $\eta>0$, and let $\mathcal{S}_{K,\eta}$ be the family of odd, stable (with respect to odd perturbations) solutions of \eqref{eq: stationary states flow W} with $r \in K$. Then 
\[
\sup_{\overline{W} \in \mathcal{S}_{K,\eta}}  F_{\eta, r}(\overline{W})  \to 0,  \quad \mbox{as } \eta \downarrow 0 . 
\]
\end{lemma}

\begin{proof}
Let $\overline W\in\mathcal{S}_{K,\eta}$ be a stationary profile with parameter
$r\in K$, and set $p:=r+\overline W_y$. With a little abuse of notation, we write $p\in \mathcal{S}_{K,\eta}$ to mean $\overline W \in   \mathcal{S}_{K,\eta}$. Then
\[
    -\eta p_{yy}+\phi'(p)=\lambda,
    \qquad \int_\T p\,dy=r.
\]
Moreover, every even mean-zero $v\in H^1(\T)$ has an odd
periodic primitive $h\in H^2(\T)$, and the stability of $\overline{W}$ implies stability \eqref{eq: slope stability} in terms of $p$. Since, in terms of $p$, 
\[
    F_{\eta,r}(\overline W)
    =\int_\T\biggl[\frac{\eta}{2}|p_y|^2+\phi(p)\biggr]\,dy,
\]
it suffices to show that the latter quantity tends to zero
uniformly over $ \mathcal{S}_{K,\eta}$ as $\eta\downarrow 0$. Let
\begin{equation*}
    \kappa_-:=\min K,\qquad \kappa_+:=\max K,\qquad
    a_p:=\min_\T p,\qquad A_p:=\max_\T p.
\end{equation*}
Since $A_p \ge r>1$, evaluating the equation
at a maximum and a minimum gives
\begin{equation*}
    0<\phi'(A_p)\le\lambda\le\phi'(a_p),
    \qquad 0<a_p \le r\le A_p .
\end{equation*}

First, we show that $A_p \to + \infty$ uniformly for $p\in  \mathcal{S}_{K,\eta}$ as $\eta\downarrow 0$. Otherwise, there
exist $\eta_j\to0$ and corresponding $p_j\in\mathcal{S}_{K,\eta_j}$ with
$\max_\T p_j\le M$ for some fixed $M>\kappa_+$. Set
$\theta:=(1+\kappa_-)/2>1$, by the mean constraint
\begin{equation*}
    \kappa_-\le\int_\T p_j\,dy
    \le\theta+(M-\theta)|\{p_j\ge\theta\}|  \quad \implies 
    \quad
    |\{p_j\ge\theta\}|\ge\frac{\kappa_- - \theta}{M-\theta}>0.
\end{equation*}
For $j$ sufficiently large, $p_j$ is not constant by the Remark~\ref{rem: constant func instability}. By Lemma~\ref{lem: one oscillation}, $\{p_j\ge\theta\}$ contains an interval $I_j=(y_j,y_j+b)\subset\{p_j\ge\theta\}\cap(0,1/2)$,
with $b>0$ independent of $j$. 

Since $\theta\le p_j\le M$ on $I_j$, we have $\phi''(p_j)\le-c_0$ there
for some $c_0>0$ independent of $j$. Then the function
\begin{equation*}
    w_j(y):=\sin\left(\frac{2\pi(y-y_j)}{b}\right)\chi_{I_j}(y)
\end{equation*}
belongs to $H^1(\T)$, has mean zero, and 
\begin{equation*}
    \partial_y w_j(y) = \frac{2\pi}{b} \cos\left(\frac{2\pi(y-y_j)}{b}\right)\chi_{I_j}(y) . 
\end{equation*}
Testing stability \eqref{eq: slope stability} with $w_j(y)+w_j(-y)$, which is even and zero-mean, gives
\begin{equation*}
    0\le 2 Q_{p_j}(w_j, w_j)
    \le 2 \left[ \eta_j \left(\frac{2\pi}{b} \right)^2 -c_0\right]
    \int_\T w_j^2\,dy<0
\end{equation*}
for $j$ sufficiently large, contradiction. Hence $A_p \to + \infty$ as $\eta \downarrow 0 $ uniformly for $p\in \mathcal{S}_{K,\eta}$.

Multiplying the equation by $p_y$ and integrating gives
\begin{equation}\label{eq: stable first integral}
   -  \frac{\eta}{2}|p_y|^2 + \phi(p) - \lambda p \equiv c \in \R , 
\end{equation}
where $\lambda=\lambda_p \ge 0$ depends on $p$. For $\eta$ sufficiently small, $A_p >\kappa_+$ uniformly. Evaluating at a maximum and minimum point of $p$, we obtain
\begin{equation*}
    0<\lambda_p
    =\frac{\phi(A_p)-\phi(a_p)}{A_p-a_p}
    \le\frac{\phi(A_p)}{A_p-\kappa_+}
    \to 0
\end{equation*}
uniformly for $p\in \mathcal{S}_{K,\eta}$ as $\eta \downarrow 0$, since $\phi(s)/s\to0$ as $s\to\infty$.

Finally, testing the equation with $p$ gives
\begin{equation*}
    \eta\int_\T |p_y|^2\,dy
    +\int_\T p\phi'(p)\,dy
    =r\lambda_p \le \kappa_+\lambda_p .
\end{equation*}
Since $s\phi'(s)= s^2/(1+s^2)$ is nonnegative and increasing
for $s\ge0$, it follows that
\begin{equation*}
    \eta\int_\T |p_y|^2\,dy\to0,
    \qquad
    a_p \phi'(a_p)\le \kappa_+\lambda_p \to0.
\end{equation*}
In particular, $a_p\to0$ uniformly for $p\in \mathcal{S}_{K,\eta}$. Evaluating
\eqref{eq: stable first integral} at an arbitrary point and at a minimum point, and integrating we get
\begin{equation*}
    \int_\T\phi(p)\,dy
    =\frac{\eta}{2}\int_\T |p_y|^2\,dy
      +\lambda_p(r-a_p)+\phi(a_p)
    \le\frac32 \kappa_+\lambda_p+\phi(a_p)
    \to0 , 
\end{equation*}
and this concludes the proof.
\end{proof}

The following result ensures that for a.e. parameter stationary profiles are nondegenerate.

\begin{prop}\label{prop: nondeg for a.e. r eta}
For almost every pair
$(r,\eta)\in(1,\infty)\times(0,\infty)$,
equation \eqref{eq: stationary states flow W} has finitely
many odd solutions with zero mean, all of which are
nondegenerate within this class.
\end{prop}

\begin{proof}
Set $ X:=H^4_{\rm odd}(\T)$ and $Y:=L^2_{\rm odd}(\T)$,
and consider the smooth map $ \mathcal S :X\times (1,\infty)\times(0,\infty) \to Y$ defined by 
\begin{equation}\label{eq: mathcal S def}
    \mathcal S :X\times (1,\infty)\times(0,\infty) \to Y,
    \qquad
    \mathcal S (W,r,\eta)
    := - \eta W_{yyyy}+\partial_y (\phi'(r+W_y) ) .
\end{equation}
Observe that $\mathcal S (W,r,\eta)=0$ if and only if $W$ is a stationary solution of \eqref{eq: flow W with data w} with parameters $(r,\eta)$; that is, it solves \eqref{eq: stationary states flow W} for some $\lambda \ge 0$. A stationary solution $(W, r, \eta)$ is nondegenerate if the linearized operator
\[
    L_W h:=D_W\mathcal S(W,r,\eta)[h]
    = - \eta h_{yyyy}
     + \partial_y\bigl(\phi''(r+W_y)h_y\bigr) , \qquad L_W:X\to Y , 
\]
is invertible. Note that $L_W$ is self-adjoint. Moreover, $L_W$ is a compact
perturbation of the isomorphism $h\mapsto-\eta h_{yyyy}$.
Thus $L_W$ is Fredholm of index zero, and nondegeneracy
is equivalent to $\ker(L_W)=\{0\}$.

\smallskip
\noindent\textbf{Step 1.} \textit{The full derivative $ D\mathcal S $ is
surjective at every nonzero stationary solution.}

First, a dimension count using the Fredholm splitting
\cite[Section~2.2, Remark~2.4]{AmbrosettiMalchiodi} gives that the full derivative $D\mathcal S : X \times \R \times \R \to Y$ is Fredholm of index two. Since $D\mathcal S$ is Fredholm, it has closed range. Thus, to prove surjectivity, it suffices to show that every $z \in \operatorname{ran}(D\mathcal S)^\perp $ vanishes. 

Let $z$ be such a function. In particular, $z$ is orthogonal to
$\operatorname{ran}(L_W)$, and self adjointness and elliptic regularity yield $ L_W z=0$. Orthogonality to the $r, \eta$
directions also gives, respectively, 
\begin{equation}\label{eq: orth in r}
    0= \int_\T \partial_y(\phi''(r+W_y)) z \, dy = -  \int_\T \phi''(r+W_y) z_y \, dy , 
\end{equation}
and 
\begin{equation}\label{eq: orth in eta}
    0= \int_\T W_{yyyy} z \, dy . 
\end{equation}
Since $L_W z =0$, we have that $- \eta z_{yyy}
     + \phi''(r+W_y)z_y$ is constant. Integrating on $\T$ and using \eqref{eq: orth in r} gives that this constant is zero, therefore 
\begin{equation*}
    - \eta z_{yyy}
     + \phi''(r+W_y)z_y = 0 .  
\end{equation*}
On the other hand, since $\mathcal S(W,r,\eta)=0$ we have
\begin{equation*}
    - \eta W_{yyyy}
     + \phi''(r+W_y)W_{yy} = 0 . 
\end{equation*}
Thus $z_y$ and $W_{yy}$ solve the same second-order
ODE. Their Wronskian $z_{yy} W_{yy} -  z_{y} W_{yyy} $ is consequently constant since, by the ODE, 
\begin{equation*}
    \partial_y(z_{yy} W_{yy} -  z_{y} W_{yyy}) = z_{yyy} W_{yy} - z_yW_{yyyy} =0 
\end{equation*}
Moreover, the second orthogonality
identity \eqref{eq: orth in eta} implies
\[
  \int_\T\bigl(z_{yy} W_{yy} -  z_{y} W_{yyy} \bigr)\,dy
    =2\int_\T z W_{yyyy} \,dy=0.
\]
Consequently, $z_y$ and $W_{yy}$ are linearly dependent. Since $z_y$ is even, whereas $W_{yy}$ is odd and nonzero, we obtain $z_y=0$. Oddness then gives $z=0$, proving surjectivity.

\smallskip
\noindent\textbf{Step 2.} \textit{Nondegeneracy for a.e. parameter.}

 Since $D\mathcal S$ is surjective and Fredholm of index two
at every nonzero stationary profile, the implicit function
theorem gives that
\[
    \mathcal M ^2
    :=\bigl\{(W,r,\eta)\in X\times (1,\infty)\times(0,\infty) \mid
             \mathcal S(W,r,\eta)=0,\ W\ne0\bigr\}
\]
is a smooth two-dimensional manifold, locally parametrized by $\ker(D\mathcal S)$. Consider the projection
\[
    \pi:\mathcal M^2 \to (1,\infty)\times(0,\infty), 
    \qquad \pi(W,r,\eta):=(r,\eta).
\]
Its differential satisfies
\[
    \ker \bigl( D\pi(W,r,\eta) \bigr) 
    =\bigl\{(h,0,0) \in T_{(W,r,\eta)} \mathcal M ^2 \mid  h \in \ker(L_W) \bigr\}.
\]
Since both manifolds have dimension two, $D\pi(W,r,\eta)$ is surjective if and only if its kernel is zero, and since $L_W$ is
Fredholm of index zero, it is invertible exactly when its kernel is zero. Thus, a pair $(r, \eta)$
is a regular value of $\pi$ precisely when every nonzero
odd stationary profile at $(r, \eta)$ is nondegenerate. Sard's theorem gives that a.e. such $(r,\eta)$ have this property.

It remains to account for the zero solution $W\equiv 0$, which is degenerate precisely when $ \eta(2\pi k)^2+\phi''(r) = 0$ for some $k\ge1$. This is a countable union of smooth graphs and therefore
has two-dimensional Lebesgue measure zero too.

\smallskip
\noindent\textbf{Step 3.} \textit{Finiteness.}

We are left to show that these nondegenerate profiles are finitely many. Fix parameters $(r,\eta)$ for which all odd stationary
profiles are nondegenerate, the corresponding slope $p:= r + W_y$ satisfies
\[
    -\eta p_{yy}+\phi'(p)=\lambda,\qquad
    \int_\T p\,dy=r.
\]
Integration and boundedness of $\phi'$ give $ |\lambda|\le\|\phi'\|_{L^\infty} \le C$. Periodicity and the prescribed mean then bound $p$ and $p_y$,
and the equation yields bounds on all higher derivatives.
Consequently, the set of odd stationary profiles is compact. Nondegeneracy and the implicit function theorem make every profile isolated in $X$, so there
are only finitely many.
\end{proof}

\medskip
\noindent\textbf{Energy decay in logarithmic time.} The core of the proof of the small energy of $W$ in logarithmic time is the following finite-dimensional result.

\begin{lemma}\label{lem:log-escape}
Let $\Phi_t^X : \R^N \to \R^N$ be the flow of a Lipschitz $C^1$ vector field
$X:\R^N\to\R^N$. Let $K$ be compact, containing a
neighborhood of $0$, and with $\Phi_t^X (K) \subseteq K$ for all $t\ge 0$. Let $E\in C^1(\R^N)$ be such that:
\begin{enumerate}

\item[$(i)$] $E$ has finitely many critical points
$q_1,\ldots,q_m$ in $K$, and at these points $X(q_i)=0$,
while $ \nabla E(z) \cdot X(z)<0$ for every $z\in K \setminus \{q_1,\ldots,q_m\}$.  
\item[$(ii)$] $\nabla E $ is differentiable at $q_i$, $ \nabla^2E(q_i)$ is invertible and $\nabla^2E(q_i)=-G_i \nabla X(q_i)$ for some symmetric positive definite matrix $G_i$.

\item[$(iii)$] There is $e>0$ such that every local minimum $q \in K$ of $E$ satisfies $E(q)<e$. 
\end{enumerate}
Then there exist $C>0$ and $\rho_0\in(0,1)$
such that, for every $0<\rho<\rho_0$, there are $z_\rho \in B_\rho(0)$ and a time $T_\rho$ satisfying
\[
 0\le T_\rho \le C|\log (\rho)|,\qquad
 E\bigl(\Phi_{T_\rho}^X (z_\rho)\bigr)<e.
\]
\end{lemma}

\begin{proof}
Define $F:=\Phi_1^X : \R^N \to \R^N$. At each critical point $q_i \in K$ with $E(q_i)\ge e$,
the Hessian has a negative eigenvalue, since it is invertible and $q_i$
is not a local minimum. Thus $ \nabla X(q_i)=-G_i^{-1}\nabla^2E(q_i)$ has a
positive eigenvalue, and $\nabla F(q_i)=\exp( \nabla  X(q_i))$ has an eigenvalue
greater than one. Set $I_e :=\{i  :  E(q_i) \ge e\}$ and let $\lambda>1$ be a lower bound for this eigenvalue of $\nabla F(q_i)$ for every $i\in I_e$.

By the local $C^1$ volume lemma of Fried and Shub
\cite[p. 213]{FriedShub1979}, applied choosing $\delta \in (0, \lambda-1)$, each $q_i$ with $i \in I_e$ has a neighborhood $\U_i$
such that
\begin{equation}\label{eq: volume bound iterates}
{\rm Vol} \bigl (\{x\in\R^N \, : \,  x,F(x),\ldots,F^{k-1}(x)\in \U_i\}\bigr)
 \le C e^{-ak}, \qquad \forall k \ge 1 . 
\end{equation}
The constants $C,a>0$ can be chosen uniformly since there are finitely many $q_i$.

Shrink the $\U_i$ so that $F(\U_i)\cap \U_j=\varnothing$ for $i\ne j$, which can be done since $X(q_i)=0$ for every $i$, and set $\U:=\bigcup_{i \in I_e} \U_i$. By compactness, we have that 
\begin{equation*}
    E(x) - E(F(x))  \ge \delta>0  , \quad \mbox{on } (K\cap\{E\ge e\})\setminus \U . 
\end{equation*}
Indeed, the function $E-E\circ F$ is continuous and strictly positive on that set by $(i)$. If $x\in K$ and $E(F^j(x))\ge e$, then each previous iterate $F^i(x)$ outside $\U$ for $i \le j-1$ costs at least $\delta$ in energy. Hence, the total number of such visits outside $\U$ of the orbit $ \{ F^i(x) \}_{i=0}^{j-1}$ is bounded by $M:=\lfloor\osc_K E/\delta \rfloor$.

For $p\ge0$ and $j\ge 1$ integers, let  
\begin{equation*}
    V_p(j) = {\rm Vol} \bigl (\{x\in K  \mid \mbox{at most } p \mbox{ among } x,F(x),\ldots,F^{j-1}(x) \mbox{ lie outside } \U\}\bigr). 
\end{equation*}
We claim that
\begin{equation}\label{eq: volume bound induction}
    V_p(j) \le C_p e^{- c_p j } , \quad \forall j\ge 1 . 
\end{equation}
The proof is by induction on $p$. Since $F(\U_i)\cap \U_j=\varnothing$ for $i\ne j$, consecutive iterates in $\U$ lie
in a single $\U_i$, so summing the volume bound \eqref{eq: volume bound iterates} over $i$ gives $V_0(j)\le C_0 e^{-aj}$, which is the case $p=0$. With no loss of generality we also assume $C_0 \ge |K|$.

For the induction step, fix an integer $0\le h<j$ and consider a point $x$
counted by $V_p(j)$. Then, either $F^\ell(x)\in\mathcal U$ for every
$0\le\ell<h$ or $F^\ell(x)\notin \mathcal U$ for some $0\le\ell<h$, in which case at most $p-1$ of the remaining iterates $F^h(x),\ldots,F^{j-1}(x)$ lie outside $\U$. Since $\operatorname{Lip}(F^{-h})\le
e^{h\operatorname{Lip}(X)}$, these two cases imply
\[
 V_p(j)\le C_0e^{-ah}+e^{Lh}V_{p-1}(j-h)  \le C_0e^{-ah}+ C_{p-1} e^{h(L+c_{p-1})} e^{-c_{p-1} j } , 
\]
where $L:=N\operatorname{Lip}(X)$ and we have used the induction hypothesis for $p-1$. Applying this inequality to $h=\lfloor\theta j\rfloor$,
with $0<\theta<c_{p-1}/(L+c_{p-1})$, gives the desired estimate for $p$, which concludes the induction. 

Applying \eqref{eq: volume bound induction} to $p=M$ gives, for every $j\ge1$,
\[
{\rm Vol} \bigl (\{x\in K\mid E(F^j x)\ge e\}\bigr)\le V_M(j)\le C_M e^{-c_M j}.
\]
Choosing $T_\rho=j=\lceil (N+1)|\log(\rho)|/c_M \rceil$, for all sufficiently small $\rho$ this bound is less than $|B_\rho(0)|$ and $B_\rho(0)\subset K$. Thus some
$z_\rho\in B_\rho(0)$ satisfies $E(\Phi_{T_\rho}^X(z_\rho))<e$, with $T_\rho\le C|\log (\rho)|$.
\end{proof}

Now we have all the ingredients to prove Proposition \ref{prop: existence perturbation small energy flow}.

\begin{proof}[Proof of Proposition \ref{prop: existence perturbation small energy flow}]
Set $\mathcal N(W)=\phi''(r+W_y)W_{yy}$, viewed as a map from
$H^3_{\rm odd}(\T)$ to $H^1_{\rm odd}(\T)$. Then the flow reads
\begin{equation*}
\begin{cases}
W_s = -\eta W_{yyyy} + \mathcal N(W) & \text{in }(0,+\infty)\times \T,\\
W(0,\cdot)=w & \text{on }\T.
\end{cases}
\end{equation*}
For $w \in \mathcal{B}_* := \{ w \in H^3_{\rm odd}(\T) \mid \|w\|_{H^3}\le 1 \}$,
energy dissipation gives $\|W(s)\|_{H^2}\le C$. Since $\phi''$ is bounded,
we obtain $\|\mathcal N(W(s))\|_{L^2}\le C$ for all $s\ge 0$. Expanding
the equation in Fourier series and using this estimate gives
$\|W(s)\|_{H^3}\le C_0$ for all $s\ge 0$.

\smallskip
\noindent\textbf{Step 1.} \textit{Reduction to a finite-dimensional flow.}

Since $\phi$ is smooth, $\mathcal N:H^3_{\rm odd}(\T)\to H^1_{\rm odd}(\T)$
is Lipschitz on bounded sets. Choose $R>C_0$ and a smooth cutoff
$\chi\in C^\infty([0, + \infty); [0,1])$ with $\chi=1$ on $[0,1]$ and $\chi=0$
on $[2,\infty)$. Set
\[
    \mathcal N_R(W):=\chi\!\left(\frac{\|W\|_{H^3}}{R}\right)\mathcal N(W).
\]
Then $\mathcal N_R \in C^\infty(H^3_{\rm odd}(\T); H^1_{\rm odd}(\T))$ has globally bounded first and second derivatives, and agrees with
$\mathcal N$ whenever $\|W\|_{H^3}<R$. In this proof we only consider
initial data $w\in\mathcal{B}_*$ for the original equation. By the preceding
bound, the corresponding solutions satisfy $\|W(s)\|_{H^3}\le C_0<R$
for all $s\ge 0$. Hence, by uniqueness, the two flows coincide for all
such initial data and all $s\ge 0$. With a little abuse of notation, we therefore write just $\mathcal N$ in place of
$\mathcal N_R$ throughout the proof.

The eigenvalues of $\eta\partial_y^4$ on the odd subspace are
$\lambda_k=\eta(2\pi k)^4$, so
\[
    \frac{\lambda_{N+1}-\lambda_N}
    {\sqrt{\lambda_{N+1}}+\sqrt{\lambda_N}}
    =\sqrt\eta(2\pi)^2(2N+1)\to + \infty.
\]
Thus, for $N$ sufficiently large, the inertial manifold theorem and its
smoothness refinement (e.g. apply \cite[Theorem~2.15]{Zelik2014} with $\beta=-1$, and use \cite[Remark~2.19]{Zelik2014} with $k=1$ to get $C^1$ regularity)
give an $N$-dimensional invariant manifold for the flow. It is
parametrized by a globally Lipschitz $C^1$ map
$\Gamma:\R^N\to H^3_{\rm odd}(\T)$ of the form
\[
    \Gamma(a)=\sum_{k=1}^N a_ke_k+\Psi(a),\qquad
    e_k(y)=\sqrt2\sin(2\pi ky),\qquad
    P_N\Psi(a)=0,\qquad \Gamma(0)=0,
\]
where $P_N$ denotes the projection onto the first $N$ sine modes on $\T$.

Set $\mathcal M:=\Gamma(\R^N)$. Identify $P_NH^3_{\rm odd}(\T)$ with
$\R^N$ and set $A_N=\operatorname{diag}(\lambda_1,\ldots,\lambda_N)$.
Applying $P_N$ to the equation on $\mathcal M$ and using
$P_N\Gamma(a)=a$, we obtain
\begin{equation}\label{eq: fdim flow}
    \partial_s a=X(a):=-A_Na+P_N\mathcal N (\Gamma(a)),
    \qquad W=\Gamma(a).
\end{equation}
Since $\Gamma$ and $\mathcal N$ are globally Lipschitz and $C^1$,
and $P_N : H^1_{\rm odd}(\T)\to\R^N$ is a bounded operator, $X$ is a globally
Lipschitz $C^1$ vector field. In particular, its flow $\Phi_s$ is
defined for all $s\in\R$.

Now we have to ensure that an equilibrium which is a saddle point for the original equation (in the odd class) remains a saddle for the finite-dimensional flow \eqref{eq: fdim flow} on $\mathcal M$. To do so, we show that $\mathcal M$ locally contains its unstable manifold. 

A point on the unstable manifold approaches its equilibrium when followed backward in time, so its past is bounded.
By the backward characterization of $\mathcal M$
\cite[Definition~2.6 and Sections~2.4--2.5]{Zelik2014}, if a solution
$W$ is defined for $s\le 0$ and satisfies

\[
    \int_{-\infty}^0 e^{ s}\|W(s)\|_{H^3}^2\,ds<\infty,
\]
then $W(0)\in\mathcal M$. Every bounded backward trajectory satisfies
this condition, since
\[
    \int_{-\infty}^0 e^{s}\|W(s)\|_{H^3}^2\,ds
    \le \sup_{s\le 0}\|W(s)\|_{H^3}^2 < +\infty .
\]
Let $W_*$ be an equilibrium with $\|W_*\|_{H^3}<R$ and choose its local
unstable manifold small enough to lie in $\{\|W\|_{H^3}<R\}$. The constant trajectory at $W_*$
is bounded, as is the backward trajectory of each point on the local
unstable manifold, since it converges to $W_*$ as $s\to-\infty$.
Thus $\mathcal M$ contains $W_*$ and its local unstable manifold.

\smallskip
\noindent\textbf{Step 2.} \textit{Equilibria and energy on the invariant manifold $\mathcal{M}$.}

To apply Lemma~\ref{lem:log-escape}, we first construct a compact forward invariant
set $K$ containing a neighborhood of the origin.
Choose $\rho>0$ sufficiently small that $\Gamma(B_\rho(0))\Subset \mathcal{B}_*$
and set
\[
    K:=\overline{\bigcup_{s\ge 0}\Phi_s(B_\rho(0))}.
\]
By the uniform $H^3$ bound and the identity $\Phi_s(a)=P_N\Gamma(\Phi_s(a))$,
the union defining $K$ is bounded in $\R^N$. Hence $K$ is compact, and the
semigroup property gives $\Phi_s(K)\subseteq K$ for every $s\ge 0$.
Moreover, by continuity of $\Gamma$,
\[
    \sup_{a\in K}\|\Gamma(a)\|_{H^3}\le C_0 <R.
\]
In particular, the cutoff $\chi$ is identically one in a neighborhood of $\Gamma(K)$.

Let $a_*\in K$ be an equilibrium of $\Phi_s$. Then $W_*=\Gamma(a_*)$
is an equilibrium of the original equation~\eqref{eq: flow W with data w}.
By the choice of parameters, there are only finitely many such equilibria,
all nondegenerate in the odd class.
Since the local unstable manifold at $W_*$ is contained in $\mathcal M$,
the unstable dimension of $a_*$ in the reduced flow equals that of $W_*$
in the odd class. Thus $a_*$ is a sink if and only if $W_*$
is stable in the odd class. For every such sink, Lemma~\ref{lem: stable small energy}
therefore gives $F_{\eta,r}(W_*)<e$ for $\eta$ sufficiently small.

Set $E:=F_{\eta,r}\circ\Gamma$, $J_a:= \nabla\Gamma(a)$ and $G_a:=J_a^*J_a$,
where the adjoint is taken with respect to the $L^2$ inner product.
Since $P_N\Gamma(a)=a$, we have $P_NJ_a=I$ and hence $G_a\ge I$.
For $a$ in a neighborhood of $K$ the cutoff $\chi$ is inactive at $\Gamma(a)$.
By invariance of the graph, the $L^2$ gradient of $F_{\eta,r}$ at
$\Gamma(a)$ is $-J_aX(a)$. Thus, for every $v\in\R^N$,
\begin{equation*}
     \nabla E(a)[v]=-\langle J_aX(a),J_av\rangle_{L^2}.
\end{equation*}
In particular, $\nabla E(a)=-G_aX(a)$ and
\begin{equation*}
     \nabla E(a)[X(a)]=-\|J_aX(a)\|_{L^2}^2\le -|X(a)|^2.
\end{equation*}

We claim that $\nabla^2 E(q)$ is invertible at every equilibrium \(q\in K\). Indeed, let $q\in K$ be an equilibrium. Since $X(q)=0$, continuity of
$a\mapsto G_a$ gives
\begin{align*}
    \nabla E(q+h) & = -G_{q+h} X(q+h) \\ & = - \big(G_q + o(1)\big) \big (\nabla X(q)h+o(|h|) \big)= -G_q  \nabla X(q)h+o(|h|).
\end{align*}
Hence, since also $\nabla E(q) = - G_q X(q)=0$, we have $ \nabla^2E(q)=-G_q  \nabla X(q)$. Thus, it suffices to show that $\ker(\nabla X (q))=0$. Along a finite-dimensional trajectory $\partial_s a =X(a)$, the function $W= \Gamma(a)$ solves the original equation $\partial_s W  = \mathcal{S}(W, r ,\eta) $, where we are using the notation \eqref{eq: mathcal S def}. Thus, by the chain rule, 
\begin{equation*}
    \mathcal{S}(\Gamma(a), r ,\eta) = \nabla \Gamma(a) \partial_s a = J_a X(a) . 
\end{equation*}
Linearising this identity at $q$ in the direction $v \in \R^N$ gives $L_{\Gamma(q)}[J_q v ] = J_q \nabla X(q) v $ in $H^{-1}(\T)$, where we have used that $X(q)=0$ and that $a\mapsto J_a$ is continuous. If $v \in \ker(\nabla X (q))$, then $J_q v$ is smooth and nondegeneracy in the odd class implies $J_q v=0$, and $P_N J_q =I $ gives $v=P_N J_q v =0$, proving the claim. 

Thus $ \nabla^2E(q)$ is invertible.
In particular, every local minimum of $E$ in $K$ is a sink and has
energy less than $e$, and we can therefore apply Lemma~\ref{lem:log-escape}.

\smallskip
\noindent\textbf{Step 3.} \textit{Choice of the initial datum.}

It remains to control the $C^k$ norm of the initial datum. Let
$\mathcal S_s$ denote the solution operator of \eqref{eq: flow W with data w}.
Since $\mathcal S_s0=0$, the continuous dependence estimate in
\cite[Section~6.3]{LLMP04} gives
\[
    \sup_{0\le s\le1}\|\mathcal S_s h\|_{H^3}\le C\|h\|_{H^3}
\]
for $h$ sufficiently small in $H^3$. For $m\ge3$, the nonlinearity is
Lipschitz on bounded sets from $H^m$ to $H^{m-2}$, and the biharmonic
semigroup maps $H^{m-2}$ to $H^{m+1}$ with norm bounded by $Cs^{-3/4}$
for $0<s\le1$. Since this bound is integrable, Duhamel's formula gives
one further derivative on each smaller positive-time interval. Iterating
and using Sobolev embedding, we obtain
\begin{equation}\label{eq: estimate H^3 to C^k flow}
    \|\mathcal S_1 h\|_{C^k}\le A_k\|h\|_{H^3}.
\end{equation}

Since $\Gamma$ and $\Phi_{-1}$ are Lipschitz and fix zero, $\|\Gamma(\Phi_{-1}(a))\|_{H^3}\le C|a|$. In particular, we have $\Gamma(\Phi_{-1}(a))\in \mathcal{B}_*$ for $a$ sufficiently close to zero. The solution of the original equation starting from
$\Gamma(\Phi_{-1}(a))$ stays on $\mathcal M$ and has coordinates $\Phi_s(\Phi_{-1}(a))$ at time $s$.
Thus at time $1$ we have
\begin{equation*}
    \mathcal S_1(\Gamma(\Phi_{-1}(a)))=\Gamma(\Phi_1(\Phi_{-1}(a)))=\Gamma(a).
\end{equation*}
By regularity at positive times, $\Gamma(a)\in C^\infty_{\rm odd}(\T)$.
Applying \eqref{eq: estimate H^3 to C^k flow} gives
\begin{equation*}
    \|\Gamma(a)\|_{C^k}
    \le A_k\|\Gamma(\Phi_{-1}(a))\|_{H^3}
    \le C_{\Gamma,k}|a|.
\end{equation*}

Finally, fix $\mu>0$ sufficiently small and apply
Lemma~\ref{lem:log-escape} with $\rho_\mu:=\mu/(2C_{\Gamma,k})$. Set
$w_\mu:=\Gamma(z_{\rho_\mu})$ and $T_\mu:=T_{\rho_\mu}$. Since
$|z_{\rho_\mu}|<\rho_\mu$, we have $\|w_\mu\|_{C^k} <\mu$.
Moreover, the trajectory starting from $z_{\rho_\mu}$ stays in $K$,
so the cutoff is inactive along its flow $W(s)=\mathcal S_s w_\mu$. Thus
\begin{equation*}
    F_{\eta,r}(W(T_\mu))
    =E\bigl(\Phi_{T_\mu}(z_{\rho_\mu})\bigr)<e.
\end{equation*}
Since $T_\mu\le C|\log\rho_\mu|\le C_\circ|\log\mu|$ for $\mu$
sufficiently small, this concludes the proof.
\end{proof}

\subsubsection{Estimating the gluing errors and completion of the proof of $(i)$}\label{sbs: gluing errors and final}

We are now in a position to complete the proof of Proposition \ref{prop: prop: anomalous dissipation tau ep} by showing that
\begin{equation}\label{eq: final energy bound for real flow}
    E_\ep(S^{\ep}(t) g) < 10 \kappa , 
\end{equation}
for $\ep=\eta \delta^2$ and $t=t_\delta$, for $\delta$ sufficiently small. We do this by transferring the bounds obtained from the ansatz $V$ to the true solution $u$.

Recall that $J \Subset (1,2)$ is fixed so that \eqref{eq: fixed J property} holds. Choose $r\in J$ and $\eta>0$ for which
Proposition~\ref{prop: existence perturbation small energy flow} applies, and apply it with $e=\kappa$.
Let $C_\circ=C_\circ(\kappa,k,r,\eta)>0$ be the constant given by the proposition
and set $\Lambda:=kC_\circ+1$.
For every sufficiently small $\delta\in(0,1)$, applying the proposition
with $\mu=\delta^k$ gives an initial datum $w:=w_{\delta^k}$ and a time
$T_{\delta^k}$ such that
\[
    \|w\|_{C^k}<\delta^k,
    \qquad
    T_{\delta^k}\le kC_\circ|\log\delta|<\Lambda|\log\delta|.
\]
Let $W$ solve \eqref{eq: flow W with data w} with initial datum $w$. The proposition gives $F_{\eta,r}(W(T_{\delta^k}))< \kappa $.
Since the energy is nonincreasing, we obtain
\[
    F_{\eta,r}\bigl(W(\Lambda|\log\delta|)\bigr)
    \le F_{\eta,r}\bigl(W(T_{\delta^k})\bigr)< \kappa .
\]

Since $|\T\setminus(I_+\cup I_-)|=4\kappa$, we can choose
the cutoffs $\chi_\pm$, the intervals
$K_\pm\Subset\operatorname{int}\{\chi_\pm=1\}$, and a smooth cutoff $\theta$, all independently of $\delta$,
so that

\begin{equation*}
    0\le\theta\le1,\qquad
    \theta=1 \text{ on }\T\setminus(K_+\cup K_-),\qquad
    \int_\T\theta\,dx\le5\kappa.
\end{equation*}
Define the localized energy
\begin{equation*}
      E_{\ep, \theta}(v) := \int_{\T} \biggl[\frac{\ep}{2}|v_{xx}|^2+\phi(v_x)\biggr] \theta dx . 
\end{equation*}
Since $|g'|\le 2$, $\phi(2)=\tfrac12\log 5<1$, and $g$ is bounded uniformly in $C^2$ as $\delta \downarrow 0$, we have
\begin{equation*}
      E_{\ep}(g) \le M_0, \qquad E_{\ep,\theta}(g) \le \int_\T \theta\,dx + C\ep \le 5\kappa + C\ep .
\end{equation*}

Moreover, we claim that 
\begin{equation}\label{eq: dissipation weight}
    E_{\ep,\theta}(u(t))
    \le E_{\ep,\theta}(g)
    +C\bigl(\sqrt t+\ep^{1/4}t^{1/4}\bigr),
    \qquad 0<t\le1.
\end{equation}
Indeed, the energy identity \eqref{eq: energy diss} gives
\[
    \sup_{s\ge0}\ep \|u_{xx}(s)\|_{L^2}^2
    \le 2M_0,
    \qquad
    \int_0^t\|u_s(s)\|_{L^2}^2\,ds\le M_0.
\]
Testing the equation with $\ep u_{xx}$ and using the boundedness
of $\phi''$, we obtain
\[
    \ep^2\|u_{xxx}\|_{L^2}^2
    =\ep\int_\T u_tu_{xx}\,dx
     -\ep\int_\T\phi''(u_x)u_{xx}^2\,dx
    \le C\bigl(\sqrt{\ep}\,\|u_t\|_{L^2}+1\bigr).
\]
Hence, by Cauchy--Schwarz,
\[
    \ep^2\int_0^t\|u_{xxx}(s)\|_{L^2}^2\,ds
    \le C\bigl(\sqrt{\ep t}+t\bigr).
\]
On the other hand, differentiating the localized energy and
integrating by parts gives
\[
    \frac{d}{dt}E_{\ep,\theta}(u)
    =-\int_\T\theta u_t^2\,dx
     -\int_\T\theta'\phi'(u_x)u_t\,dx
     +\ep\int_\T
       (2\theta'u_{xxx}+\theta''u_{xx})u_t\,dx.
\]
Since $\theta\ge0$ and $\phi'$ is bounded, integration in time
and Cauchy--Schwarz yield
\begin{align*}
    E_{\ep,\theta}(u(t))-E_{\ep,\theta}(g)
     \le C\bigl[
        \sqrt t+(\sqrt{\ep t}+t)^{1/2}
        +\sqrt{\ep t}
    \bigr] 
     \le C\bigl(\sqrt t+\ep^{1/4}t^{1/4}\bigr),
\end{align*}
which proves \eqref{eq: dissipation weight}.

Let $t_\delta$ be the time given by Lemma~\ref{lem: interior comparison} with our
choice of $\Lambda$. Since $\ep=\eta\delta^2\to0$ and $t_\delta<2\Lambda\delta^2|\log\delta|\to0$,
\eqref{eq: dissipation weight} gives $E_{\ep,\theta}(u(t_\delta))\le 5\kappa+o_\delta(1)$.
Since $1-\theta$ vanishes outside $K_+\cup K_-$,
Corollary~\ref{cor: small enerhy Kpm} gives $E_{\ep,1-\theta}(u(t_\delta))\le 2\kappa+o_\delta(1)$.
Consequently, for small $\delta$,
\begin{equation*}
    E_\ep(u(t_\delta))
    =E_{\ep,\theta}(u(t_\delta))
     +E_{\ep,1-\theta}(u(t_\delta))
    \le 7\kappa+o_\delta(1)<10\kappa .
\end{equation*}
Taking $\delta$ sufficiently small also ensures
$\ep<\ep_0$, $t_\delta<\tau$, and $\|g-f\|_{C^k}<\tau$.
This proves \eqref{eq: final energy bound for real flow}
and concludes the proof.

\subsection{Proof of $(ii)$: discontinuous dependence for fixed initial data}\label{sbs: counterex fixed data}

To prove $(ii)$ we repeat the construction of $(i)$ at smaller and smaller scales on the same datum. At each step we choose the perturbation small enough that all earlier energy bounds still hold at the same values of \(\varepsilon\) and \(t\). 

\begin{prop}[Proposition~\ref{prop: existence perturbation small energy flow} with prescribed support]\label{prop:cell-support}
Fix $e>0$, an integer $k\ge2$, and an open interval $U\subset\T$ symmetric about zero.
For every $r,\eta$ as in Proposition~\ref{prop: nondeg for a.e. r eta} with $\eta$ sufficiently small, there exists $C_\circ=C_\circ(e,k,r,\eta,U)>0$ such that, for every sufficiently small $\mu>0$, there exist an odd initial datum $w_\mu\in C^\infty_{\rm odd}(\T)$ and a time $T_\mu\le C_\circ|\log\mu|$ such that
\[
    \supp(w_\mu)\subset U,\qquad \|w_\mu\|_{C^k(\T)}<\mu,\qquad F_{\eta,r}\bigl(W(T_\mu)\bigr)<e,
\]
where $W$ is the solution to \eqref{eq: flow W with data w} starting from $w_\mu$.
\end{prop}

\begin{proof} Step~1 of the proof of Proposition~\ref{prop: existence perturbation small energy flow} gives the graph $\Gamma$ with $P_N\Gamma(z)=z$ giving the invariant manifold for the evolution. As in Step~2, the energy $F_{\eta,r}\circ\Gamma$ decreases strictly away from its critical points in $K$. These are nondegenerate, and for $\eta$ sufficiently small (independently of $U$ and $k$) every local minimum has energy below $e/2$.

We modify Step~3, that is the choice of initial datum, as follows. For $z \in \R^N$ sufficiently close to zero, we seek a datum supported in $U$ whose solution stays close to the one from $\Gamma(z)$. Write $P=P_N$, $P^\perp=I-P$, $X=H^3_{\rm odd}(\T)$ and $Y=H^1_{\rm odd}(\T)$. We use the cutoff equation from Step~1 in the form
\begin{equation}\label{eq: flow W in sec 5.5}
    W_s+AW= \mathcal{N}_R(W),\qquad A=\eta\partial_y^4 .
\end{equation}
The nonlinearity $\mathcal{N}_R \in C^\infty(X; Y)$ is globally Lipschitz, and
agrees with $\mathcal{N}$ on $\{\|W\|_{X}<R\}$. 

Write $A_P$ and $A_{P^\perp}$ for the restrictions of $A$ to $PX$ and $P^\perp X$.
The eigenvalues of $A$ are $\lambda_j=\eta(2\pi j)^4$ in increasing order.
Set $\gamma=\lambda_{N+1}-\lambda_N$ and $\alpha=(\lambda_N+\lambda_{N+1})/2$.
Fix $z$ and $\xi\in P^\perp X$, and let $W_z$ be the solution to \eqref{eq: flow W in sec 5.5}
with $W_z(0)=\Gamma(z)$. We seek a second solution $W_z+v$ with $P^\perp v(0)=\xi$
and $v$ in the Banach space
\[
   \mathcal{X}_\alpha =\bigl\{v\in C([0,\infty);X)\,\big|\,
    \|v\|_\alpha:=\sup_{s\ge0}e^{\alpha s}\|v(s)\|_X<\infty\bigr\}.
\]

\smallskip
\noindent\textbf{Step 1.} \textit{Setting the problem as a fixed-point.}

Subtracting the equations for $W_z+v$ and $W_z$ gives
\begin{equation}\label{eq: difference equation v}
    v_s+Av= f_z(s,v),\qquad
   f_z(s,v):= \mathcal{N}_R(W_z(s)+v(s))-\mathcal{N}_R(W_z(s)).
\end{equation}
Fix $u\in  \mathcal{X}_\alpha $, we claim that there exists a unique $ w = \mathcal T_{z,\xi}u \in \mathcal{X}_\alpha$ solution to
\[
    w_s+Aw=f_z(s,u(s)),\qquad P^\perp w(0)=\xi,\qquad w\in  \mathcal{X}_\alpha .
\]

Write $L=\operatorname{Lip}(\mathcal{N}_R)$. For $v,w\in \mathcal{X}_\alpha$, we have 
\begin{equation}\label{eq: Lip bound on f_z}
    \|f_z(\tau,v(\tau))- f_z(\tau,w(\tau))\|_Y
    \le L e^{-\alpha\tau}\|v-w\|_\alpha .
\end{equation}
Moreover, for $t>0$, the Fourier multipliers satisfy the bounds
\begin{equation}\label{eq: Fourier mult bounds}
\begin{aligned}
    \|e^{tA_P}P\|_{Y\to X}&\le C N^2 e^{\lambda_Nt},\\
    \|e^{-tA_{P^\perp}}P^\perp\|_{Y\to X}
    &\le C_\eta (N^2+t^{-1/2})e^{-\lambda_{N+1}t}.
\end{aligned}
\end{equation}
Note that $f_z(\tau,0)=0$, so \eqref{eq: Lip bound on f_z} gives $\|f_z(\tau,u(\tau))\|_Y\le L e^{-\alpha\tau}\|u\|_\alpha$; with the bounds on the Fourier multipliers \eqref{eq: Fourier mult bounds}, this ensures that the integrals below converge in $\mathcal X_\alpha$. On $P^\perp X$, by Duhamel’s formula
\begin{equation}\label{eq: Duhamel P perp}
P^\perp w(s)
    =e^{-sA_{P^\perp}}\xi+ \int_0^s e^{-(s-\tau)A_{P^\perp}}P^\perp f_z(\tau, u(\tau))\,d\tau . 
\end{equation}
On the other hand, on $PX$, Duhamel’s formula gives
\begin{equation}\label{eq: Duhamel P}
P w(s)
    =e^{-sA_{P}} P w(0) + \int_0^s e^{-(s-\tau)A_{P}}P f_z(\tau, u(\tau)) \,d\tau,
\end{equation}
but $Pw(0)$ is at the moment unknown. We claim that $Pw(0)$ is actually determined by this formula and the fact that $w \in \mathcal{X}_\alpha$. Indeed, applying $e^{sA_P}$ to this formula gives
\[	 e^{sA_P} P w(s)
    = P w(0) + \int_0^s e^{\tau A_{P}}P f_z(\tau, u(\tau)) \,d\tau . 
\]
Letting $s\to +\infty$, the left-hand side tends to zero in $X$ since 
\begin{equation*}
    \| e^{sA_P} P w(s) \|_X \le e^{s\lambda_N} \|P w(s)\|_X \le e^{-s (\alpha-\lambda_N)} \|w\|_\alpha \to 0 , 
\end{equation*}
as $\|w(s)\|_X =O(e^{-\alpha s})$ and $\alpha >\lambda_N$. Thus
\[	
     P w(0) = - \int_0^\infty e^{\tau A_{P}}P f_z(\tau, u(\tau)) \,d\tau , 
\]
and plugging this formula in \eqref{eq: Duhamel P} yields
\begin{equation}\label{eq: Duhamel P no initial data}
P w(s)
    =- \int_s^\infty e^{(\tau-s)A_{P}}P f_z(\tau, u(\tau)) \,d\tau . 
\end{equation}
Equations \eqref{eq: Duhamel P perp} and \eqref{eq: Duhamel P no initial data} uniquely determine $ w = \mathcal T_{z,\xi}u \in \mathcal{X}_\alpha$ in terms of $u$ as desired. Note that, if we find a fixed-point $v \in \mathcal{X}_\alpha$ such that $ v = \mathcal T_{z,\xi}v $, then this $v$ solves \eqref{eq: difference equation v}.

\smallskip
\noindent\textbf{Step 2.} \textit{$\mathcal T_{z,\xi}$ is a contraction on $\mathcal{X}_\alpha$.}

Since, by \eqref{eq: Duhamel P perp} and \eqref{eq: Duhamel P no initial data}, $ \mathcal T_{z,\xi} v - \mathcal T_{z,\xi} w $ can be expressed as 
\begin{align*}
     \int_0^s e^{-(s-\tau)A_{P^\perp}}P^\perp \bigl[ f_z(\tau, v(\tau)) - f_z(\tau, w(\tau)) \bigr] d\tau  -  \int_s^\infty e^{(\tau-s)A_{P}}P \bigl[ f_z(\tau, v(\tau)) - f_z(\tau, w(\tau)) \bigr] d\tau , 
\end{align*}
by the bounds \eqref{eq: Lip bound on f_z} and \eqref{eq: Fourier mult bounds} above we get
\begin{align*}
    &  \|\mathcal  T_{z,\xi}  v(s)  -\mathcal T_{z,\xi}w (s) \|_X \\ & \le  C_\eta L\|v-w\|_\alpha \left[ \int_0^s  \Big(N^2+ \tfrac{1}{\sqrt{s-\tau}}  \Big )e^{-\lambda_{N+1}(s-\tau) -\alpha \tau }  d\tau + \int_s^\infty  N^2 e^{\lambda_{N}(\tau-s) -\alpha \tau} d\tau  \right] \\ & =  C_\eta L \|v-w\|_\alpha e^{-\alpha s } \left[ \int_0^s  \Big(N^2+\tfrac{1}{\sqrt{s-\tau}} \Big )e^{-\gamma(s-\tau)/2} d\tau + \int_s^\infty   N^2 e^{-\gamma(\tau-s)/2} d\tau  \right] , 
\end{align*}
since $\lambda_{N+1}-\alpha=\alpha-\lambda_N=\gamma/2$. Thus
\[
\begin{aligned}
    \|\mathcal T_{z,\xi}v-\mathcal T_{z,\xi}w\|_\alpha
    &\le C_\eta L\|v-w\|_\alpha
        \int_0^\infty (N^2+t^{-1/2})e^{-\gamma t/2}\,dt\\
    &\le C_\eta L\left(\frac{N^2}{\gamma}+\gamma^{-1/2}\right) \|v-w\|_\alpha . 
\end{aligned}
\]
Since $\gamma \sim 64\eta \pi^4 N^3$, we may take $N$
in Step~1 large enough to make $\mathcal T_{z,\xi} : \mathcal{X}_\alpha \to \mathcal{X}_\alpha $ a contraction of Lipschitz constant $\le 1/2$, independently of $z,\xi,U$ and $k$.

\smallskip
\noindent\textbf{Step 3.} \textit{Obtain the correction $ \ell_z(\xi) \in PX$ from the fixed point.}

Banach's fixed-point theorem on $\mathcal T_{z,\xi}$ then gives a unique $v=v_{z,\xi}\in \mathcal{X}_\alpha$ solution to equation \eqref{eq: difference equation v}, with $P^\perp v_{z,\xi}(0)= \xi$ and 
\[
    \ell_z(\xi):=Pv_{z,\xi}(0)
    =-\int_0^\infty e^{\tau A_P}P f_z(\tau,v_{z,\xi}(\tau))\,d\tau
     \in PX .
\]
Adding it to the equation for $W_z$ shows that $W_z+v_{z,\xi}$ solves the original equation \eqref{eq: flow W in sec 5.5} from initial data $\Gamma(z)+\xi+\ell_z(\xi)$.
Any correction producing a difference in $\mathcal{X}_\alpha$ gives a fixed point of
the same map, so uniqueness of the fixed point gives uniqueness of the correction.

For fixed $z$, changing $\xi$ to $\xi'$ changes only the term $e^{-sA_{P^\perp}}\xi$
in \eqref{eq: Duhamel P perp}. Write $v=v_{z,\xi}$ and $v'=v_{z,\xi'}$. By the fixed-point identities and the triangle inequality,
\[
\begin{aligned}
    \|v-v'\|_\alpha
    \le \|\mathcal T_{z,\xi}v-\mathcal T_{z,\xi}v'\|_\alpha
       +\|\mathcal T_{z,\xi}v'-\mathcal T_{z,\xi'}v'\|_\alpha \le \frac12\|v-v'\|_\alpha+\|\xi-\xi'\|_X ,
\end{aligned}
\]
where we have used Step~2 and $e^{\alpha s}\|e^{-sA_{P^\perp}}(\xi-\xi')\|_X\le e^{-(\lambda_{N+1}-\alpha)s}\|\xi-\xi'\|_X$ for $s\ge0$. Rearranging gives
\[
   \|v_{z,\xi}-v_{z,\xi'}\|_\alpha\le 2 \|\xi-\xi'\|_X .
\]

Evaluation at $s=0$ and projection onto $PX$ give
$\|\ell_z(\xi)-\ell_z(\xi')\|_X\le 2\|\xi-\xi'\|_X$. In particular $\ell_z: P^\perp X \to PX$ is Lipschitz. Taking $\xi'=0$ and using $v_{z,0}=0$ also gives the tracking estimate
\begin{equation}\label{eq: tracking est}
    \|v(s)\|_{H^3}\le 2e^{-\alpha s}\|\xi\|_{H^3},\qquad s\ge0 .
\end{equation}

\smallskip
\noindent\textbf{Step 4.} \textit{$\ell_z(\xi)=o(\|\xi\|_X)$ as $(z,\xi)\to(0,0)$.}

Suppose by contradiction that there are $(z_n,\xi_n)\to(0,0)$ and
$\varepsilon>0$ such that 
\[
    a_n:=\frac{\ell_{z_n}(\xi_n)}{\|\xi_n\|_X},
    \qquad \|a_n\|_X\ge\varepsilon .
\]
By \eqref{eq: tracking est} at $s=0$, $\|a_n\|_X\le 2$. Since $PX$ is finite-dimensional, we may
pass to a subsequence such that $a_n\to a$ in $PX$, with $\|a\|_X\ge\varepsilon$.

Fix $T>0$ and let $S_T$ denote the time-$T$ solution map of
\eqref{eq: flow W in sec 5.5}. By \cite[Theorem~5.2.1]{PrussSimonett2016}, $S_T$ is $C^1$ near zero
in $H^3_{\rm odd}(\T)$, and its derivative at zero is the time-$T$
solution operator of the linearised equation. Since $D\mathcal{N}_R(0)[p]=\phi''(r)p_{yy}$, we obtain
$DS_T(0)=e^{-TB}$, where $B=A-\phi''(r)\partial_y^2$. Since $\Gamma$ is $C^1$ and $\Gamma(0)=0$, we have $\Gamma(z_n)\to 0$. Thus the mean-value formula gives
\[
    v_n(T):=S_T(\Gamma(z_n)+ \xi_n + \ell_{z_n}(\xi_n))-S_T(\Gamma(z_n))=e^{-TB}(\xi_n + \ell_{z_n}(\xi_n))+o(\|\xi_n\|_X).
\]
Since $e^{-TB}$ preserves each Fourier mode and $P\xi_n=0$, it follows that
\[
    \frac{Pv_n(T)}{\|\xi_n\|_X}=e^{-TB}a_n+o(1) \to  e^{-TB}a
    \qquad\text{in }X.
\]
The tracking estimate \eqref{eq: tracking est} therefore gives
$\|e^{-TB}a\|_X\le 2e^{-\alpha T}$ for every $T>0$.

On the first $N$ Fourier modes the eigenvalues of $B$ are
$\lambda_j+\phi''(r)(2\pi j)^2\le\lambda_N$, since $\phi''(r)<0$ as $r>1$.
As $a\in PX$, we obtain
\[
    e^{-\lambda_N T}\|a\|_X\le\|e^{-TB}a\|_X\le 2e^{-\alpha T}.
\]
Since $\alpha>\lambda_N$, letting $T\to\infty$ gives $a=0$,
contradicting $\|a\|_X\ge\varepsilon$.

\smallskip
\noindent\textbf{Step 5.} \textit{Adjusting the initial datum $\Gamma(z)$ to have compact support in $U$.}

Now, for every $z$ near the origin, we seek an initial datum supported in $U$
whose solution stays exponentially close to the solution starting from
$\Gamma(z)$. To impose the support condition, we multiply a linear
combination of the first $N$ Fourier modes by a cutoff, which will introduce high Fourier modes that we estimate as the $\xi$ of the previous steps. 

Choose a nonzero even cutoff $0\le\chi\in C^\infty_c(U)$ and set $H_\chi(a)=\chi\sum_{i=1}^N a_i e_i$. If we want $H_\chi(a)$ to be one of the initial data that the construction in previous steps gives, so that the solution starting from $H_\chi(a)$ stays
exponentially close to the one starting from $\Gamma(z)$, it must have
the form
\begin{equation}\label{eq: possible H(a) equation}
    H_\chi(a) = \Gamma(z) +\xi +\ell_z(\xi) , \qquad \xi \in P^\perp X . 
\end{equation}
Projecting this equation on $PX$ and $P^\perp X$ gives
\begin{equation*}
    P H_\chi(a) = z+\ell_z(\xi), \qquad \xi=P^\perp (H_{\chi}(a)-\Gamma(z)) , 
\end{equation*}
and substituting the second equation in the first yields
\begin{equation*}
    P H_\chi(a) = z+\ell_z \bigl(P^\perp (H_{\chi}(a)-\Gamma(z)) \bigr) . 
\end{equation*}
In our sine basis of $PX$, the $i$-th coefficient on the left is 
\begin{equation*}
    \langle H_\chi(a), e_i \rangle_{L^2(\T)} = \sum_{j=1}^N a_j \int_\T\chi e_i e_j \, dx = (Ga)_i, \qquad G_{ij} :=\int_\T\chi e_i e_j \, dx . 
\end{equation*}
For $a \in \R^N$, $ \langle G a, a \rangle=\int_\T\chi\bigl|\sum_{j=1}^N a_j e_j\bigr|^2\,dx$ can vanish only if the sine polynomial $\sum_{j=1}^N a_j e_j$ vanishes on $\chi>0$. By analyticity it then vanishes identically, so all $a_j$ are zero and $G$ is positive definite. Hence, \eqref{eq: possible H(a) equation} is equivalent to
\begin{equation*}
    a = G^{-1} \big( z+ \ell_z\bigl(P^\perp (H_\chi(a)-\Gamma(z))\bigr) \big) . 
\end{equation*}
By Step 4, $\ell_z(\xi)=o(\|\xi\|_X)$. Moreover, since $H_\chi$ is linear and $\Gamma$ is $C^1$ with $\Gamma(0)=0$, we have $\|P^\perp(H_\chi(a)-\Gamma(z))\|_{X} =  O(|a| + |z|)$. On the closed ball $|a|\le 2\|G^{-1}\||z|$, this is $O(|z|)$, hence $\ell_z\bigl(P^\perp (H_\chi(a)-\Gamma(z) ) \bigr) = o(|z|)$. Therefore, the continuous map

\[
    a \mapsto G^{-1} \big( z+\ell_z\bigl(P^\perp(H_\chi(a)-\Gamma(z))\bigr) \big) 
\]
maps this ball into itself, for $|z|$ sufficiently small. Brouwer's fixed-point theorem gives a fixed point $a_z \in \R^N$ with $|a_z|\le 2\|G^{-1}\||z|$, which solves \eqref{eq: possible H(a) equation} and satisfies 
\begin{equation}\label{eq: bounds H_chi}
    \|H_\chi(a_z)\|_{C^k}\le C_{U,k}|z|,
    \qquad
    \|H_\chi(a_z)\|_{H^3}\le C_U|z|.
\end{equation}

\smallskip
\noindent\textbf{Step 6.} \textit{Conclusion.}

Finally, applying Lemma~\ref{lem:log-escape} to the finite-dimensional flow with radius $\rho=\mu/(2C_{U,k})$ gives $z_\mu \in B_\rho(0) \subset \R^N$ and a time $T_\mu\le C_\circ|\log\mu|$ such that the corresponding solution $W_{z_\mu}(s)=\Gamma(\Phi_s(z_\mu))$ of \eqref{eq: flow W with data w} starts from $\Gamma(z_\mu)\in\mathcal M$ and satisfies $F_{\eta,r}(W_{z_\mu}(T_\mu))<e/2$.

For this $z_\mu$, take the fixed point $a_{z_\mu}$ found above and define $w_\mu=H_\chi(a_{z_\mu})$, and let $W$ solve our equation \eqref{eq: flow W in sec 5.5} with initial datum $w_\mu$. Then, by \eqref{eq: bounds H_chi}, $\|w_\mu\|_{C^k}\le C_{U,k}|z_\mu|<\mu/2$ and $\|w_\mu\|_{H^3}\le C_{U}|z_\mu|<1$ for sufficiently small $\mu$. The cutoff flow with nonlinearity $\mathcal{N}_R$ and original flows therefore coincide for this datum by Step 1 of the proof of Proposition \ref{prop: existence perturbation small energy flow}.

By the choice of $a_{z_\mu}$, the tracking estimate \eqref{eq: tracking est} for $v=W-W_{z_\mu}$ applied with $\xi=P^\perp(w_\mu-\Gamma(z_\mu))$ gives
\[
    \|W(T_\mu)-W_{z_\mu}(T_\mu)\|_{H^3}\le 2e^{-\alpha T_\mu} \|\xi\|_{H^3} \le 2 \|\xi\|_{H^3} \le  C|z_\mu|\le C\mu.
\]
Since $F_{\eta,r}$ is Lipschitz on bounded sets of $H^3$, it follows that 
\begin{equation*}
    F_{\eta,r}(W(T_\mu))\le F_{\eta,r}(W_{z_\mu}(T_\mu))+O(\mu)<e , 
\end{equation*}
for sufficiently small $\mu$.
\end{proof}

We can now give the version of Proposition~\ref{prop: anomalous dissipation} needed to repeat the construction on a datum which has already been perturbed.

\begin{prop}[Proposition \ref{prop: prop: anomalous dissipation tau ep} with prescribed support]\label{prop:localized-dissipation}
Fix $\tau,\ep_0>0$, an integer $k\ge2$, and a symmetric open interval $U\subset\T$ about zero. Let $r,\eta$ be as in Proposition~\ref{prop:cell-support} with $e=\kappa$, and let $g\in C^\infty(\T)$ have zero mean, with $\|g_x\|_{L^\infty}<2$ and $g_x=\pm r$ on $I_\pm\setminus D$, where $D$ is closed and $|D|<\kappa$.
Then, for every sufficiently small $\ep\in(0,\ep_0)$, there exist $\widetilde g\in C^\infty(\T)$ and $t\in(0,\tau)$ such that
\[
    \|\widetilde g-g\|_{C^k(\T)}<\tau,\qquad
    \int_\T\widetilde g\,dx=0,\qquad
    E_\ep(S^\ep(t)\widetilde g)<10\kappa.
\]
Moreover, setting $\delta =\sqrt{\ep/\eta}$, the support of $\partial_x(\widetilde g-g)$ is contained in the periodic copies of $\delta \overline U$ in $[0,1]$ and has measure at most $(1+\delta)| U|$.
\end{prop}

\begin{proof}
We follow the proof of Proposition~\ref{prop: prop: anomalous dissipation tau ep}, with $rf$ replaced by $g$, and only point out the differences. It suffices to argue for $\delta$ sufficiently small.

Since $|\T\setminus(I_+\cup I_-)|=4\kappa$ and $|D|<\kappa$, we can choose finite unions of compact intervals $K_\pm\subset I_\pm\setminus D$ covering all but a set of measure less than $6\kappa$, and cutoffs $\chi_\pm\in C^\infty_c(I_\pm\setminus D)$ equal to one near $K_\pm$, all independent of $\delta$. Applying Proposition~\ref{prop:cell-support} with $e=\kappa$ and $\mu=\delta^k$ gives an initial datum $w=w_{\delta^k}$ with 
\begin{equation}
    \supp(w)\subset U,\qquad \|w \|_{C^k}< \delta^k ,\qquad F_{\eta,r}\bigl(W(T_{\delta^k})\bigr)< \kappa . 
\end{equation}
As in \eqref{eq: g def in terms of w}, we set
\[
    \widetilde g(x):=g(x)+\delta(\chi_+(x)-\chi_-(x)) w\biggl(\frac{x}{\delta}\biggr)-m,
\]
where the constant $m$ ensures that $\widetilde g$ has zero average. The same computation as after \eqref{eq: g def in terms of w} gives $\|\widetilde g-g\|_{C^k}\le C_k \delta $; in particular $\|\widetilde g_x\|_{L^\infty}<2$ for $\delta$ small. Moreover, $\partial_x(\widetilde g-g)$ vanishes outside the $\delta$-periodic set $\bigcup_{j\in\Z}(\delta j+\delta\overline U)$, which meets every interval of length $\delta$ in a set of measure at most $\delta|U|$. Covering $[0,1)$ by $\lfloor1/\delta\rfloor+1$ such intervals, the support of $\partial_x(\widetilde g-g)$ has measure at most $(1+\delta)|U|$.

Let $C_\circ$ be the constant in Proposition~\ref{prop:cell-support} and set $\Lambda:=kC_\circ+1$. Since $T_{\delta^k}\le kC_\circ|\log(\delta)|<\Lambda|\log (\delta)|$, the monotonicity of the energy gives $F_{\eta,r}(W(\Lambda|\log(\delta)|))<\kappa$, where $W$ solves \eqref{eq: flow W with data w} with initial datum $w$. Since $g_x=\pm r$ on $\Omega_\chi=\operatorname{int}\{\chi_\pm=1\}\subset I_\pm\setminus D$, the ansatz \eqref{eq: V def} with $g$ in place of $rf$ solves the Perona-Malik equation on $\Omega_\chi$, exactly as in Lemma~\ref{lem: V solves PM}. Hence the proofs of Lemmas~\ref{lem: local energy V} and~\ref{lem: interior comparison} apply with this $\Lambda$, with $K_+\cup K_-$ in place of the two intervals there. As in Corollary~\ref{cor: small enerhy Kpm}, we obtain a time $t_\delta \in(\Lambda \delta^2|\log(\delta)|,2\Lambda \delta^2|\log (\delta)|)$ such that, setting $u(t)=S^\ep(t)\widetilde g$, there holds 
\[
    \int_{K_+\cup K_-}\biggl[\frac{\ep}{2}|u_{xx}(t_\delta)|^2+\phi(u_x(t_\delta))\biggr]dx
    \le 2F_{\eta,r}\bigl(W(\Lambda|\log (\delta)|)\bigr)+o_\delta(1)<2\kappa+o_\delta(1).
\]

On the complement of $K_+\cup K_-$ we argue as in Section~\ref{sbs: gluing errors and final}, with a cutoff $0\le\theta\le1$ equal to one on $\T\setminus(K_+\cup K_-)$ and satisfying $\int_\T\theta\,dx<6\kappa$. Since $\|\widetilde g_x\|_{L^\infty}<2$, $\phi(2)<1$ and $\widetilde g$ is bounded in $C^2$ uniformly in $\delta$, we have $E_{\ep,\theta}(\widetilde g)\le6\kappa+C\ep$, and \eqref{eq: dissipation weight} gives $E_{\ep,\theta}(u(t_\delta))\le6\kappa+o_\delta(1)$. Since $1-\theta$ vanishes outside $K_+\cup K_-$, adding the two estimates gives
\[
    E_\ep\bigl(S^\ep(t_\delta)\widetilde g\bigr)\le 2\kappa+6\kappa+o_\delta(1)<10\kappa ,
\]
for every sufficiently small $\delta$. Since $t_\delta \to0$ as $ \delta \to0$, taking $\delta$ smaller if necessary also gives $\ep<\ep_0$, $\|\widetilde g-g\|_{C^k}<\tau$, and $0<t_\delta<\tau$.
\end{proof}

\subsubsection{Proof of $(ii)$ in Theorem~\ref{thm:counterex}}

Let us see how to conclude the proof of $(ii)$ in Theorem~\ref{thm:counterex}. In $(ii)$ the sequence $\ep_n$ must be the same for every $\sigma >0$. Therefore, it is enough to construct two sequences of fixed data $f_j^\pm$, $j\ge2$, converging to $f$ in $C^\infty(\T)$, and a single sequence $\ep_n\to0$ that works for all of them at once. Given $\sigma>0$, we then take $f_\sigma^\pm:=f_j^\pm$ with $j$ large.

As in $(i)$, we take $f_j^-:=(1-1/j)f$. The supercritical datum $f_j^+$ is obtained from $r_jf$, with $r_j>1$ and $r_j\downarrow 1$, by applying Proposition~\ref{prop:localized-dissipation} repeatedly, once for each $\ep_n$ with $n\ge j$. Each application changes the slope of the datum only on a set of small measure, so the slope is still $\pm r_j$ on most of $I_\pm$ and the proposition can be applied again. This is why we need perturbations with prescribed support. Moreover, each new perturbation is so small that the energy bounds obtained at the previous steps still hold.

\medskip
\noindent\textbf{Choice of the parameters.}
For every $j\ge2$ we fix $r_j\in(1,2)$ and $\eta_j>0$ such that Proposition~\ref{prop:localized-dissipation} applies, and such that $r_j\downarrow 1$. This is possible since Proposition~\ref{prop: nondeg for a.e. r eta} holds for almost every $(r,\eta)$, and the smallness of $\eta$ required in Proposition~\ref{prop:cell-support} is uniform for $r$ in compact subsets of $(1,\infty)$, by Lemma~\ref{lem: stable small energy}, and depends neither on $U$ nor on $k$. Hence $r_j,\eta_j$ can be fixed once and for all, while $U$, $k$ and $\tau$ will change at each step.

Since $\|\partial_x(r_jf)\|_{L^\infty}\le r_j<2$, for every $j\ge2$ we can also fix an open ball $B_j$ for the distance $d_{C^\infty}$, centered at $r_jf$ and of radius less than $2^{-j}$, such that $\|g_x\|_{L^\infty}<2$ for every $g\in B_j$.

\medskip
\noindent\textbf{Inductive construction.}
For every $j\ge2$, the datum $f_j^+$ is obtained from $r_jf$ through infinitely many modifications, which we perform by induction on $n\ge2$. For instance, at step $2$ we modify $r_2f$; at step $3$ we modify again the function obtained from $r_2f$, and we modify $r_3f$ for the first time; and so on. In general, at step $n$ we choose $\ep_n$ and we modify $n-1$ functions, one coming from each of $r_2f,\dots,r_nf$, by applying Proposition~\ref{prop:localized-dissipation} with the same $\ep_n$ to all of them. We denote by $g_{j,n}$ the function coming from $r_jf$ after step $n$. Since $r_jf$ is modified for the first time at step $j$, we set $g_{j,j-1}:=r_jf$, and also $D_{j,j-1}:=\varnothing$ and $B_{j,j-1}:=B_j$.

More precisely, we set $\ep_1:=1$ and, for every $n\ge2$, we construct $\ep_n<\min\{\ep_{n-1},1/n\}$ and, for every $2\le j\le n$, a function $g_{j,n}\in C^\infty(\T)$, a closed set $D_{j,n}\subset\T$, a time $t_{j,n}$, and an open ball $B_{j,n}$ for $d_{C^\infty}$ centered at $g_{j,n}$, with the following properties.
\begin{enumerate}[label=(\alph*)]
    \item\label{item:ii-slope} $g_{j,n}$ has zero mean, $\partial_x g_{j,n}=\pm r_j$ on $I_\pm\setminus D_{j,n}$, and $|D_{j,n}|\le\sum_{m=j}^n2^{-m}\kappa$.
    \item\label{item:ii-balls} $\overline B_{j,n}\subset B_{j,n-1}$ and $\diam(B_{j,n})<2^{-n}$.
    \item\label{item:ii-energy} $0<t_{j,n}<1/n$ and $E_{\ep_n}\bigl(S^{\ep_n}(t_{j,n})g\bigr)<10\kappa$ for every $g\in\overline B_{j,n}$.
\end{enumerate}
With the convention that an empty sum is zero, the starting objects $g_{j,j-1}$ and $D_{j,j-1}$ satisfy~\ref{item:ii-slope} with $n=j-1$.

Fix $n\ge2$ and assume that $g_{j,n-1}$, $D_{j,n-1}$ and $B_{j,n-1}$ are defined for every $2\le j\le n$; for $j=n$ these are the starting objects. By~\ref{item:ii-balls}, $g_{j,n-1}\in B_{j,n-1}\subset B_j$, so that $\|\partial_x g_{j,n-1}\|_{L^\infty}<2$, while~\ref{item:ii-slope} gives $|D_{j,n-1}|<2^{1-j}\kappa<\kappa$. Thus Proposition~\ref{prop:localized-dissipation} applies to $g_{j,n-1}$, with parameters $r_j,\eta_j$ and exceptional set $D_{j,n-1}$.

Since $d_{C^\infty}(g,g')\le(k+1)\|g-g'\|_{C^k}+2^{-k}$, we can choose $k\ge2$ large enough and $\tau\in(0,1/n)$ small enough that, for every $2\le j\le n$, the condition $\|g-g_{j,n-1}\|_{C^k}<\tau$ implies $g\in B_{j,n-1}$. We also take an open interval $U\subset\T$, symmetric about zero, with $2|U|<2^{-n}\kappa$. Since the proposition applies for every sufficiently small $\ep$, we can choose the same $\ep_n<\min\{\ep_{n-1},1/n,\eta_2,\dots,\eta_n\}$ for these finitely many data. We denote by $g_{j,n}$ and $t_{j,n}$ the function $\widetilde g$ and the time $t$ given by the proposition. Then $g_{j,n}$ has zero mean and
\[
    g_{j,n}\in B_{j,n-1},\qquad 0<t_{j,n}<\tau<1/n,\qquad
    E_{\ep_n}\bigl(S^{\ep_n}(t_{j,n})g_{j,n}\bigr)<10\kappa .
\]
Moreover, $h_{j,n}:=\sqrt{\ep_n/\eta_j}<1$, so the support estimate in the proposition gives
\begin{equation*}
    |\supp(\partial_x g_{j,n}-\partial_x g_{j,n-1})|\le(1+h_{j,n})|U|<2^{-n}\kappa .
\end{equation*}
Therefore the set $D_{j,n}:=D_{j,n-1}\cup\supp(\partial_x g_{j,n}-\partial_x g_{j,n-1})$ is closed, it satisfies $|D_{j,n}|\le\sum_{m=j}^n2^{-m}\kappa$, and $\partial_x g_{j,n}=\partial_x g_{j,n-1}=\pm r_j$ on $I_\pm\setminus D_{j,n}$. This proves~\ref{item:ii-slope}.

It remains to preserve the energy bound when we perturb $g_{j,n}$ at the later steps. For fixed $\ep_n$ and $t_{j,n}$, the map $g\mapsto E_{\ep_n}(S^{\ep_n}(t_{j,n})g)$ is continuous with respect to the $H^2$ norm, by the continuous dependence on initial data in the well-posedness theory used in Section~\ref{sec:well_pos} (see \cite[Section~6.3]{LLMP04}), and hence also with respect to $d_{C^\infty}$. Since its value at $g_{j,n}$ is less than $10\kappa$, and $g_{j,n}$ belongs to the open set $B_{j,n-1}$, we can choose an open ball $B_{j,n}$ centered at $g_{j,n}$ such that~\ref{item:ii-balls} and~\ref{item:ii-energy} hold. This completes the inductive step.

\medskip
\noindent\textbf{The limit data.}
For each $j\ge2$, the closed sets $\overline B_{j,n}$, $n\ge j$, are nested by~\ref{item:ii-balls}, and their diameters tend to zero. Hence there is a datum $f_j^+$, independent of $n$, which belongs to $\overline B_{j,n}$ for every $n\ge j$. Since in particular $f_j^+\in\overline B_{j,j}\subset B_{j,j-1}$, the choice of $B_{j,j-1}$ and \ref{item:ii-energy} yield
\[
    d_{C^\infty}(f_j^+,r_jf)<2^{-j},\qquad
    E_{\ep_n}\bigl(S^{\ep_n}(t_{j,n})f_j^+\bigr)<10\kappa
    \quad\text{for every } n\ge j .
\]
Since $r_j\to1$, we have $f_j^\pm\to f$ in $C^\infty(\T)$ as $j\to\infty$.

\medskip
\noindent\textbf{Conclusion.}
By Theorem~\ref{thm:main} and a diagonal argument, there is a common subsequence (not relabeled) along which $S^{\ep_n}(\cdot)f_j^\pm\to u_j^\pm$ in $C^0([0,1];L^2(\T))$ for every $j\ge2$. We point out that this subsequence does not depend on $j$, as required in $(ii)$. For each fixed $j$, we have $t_{j,n}\to0$ as $n\to\infty$, while $E_{\ep_n}(f_j^+)$ is bounded in $n$. Applying the energy identity~\eqref{eq: energy diss} on $[0,t_{j,n}]$ and $[t_{j,n},1]$ as in $(i)$, using Lemma~\ref{lem:normdrop} for $f_j^-$, we obtain
\[
    \|u_j^+(1)-f_j^+\|_{L^2}\le\sqrt{10\kappa},\qquad
    \|u_j^-(1)\|_{L^2}\le\tfrac1{10}\|f\|_{L^2}.
\]
Hence, using also~\eqref{eq: choice of kappa}, we find
\begin{align*}
    \|u_j^+(1)-u_j^-(1)\|_{L^2}
    & \ge\|f_j^+\|_{L^2}-\|u_j^+(1)-f_j^+\|_{L^2}-\|u_j^-(1)\|_{L^2}
    \\ & \ge\|f_j^+\|_{L^2}-\left(\tfrac1{100}+\tfrac1{10}\right)\|f\|_{L^2},
\end{align*}
and the right-hand side is larger than $\|f\|_{L^2}/2$ for $j$ large enough, since $f_j^+\to f$ in $L^2(\T)$. Given $\sigma>0$, we choose such a $j$ with $d_{C^\infty}(f_j^\pm,f)<\sigma$, and we set $f_\sigma^\pm:=f_j^\pm$ and $u_\sigma^\pm:=u_j^\pm$. This concludes the proof of $(ii)$, with $c=\|f\|_{L^2}^2/4$.

\begin{rmk}\label{rem: BFG conjecture}
\begin{em}
The construction in the proof of part~$(ii)$ of Theorem~\ref{thm:counterex} establishes a version of the rapid energy-loss conjecture of Bellettini, Fusco, and Guglielmi \cite[Conjecture~4.1, p.~794]{2006-DCDS-BelFusGug} for a family of smooth initial data.
In our notation, this conjecture states that, for every initial datum $ f \in C^1$ with $\{|f_x|>1\}\neq\varnothing $, there exist $\gamma(f)>0$ and times $t_\varepsilon=O(\varepsilon)$ such that
\[
\|u_\varepsilon(t_\varepsilon) -  f \|_{L^2}\to 0,
\qquad
\limsup_{\varepsilon\to 0^+}\bigl(E_0(f )-E_\varepsilon(u_\varepsilon(t_\varepsilon))\bigr)\geq \gamma(f) ,
\]
where $u_\varepsilon(t)=S^\ep(t) f$ is the solution to the Perona-Malik equation with initial datum $ f $.  

The initial data $f_\sigma^+$ of $(ii)$ in Theorem~\ref{thm:counterex} are strictly supercritical on most of $\mathbb T$, and our construction shows that they satisfy both conditions above, with times $t_\varepsilon\to 0$ and with an energy gap $\gamma(f_\sigma^+)$ close to $\tfrac12\log 2$. This does not settle \cite[Conjecture~4.1]{2006-DCDS-BelFusGug} exactly as stated, since we obtain it only by choosing a particular initial datum for each prescribed rate $t_\ep \downarrow 0$ with $t_\ep/(\ep| \log(\ep)|) \to +\infty$ instead of the conjectured $t_\varepsilon=O(\varepsilon)$.

In fact, \cite[Conjecture~4.1]{2006-DCDS-BelFusGug} cannot hold exactly as stated, since a time rate $t_\ep=O(\ep)$ is not enough to dissipate a constant amount of energy for any fixed smooth datum $f$. To see this, using $\|u_{xt}\|_{L^2}^2\le\|u_t\|_{L^2}\|u_{xxt}\|_{L^2}$ and Young's inequality we deduce that the solution of \eqref{eq:PM_ep} satisfies
\[
\frac{1}{2}\frac{d}{dt}\|u_t\|_{L^2}^2
=-\ep\|u_{xxt}\|_{L^2}^2-\int_\T\phi''(\partial_x u_\ep)|u_{xt}|^2\,dx
\le\frac{\|\phi''\|_{L^{\infty}} ^2}{4\ep}\|u_t\|_{L^2}^2 .
\]
By the equation, the initial velocity
\[
u_t (0) =-\ep f_{xxxx}  + (\phi'(f_x))_x
\]
is in $L^2$ since $f$ is smooth, and Gronwall's inequality gives $\|u_t(t)\|_{L^2}^2 \le \|u_t(0)\|_{L^2}^2 e^{C t/\ep}$ with $C=\|\phi''\|_{L^\infty}^2/2>0$, which is uniformly bounded for $t=O(\ep)$. The energy identity~\eqref{eq: energy diss} then would give that the energy gap $E_\ep(f)-E_\ep(u(t_\ep))=O(\ep)$ also tends to zero, in contradiction to what is conjectured since $E_\ep(f) \to E_0(f)$. This argument shows that the rate we find is essentially optimal. Indeed, the energy gap vanishes whenever $t_\varepsilon\downarrow0$ satisfies $t_\varepsilon e^{Ct_\varepsilon/\varepsilon}\to0$, and the critical scale for this condition is $\varepsilon|\log(\varepsilon)|$.

In some sense, the pathology exhibited by our construction is even more striking than the one conjectured. Indeed, $f_\sigma^+$ converge in $C^\infty $ to the datum $f=f_\kappa$ defined in \eqref{eq: f definition}, which satisfies $|f_x|\leq 1$ everywhere, so that their supercritical part $\|(|\partial_x f_\sigma^+|-1)_+\|_{L^\infty}$ tends to zero as $\sigma \downarrow 0$. Thus, the initial data approach the boundary of the subcritical regime, in which no anomalous dissipation can occur by Proposition~\ref{prop: subcritical stability}. Nevertheless, our energy gap does not vanish in this limit. Indeed, we can take $\gamma(f_\sigma^+)=E_0(f_\sigma^+)-10\kappa$, and hence
\[
\lim_{\sigma\downarrow 0 }\gamma(f_\sigma^+)
=E_0(f_\kappa)-10\kappa
\xrightarrow{\kappa \downarrow 0  } E_0(T)=\tfrac12\log 2  >0 .
\]
\end{em}
\end{rmk}

\subsubsection*{\centering Acknowledgments}

N.~P. is grateful to Massimo Gobbino for introducing him to the Perona-Malik problem and De Giorgi’s conjecture during his PhD, and for the insights he has shared over the years.

M.~C. acknowledges support from the Anthony and Sharon Lee Foundation and is very grateful to Princeton University and the Institute for Advanced Study for
their kind hospitality during the realization of this work.

The authors are members of the \selectlanguage{italian} ``Gruppo Nazionale per l'Analisi Matematica, la Probabilità e le loro Applicazioni'' (GNAMPA) of the ``Istituto Nazionale di Alta Matematica'' (INdAM).

M.~F. is funded by the European Union: the European Research Council (ERC), through StG ``MAGNETIC'', project number: 101165368. Views and opinions expressed are however those of the authors only and do not necessarily reflect those of the European Union or the European Research Council. Neither the European Union nor the granting authority can be held responsible for them.

M.~C. and N.~P. acknowledge OpenAI's ChatGPT for Academic Researchers program.

\selectlanguage{english}







\end{document}